\documentclass[11pt]{amsart}
\usepackage{amssymb}
\usepackage[margin=1.15in]{geometry}
\usepackage{tikz}
\usepackage{longtable}
\usetikzlibrary{arrows.meta,positioning}
\usepackage[hidelinks]{hyperref}
\newtheorem{theorem}{Theorem}
\newtheorem{lemma}[theorem]{Lemma}
\newtheorem{proposition}[theorem]{Proposition}
\newtheorem{corollary}[theorem]{Corollary}
\newtheorem{conjecture}[theorem]{Conjecture}
\newtheorem{fact}[theorem]{Fact}
\newtheorem*{problem}{Problem}
\theoremstyle{remark}
\newtheorem{remark}[theorem]{Remark}

\begin{document}

\title[Cut vertices and connected induced subgraphs]{Graphs with a given number of cut vertices and the fewest connected induced subgraphs}

\author{Ahmed Alghafri}
\address{Independent researcher}
\email{ahmeddevfy@gmail.com}

\author{Audace A. V. Dossou-Olory}
\address{University of Abomey-Calavi, Institut National de l'Eau (INE) and Institut de Math\'ematiques et de Sciences Physiques (IMSP), Benin}
\email{audace@aims.ac.za, audace.dossouolory@uac.bj}


\begin{abstract}
For a graph $G$, let $N(G)$ be the number of nonempty vertex sets that induce a connected subgraph. In 2021 the second author determined the maximum of $N$ over the connected graphs of order $n$ with exactly $c$ cut vertices, showed that the cycle is the minimiser for $c=0$, and asked for the minimisers for $c>0$. We answer this question for $c\in\{1,2,3,4\}$ and for $c\ge n-4$, for every $n$. In all these cases the minimiser is unique, and it is a \emph{chain}: a path whose two end vertices carry a pendant vertex, two pendant vertices or a cycle. For $1\le c\le4$ and $n\ge2c+3$ ($n\ge6$ if $c=1$) it is the tadpole formed by the cycle $C_{n-c}$ and a pendant path of $c$ vertices, with $N=\binom{c-1}2+3c+(c+2)\binom{n-c}2$; for $c\ge n-4$ it is the Li--Wang tree with $n-c$ leaves; three small cases remain. For $c=n-4$ we also determine the next three smallest values of $N$. As corollaries we obtain the unicyclic minimisers for $c\le4$ and for $c=n-4$, which answers a question from earlier work in these cases. We conjecture that for every $c$ all minimisers are chains, and support this by an exhaustive computation for $n\le12$. Unlike the analogous problem for connected subgraphs that need not be induced, solved by Pandey and Ravi for at most four cut vertices, the optimal chain is not always a tadpole: a chain with two cycles ties at $(n,c)=(12,6)$ and wins at $(13,7)$.
\end{abstract}

\maketitle

\setcounter{tocdepth}{2}
\tableofcontents

\section{Introduction}\label{sec:1}

\subsection{Background and the gap in the literature}\label{sec:1.1}

All graphs considered in this paper are finite, simple and undirected. A \emph{connected set} of a graph $G$ is a nonempty set $S\subseteq V(G)$ such that the induced subgraph $G[S]$ is connected. In this paper, we are interested in the number $N(G)$ of connected sets of $G$, that is, the number of connected induced subgraphs of $G$. For example, the path $P_3$ has $N(P_3)=6$ (its three vertices, its two edges and the whole path; the two end vertices alone do not form a connected set), the triangle has $N(K_3)=7$, and the cycle $C_4$ has $N(C_4)=13$ (every nonempty set of vertices except the two pairs of opposite vertices).

The number $N(G)$ measures how richly connected a graph is: adding an edge to a graph always increases it, and among the connected graphs of a given order it is smallest for the path and largest for the complete graph \cite{DO22b}. For a tree, the connected sets are the vertex sets of the subtrees, so $N$ extends the number of subtrees of a tree. The extremal theory of the number of subtrees goes back to Sz\'ekely and Wang \cite{SW05}; in particular, Li and Wang \cite{LW12} determined the trees with given order and number of leaves that have the fewest subtrees.

A \emph{cut vertex} of a connected graph is a vertex whose removal disconnects the graph. Cut vertices are the points at which a network can be separated by a single failure, and their number is a natural parameter to prescribe. A graph without cut vertices can still be far from complete (a cycle has none), and a graph with many cut vertices looks like a tree whose nodes are the \emph{blocks} of the graph, that is, its maximal connected subgraphs without a cut vertex of their own. The question studied in this paper is: among the connected graphs with a given number of vertices and a given number of cut vertices, which ones have the fewest connected sets?

For general graphs, the extreme values of $N$ were studied by the second author in a series of papers. Over all connected graphs of order $n$ (that is, with $n$ vertices), the path is the unique minimiser and the complete graph the unique maximiser, and the extremal unicyclic graphs (connected graphs with exactly one cycle) are known as well \cite{DO22b}. The maximum of $N$ has been determined over the unicyclic graphs with given girth, or with given girth and number of pendant vertices \cite{DO22a}, over the unicyclic graphs with a given number of cut vertices \cite{DO26a}, and over the graphs with several other prescribed parameters \cite{DO25}; Nordhaus--Gaddum inequalities for $N$ are given in \cite{AD22}, and the bicyclic graphs with the smallest and the largest values of $N$ are determined in \cite{DO26b}. Most of these results concern the maximum.

We study the set $\mathcal H(n,c)$ of connected graphs of order $n$ with exactly $c$ cut vertices. In \cite{DO21}, the maximum of $N$ over $\mathcal H(n,c)$ is determined for all $n$ and $c$: it is given by one closed formula and attained by one family of graphs, whose blocks are complete graphs of almost equal orders \cite[Thm.~2.8]{DO21}. For the minimum, the cycle is the unique minimiser when $c=0$ \cite[Thm.~2.10]{DO21}, and the case $c\ge1$ was left open:

\begin{problem}[{\cite[Problem~2.11]{DO21}}]
Find a constructive characterisation of those graphs with order $n$ and $c>0$ cut vertices that have the smallest number of connected induced subgraphs.
\end{problem}

It is observed in \cite[p.~781]{DO21} that every block of such a minimiser is minimally 2-connected, and that there are many minimally 2-connected graphs of each order, so this observation alone does not determine the minimisers. A related question is \cite[Problem~4.1]{DO26a}: characterise the graphs with the smallest value of $N$ among the unicyclic graphs of order $n$ with $c$ cut vertices (the case $c=1$ is called easy there).

Apart from the largest values of $c$, the Problem has remained open. For $c=n-2$ the path is the only graph in $\mathcal H(n,c)$. For $c=n-3$ and $c=n-4$, the trees in $\mathcal H(n,c)$ are the trees with three and four leaves, which are covered by the theorem of Li and Wang \cite{LW12}, and for $c=n-4$ two further subclasses are covered by \cite[Thms.~3.4, 3.11]{DO21} (Remark~\ref{s:7.14}); but $\mathcal H(n,n-3)$ and $\mathcal H(n,n-4)$ also contain graphs with cycles. To the best of our knowledge, no minimiser was known for $1\le c\le n-5$, for any $n$. The closest result in the literature is due to Pandey and Ravi \cite{PR25}, who solved the analogous problem for the number of connected subgraphs that need not be induced, for at most four cut vertices; as we explain in \S\ref{sec:1.4}, their method does not carry over to $N$.

In this paper, we solve the Problem for $c\le4$ and for $c\ge n-4$, for every $n$. For general $c$, we prove structural properties of the minimisers, we conjecture the answer, and we verify the conjecture for $n\le12$.

\subsection{Chains}\label{sec:1.2}

The graphs that we expect to be the minimisers, and that are the minimisers in all the cases we can settle, are built from a path and two small end pieces. A \emph{rooted graph} is a connected graph with one distinguished vertex, its \emph{root}. A \emph{pendant vertex} (or \emph{leaf}) is a vertex of degree 1, and the edge at it is a \emph{pendant edge}. To \emph{glue} a rooted graph at a vertex $x$ of another graph means to identify its root with $x$ (\S\ref{sec:2.3}).

\begin{figure}[ht]
\centering
\begin{tikzpicture}[scale=0.85, v/.style={circle,fill,inner sep=1.4pt}, r/.style={circle,draw,fill=white,inner sep=1.7pt}]
\node[r] (a0) at (0,0) {};
\node[v] (a1) at (0,1) {};
\draw (a0)--(a1);
\node at (0,-0.75) {$E_2$};
\node[r] (b0) at (1.9,0) {};
\node[v] (b1) at (1.4,1) {};
\node[v] (b2) at (2.4,1) {};
\draw (b1)--(b0)--(b2);
\node at (1.9,-0.75) {$E_3$};
\node[r] (c0) at (4.0,0) {};
\node[v] (c1) at (3.3,0.6) {};
\node[v] (c2) at (3.6,1.4) {};
\node[v] (c3) at (4.4,1.4) {};
\node[v] (c4) at (4.7,0.6) {};
\draw (c0)--(c1)--(c2)--(c3)--(c4)--(c0);
\node at (4.0,-0.75) {$E_5$};
\begin{scope}[xshift=7.2cm,yshift=0.5cm]
\node[v] (l1) at (-0.7,0.6) {};
\node[v] (l2) at (-0.7,-0.6) {};
\node[r,label=below:$x_1$] (x1) at (0,0) {};
\node[r,label=below:$x_2$] (x2) at (1,0) {};
\node[r,label=below:$x_3$] (x3) at (2,0) {};
\node[r,label=below:$x_4$] (x4) at (3,0) {};
\node[v] (d1) at (3.6,0.8) {};
\node[v] (d2) at (4.5,0.5) {};
\node[v] (d3) at (4.5,-0.5) {};
\node[v] (d4) at (3.6,-0.8) {};
\draw (l1)--(x1)--(l2) (x1)--(x2)--(x3)--(x4)--(d1)--(d2)--(d3)--(d4)--(x4);
\node at (1.9,-1.25) {$\mathrm{Ch}(3,4,5)$};
\end{scope}
\end{tikzpicture}
\caption{The gadgets $E_2$ (a pendant edge), $E_3$ (a fork) and $E_5$ (a cycle $C_5$), with the root drawn in white, and the chain $\mathrm{Ch}(3,4,5)$: a fork and a cycle $C_5$ joined by a path with $c=4$ vertices, which are exactly its cut vertices (white).}
\label{fig:chain}
\end{figure}
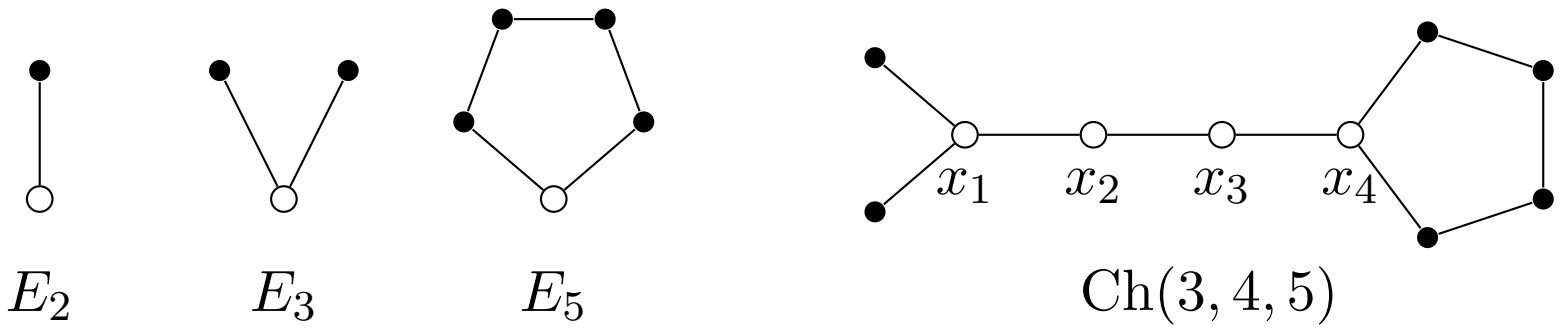

For $a\ge1$ the \emph{gadget} $E_a$ is the following rooted graph with $a$ vertices: $E_1$ is the root alone, $E_2$ is one pendant edge at the root, $E_3$ consists of two pendant edges at the root (a \emph{fork}), and for $a\ge4$, $E_a$ is a cycle $C_a$ through the root. For $c\ge1$ and $a,b\ge2$, the \emph{chain} $\mathrm{Ch}(a,c,b)$ is the path $x_1x_2\cdots x_c$ with $E_a$ glued at $x_1$ and $E_b$ glued at $x_c$ (both at $x_1$ when $c=1$); see Figure~\ref{fig:chain}. It has $n=a+b+c-2$ vertices and exactly the $c$ cut vertices $x_1,\dots,x_c$. In words, a chain is a path each of whose two ends carries a pendant vertex, two pendant vertices or a cycle. A triangle is not allowed as an end piece: a fork has the same number of vertices and one connected set fewer.

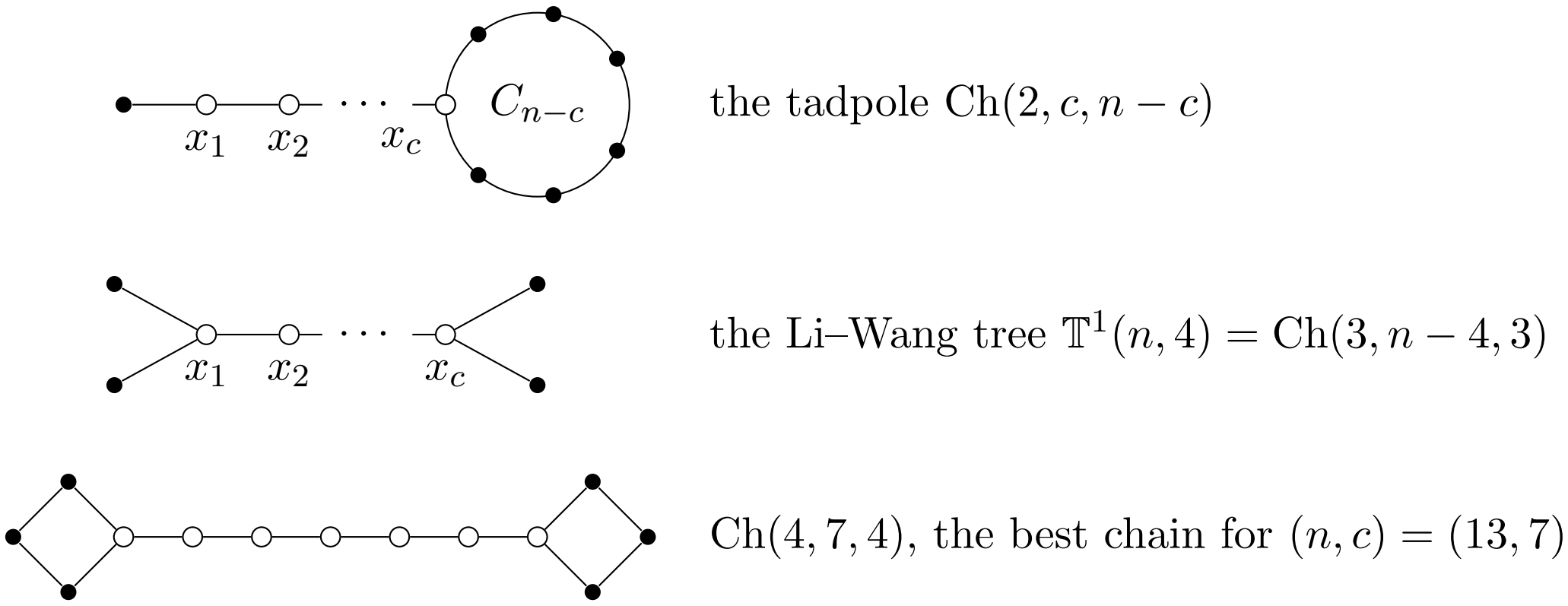
\begin{figure}[ht]
\centering
\begin{tikzpicture}[scale=0.8, v/.style={circle,fill,inner sep=1.4pt}, r/.style={circle,draw,fill=white,inner sep=1.7pt}]
\node[v] (p) at (0,0) {};
\node[r,label=below:$x_1$] (x1) at (0.9,0) {};
\node[r,label=below:$x_2$] (x2) at (1.8,0) {};
\node (dd) at (2.65,0) {$\cdots$};
\node[r,label=below left:$x_c$] (xc) at (3.5,0) {};
\draw (p)--(x1)--(x2)--(dd)--(xc);
\draw (4.5,0) circle (1.0);
\foreach \a in {130,80,30,-30,-80,-130} \node[v] at ([shift={(4.5,0)}]\a:1.0) {};
\node[r] at (3.5,0) {};
\node at (4.5,0) {$C_{n-c}$};
\node[anchor=west] at (6.2,0) {the tadpole $\mathrm{Ch}(2,c,n-c)$};
\begin{scope}[yshift=-2.5cm]
\node[v] (l1) at (-0.1,0.55) {};
\node[v] (l2) at (-0.1,-0.55) {};
\node[r,label=below:$x_1$] (y1) at (0.9,0) {};
\node[r,label=below:$x_2$] (y2) at (1.8,0) {};
\node (ee) at (2.65,0) {$\cdots$};
\node[r,label=below:$x_c$] (yc) at (3.5,0) {};
\node[v] (m1) at (4.5,0.55) {};
\node[v] (m2) at (4.5,-0.55) {};
\draw (l1)--(y1)--(l2) (y1)--(y2)--(ee)--(yc) (m1)--(yc)--(m2);
\node[anchor=west] at (6.2,0) {the Li--Wang tree $\mathbb T^1(n,4)=\mathrm{Ch}(3,n-4,3)$};
\end{scope}
\begin{scope}[yshift=-4.7cm]
\node[v] (s1) at (-0.6,0.6) {};
\node[v] (s2) at (-1.2,0) {};
\node[v] (s3) at (-0.6,-0.6) {};
\foreach \i in {1,...,7} \node[r] (z\i) at (0.75*\i-0.75,0) {};
\node[v] (t1) at (5.1,0.6) {};
\node[v] (t2) at (5.7,0) {};
\node[v] (t3) at (5.1,-0.6) {};
\draw (z1)--(s1)--(s2)--(s3)--(z1) (z1)--(z2)--(z3)--(z4)--(z5)--(z6)--(z7) (z7)--(t1)--(t2)--(t3)--(z7);
\node[anchor=west] at (6.2,0) {$\mathrm{Ch}(4,7,4)$, the best chain for $(n,c)=(13,7)$};
\end{scope}
\end{tikzpicture}
\caption{Three chains (cut vertices in white). The tadpole is the minimiser for $1\le c\le4$ and $n\ge2c+3$, and the Li--Wang tree for $c=n-4$ (Theorem~\ref{s:1.2}). The chain $\mathrm{Ch}(4,7,4)$, with two cycles, has fewer connected sets than every chain with at most one cycle and the same $n$ and $c$ (\S\ref{sec:8.2}).}
\label{fig:extremal}
\end{figure}

The family of chains contains several graphs that appear in the literature (Figure~\ref{fig:extremal}):

\begin{itemize}
\item the path $P_n=\mathrm{Ch}(2,n-2,2)$;
\item the Li--Wang trees $\mathbb T^1(n,3)=\mathrm{Ch}(2,n-3,3)$ and $\mathbb T^1(n,4)=\mathrm{Ch}(3,n-4,3)$ \cite{LW12}, \cite[p.~767]{DO21}; here $\mathbb T^1(n,p)$ is the tree obtained from a path by attaching $\lfloor p/2\rfloor$ leaves at one end and $\lceil p/2\rceil$ at the other, so that it has $p$ leaves \cite[p.~782]{DO21};
\item the \emph{tadpole} $\mathrm{Ch}(2,c,n-c)$, $n-c\ge4$: the cycle $C_{n-c}$ with a pendant path of $c$ vertices (the graph $G_{n-c,c}$ of \cite[\S3.1]{DO22b} and $L_{n,n-c}$ of \cite{PR25});
\item the double tadpoles $D_n(a;b)=\mathrm{Ch}(a,c,b)$ with $a,b\ge4$ and $c\ge2$ \cite[\S3.2]{DO21}, and the graphs $\mathrm{Ch}(a,1,b)$, $a,b\ge4$, formed by two cycles sharing a vertex \cite[Lemma~3.6]{DO21}.
\end{itemize}

(The double tadpole $D_n(3;3)$ of \cite{DO21}, with two triangles, is not a chain: a triangle is not a gadget.) By Proposition~\ref{s:2.12} below,
\begin{equation}\label{eq:1.1}
N(\mathrm{Ch}(a,c,b))=\tbinom{c-1}2+2c-1+(c+1)(X_a+X_b)+X_aX_b-\delta_a-\delta_b,
\end{equation}
where $X_a=\binom a2$ and $\delta_a=1$ if $a=3$, $\delta_a=0$ otherwise.
Put
\[
M(n,c)=\min\big\{N(\mathrm{Ch}(a,c,b)):\ 2\le a\le b,\ a+b=n-c+2\big\}.
\]

\begin{conjecture}\label{s:1.1}
For $n\ge3$ and $1\le c\le n-2$, $\min_{G\in\mathcal H(n,c)}N(G)=M(n,c)$, and the minimisers are exactly the chains $\mathrm{Ch}(a,c,b)$ with $N(\mathrm{Ch}(a,c,b))=M(n,c)$.
\end{conjecture}

\subsection{Main results}\label{sec:1.3}

\begin{theorem}\label{s:1.2}
Let $n\ge3$ and $1\le c\le n-2$, and suppose that $c\le4$ or $c\ge n-4$. Then Conjecture~\ref{s:1.1} holds for $(n,c)$, and the minimiser is unique. Explicitly, the minimum of $N$ over $\mathcal H(n,c)$ and the unique minimiser are given in Table~\ref{tab:1}. In particular:

(a) if $1\le c\le4$ and $n\ge2c+3$, with $n\ge6$ when $c=1$, the minimiser is the tadpole $\mathrm{Ch}(2,c,n-c)$ and $\min N=\binom{c-1}2+3c+(c+2)\binom{n-c}2$;

(b) if $c\ge n-4$, the minimiser is $P_n$, $\mathbb T^1(n,3)$ or $\mathbb T^1(n,4)$, for $c=n-2,n-3,n-4$ respectively;

(c) the remaining cases are $(n,c)=(8,3),(9,4),(10,4)$, with minimisers $\mathrm{Ch}(3,3,4)$, $\mathrm{Ch}(3,4,4)$, $\mathrm{Ch}(3,4,5)$ (a fork and a cycle joined by a path).
\end{theorem}

\begin{table}[ht]
\centering
\small
\begin{tabular}{c c l c l}
\hline
$c$ & $n$ & unique minimiser & $\min_{\mathcal H(n,c)}N$ & proof \\
\hline
$1$ & $\ge6$ & $\mathrm{Ch}(2,1,n-1)$: $C_{n-1}$ with a pendant vertex & $3\binom{n-1}2+3$ & Thm.~\ref{s:4.1} \\
$2$ & $\ge7$ & $\mathrm{Ch}(2,2,n-2)$ & $4\binom{n-2}2+6$ & Thm.~\ref{s:4.2} \\
$3$ & $\ge9$ & $\mathrm{Ch}(2,3,n-3)$ & $5\binom{n-3}2+10$ & Thm.~\ref{s:5.2} \\
$4$ & $\ge11$ & $\mathrm{Ch}(2,4,n-4)$ & $6\binom{n-4}2+15$ & Thm.~\ref{s:6.5} \\
$3$ & $8$ & $\mathrm{Ch}(3,3,4)$ & $59$ & Thm.~\ref{s:5.2} \\
$4$ & $9$, $10$ & $\mathrm{Ch}(3,4,4)$, $\mathrm{Ch}(3,4,5)$ & $72$, $104$ & Thm.~\ref{s:6.5} \\
$n-2$ & $\ge3$ & $P_n=\mathrm{Ch}(2,n-2,2)$ & $\binom{n+1}2$ & Prop.~\ref{s:7.1} \\
$n-3$ & $\ge4$ & $\mathbb T^1(n,3)=\mathrm{Ch}(2,n-3,3)$ & $(n^2+3n-6)/2$ & Thm.~\ref{s:7.2} \\
$n-4$ & $\ge5$ & $\mathbb T^1(n,4)=\mathrm{Ch}(3,n-4,3)$ & $(n^2+5n-10)/2$ & Thm.~\ref{s:7.10} \\
\hline
\end{tabular}
\caption{The minimisers of $N$ over $\mathcal H(n,c)$ for $c\le4$ and $c\ge n-4$. Every such pair $(n,c)$ is covered: if $c\le4$ and $n<\max(2c+3,c+5)$, then $c\ge n-4$ or $(n,c)\in\{(8,3),(9,4),(10,4)\}$.}
\label{tab:1}
\end{table}

The case $c=n-2$ is classical \cite[p.~768]{DO21}. For $c=n-3$ and $c=n-4$ the tree case is the theorem of Li and Wang \cite{LW12}, and for $c=n-4$ the graphs whose four non-cut vertices are all pendant, or none of them is, are covered by \cite[Thms.~3.4, 3.11]{DO21} (Remark~\ref{s:7.14}). The other cases of Theorem~\ref{s:1.2} are new. Since several of the minimisers have exactly one cycle, we also obtain the unicyclic minimisers asked for in \cite[Problem~4.1]{DO26a} in these cases.

\begin{corollary}\label{s:1.3}
(a) Let $(c,n)$ satisfy $c=1$, $n\ge6$; or $c=2$, $n\ge7$; or $c=3$, $n\ge8$; or $c=4$, $n\ge9$. Among the unicyclic graphs of order $n$ with exactly $c$ cut vertices, $N$ is minimised uniquely by the minimiser of Theorem~\ref{s:1.2}.

(b) For $n\ge6$, among the unicyclic graphs of order $n$ with exactly $n-4$ cut vertices, $N$ is minimised uniquely by the graph $\Delta_n$ (a triangle and a fork joined by a path, \S\ref{sec:7.2}), with $N(\Delta_n)=(n^2+5n-8)/2$. For $n\ge7$, among the bicyclic graphs of order $n$ with exactly $n-4$ cut vertices, $N$ is minimised uniquely by $D_n(3;3)$, with $N=(n-1)(n+6)/2$.
\end{corollary}

\begin{proof}
(a) In these ranges the minimiser in Table~\ref{tab:1} has exactly one cycle, so it is also the unique minimiser over the smaller class. (b) is Corollary~\ref{s:7.13}. 
\end{proof}

For $c=n-4$ we prove more (Theorems~\ref{s:7.11} and \ref{s:7.12}): for $n\ge7$ the four smallest values of $N$ on $\mathcal H(n,n-4)$ are $M_n$, $M_n+1$, $M_n+2$ and $M_n+n-4$, where $M_n=(n^2+5n-10)/2$, attained by exactly one, one, one and two graphs. This contains the second-smallest number of subtrees of a tree with four leaves.

\subsection{The numbers $N$ and $F$}\label{sec:1.4}

The closest earlier work is that of Pandey and Ravi \cite{PR25}, who solve the analogue of the Problem for the number $F(G)$ of connected subgraphs that need \emph{not} be induced (with $F(C_n)=n^2+1$), for at most four cut vertices: for $k\le4$ cut vertices and $n\ge13$ the tadpole $L_{n,n-k}$ is the minimiser \cite[Thm.~4.10]{PR25}, and the minimisers for $n\le12$ are listed in \cite[Table~1]{PR25}. Their method is parallel to ours in several places: an expansion of $F$ over a block \cite[Prop.~2.4]{PR25}, lower bounds for the subgraphs of a 2-connected graph through one or two vertices \cite[Prop.~3.1, Lemma~3.2, Prop.~3.3]{PR25}, and statements that pendant blocks are cycles \cite[Lemmas~4.4, 4.5]{PR25} and do not share their cut vertex \cite[Lemma~4.8]{PR25}. For $k=4$ they use that minimisers are triangle-free \cite[Lemma~4.4]{PR25} together with an induction on the number of cut vertices, valid for graphs with a cycle and girth at least $k$ \cite[Thm.~4.9]{PR25}.

The two problems do not imply each other: there is no monotone relation between $N$ and $F$ \cite[p.~767]{DO21}. For trees $N=F$, but for graphs with cycles the two behave differently, in three ways.

\begin{itemize}
\item The block bounds for $N$ are weaker. For $F$, the bounds through one or two vertices are attained only by the cycle \cite[Props.~3.1, 3.3]{PR25}. For $N$ they are also attained by non-cycles: a vertex of degree 2 in $K_4-e$ has $7=1+\binom42$ connected sets through it, the bound of Lemma~\ref{s:2.8}, and the two non-adjacent vertices of $K_4-e$ lie in $3$ common connected sets, the bound of Lemma~\ref{s:2.10}. So the identification of cycles needs an extra argument (Lemma~\ref{s:3.3}).
\item The analogue of \cite[Thm.~4.9]{PR25} for $N$ is false for every $k$ with $2\le k\le5$. For example, $\Delta_6$ (a triangle and a fork joined by an edge; girth 3, two cut vertices) has $N=29$, while the tadpole $L_{6,4}=\mathrm{Ch}(2,2,4)$ has $N=30$; with three cut vertices, $\Delta_7$ has $38<40=N(L_{7,4})$ and $\mathrm{Ch}(3,3,4)$ has $59<60=N(L_{8,5})$; with four, $\mathrm{Ch}(3,4,4)$ (girth 4) has $72<75=N(L_{9,5})$; with five, $\mathrm{Ch}(3,5,6)$ (girth 6) has $167<168=N(L_{12,7})$. So the induction of \cite{PR25} is not available for $N$, and we use a shape analysis of the block--cut tree instead.
\item For $N$ the optimal chain is not always the tadpole (\S\ref{sec:8}). For $c=3$ the extremal graphs for $N$ and $F$ coincide for $n\ge10$; for $F$ the minimisers with $n\le9$ are trees \cite[Table~1]{PR25}, while for $N$ the tadpole already wins at $n=9$. For $c=4$ they coincide except at $n=9,10$, where $N$ prefers a fork and a cycle (Remark~\ref{s:6.7}).
\end{itemize}

\subsection{Why general $c$ appears to be hard}\label{sec:1.5}

It is not surprising that the Problem becomes harder away from the two ends of the range of $c$. Similar behaviour is known for other graph invariants. For example, for the Wiener index of graphs with given order and diameter, a problem raised by Plesn\'ik \cite{Ple84}, and of trees with given order and diameter, the extremal graphs are known only for some values of the diameter; for trees, the diameters up to $6$ were settled by Mukwembi and Vetr\'ik \cite{MV14}. For $N$ and cut vertices, we see the following reasons.

\begin{itemize}
\item \emph{The extremal graphs change type with $c$.} For the maximum, one family of graphs serves all $n$ and $c$ \cite[Thm.~2.8]{DO21}. For the minimum, the best chain depends on how $c$ compares with $n$ (\S\ref{sec:8.1}). For fixed $n$, as $c$ grows, it passes through the tadpole, a fork and a cycle, then two cycles whose orders first even out and then shrink together, and finally the Li--Wang trees. In particular, minimisers with two cycles occur: at $(n,c)=(12,6)$ the chain $\mathrm{Ch}(4,6,4)$, two 4-cycles joined by a path, ties with $\mathrm{Ch}(3,6,5)$, and at $(13,7)$ the chain $\mathrm{Ch}(4,7,4)$ has strictly fewer connected sets than every chain with at most one cycle. So the middle range of $c$ has no single extremal family and no single closed formula for $\min N$, and $\min N$ is not even monotone in $c$ (Table~\ref{tab:3}).
\item \emph{There is no induction on $c$.} For the number $F$ of connected subgraphs, Pandey and Ravi argue by induction on the number $k$ of cut vertices \cite[Thm.~4.9]{PR25}. For $N$ the corresponding statement fails already for $k=2$: the graph $\Delta_6$, a triangle and a fork joined by an edge, has $N=29$, less than the $30$ of the tadpole $\mathrm{Ch}(2,2,4)$ (\S\ref{sec:1.4}). So each value of $c$ needs its own analysis.
\item \emph{The number of configurations grows with $c$.} After the reductions of Section~\ref{sec:3}, a graph is described by the shape of its block--cut tree, the gadgets at its leaves and the blocks that contain several cut vertices. For $c=3$ there are two shapes (Lemma~\ref{s:5.1}) and for $c=4$ there are four (Lemma~\ref{s:6.1}); in general their number grows quickly with $c$, and each shape has to be compared with the chains.
\item \emph{Blocks with many cut vertices.} Our proofs rest on sharp lower bounds for the number of connected sets of a 2-connected block through one or two given vertices (Lemmas~\ref{s:2.8} and \ref{s:2.10}), attained by cycles. For three or more given vertices, the natural bound, given by a cycle with the vertices spread evenly, is only conjectured (Conjecture~\ref{s:8.1}; Lemma~\ref{s:8.2} proves some cases). Moreover, once a block of order at least $4$ contains three cut vertices, no block attains the bounds for all subsets of its cut vertices at once, so these bounds can only be used with some slack (\S\ref{sec:8.3}). For $c\le4$ the slack is large enough (Proposition~\ref{s:3.7} and Lemma~\ref{s:6.4}), but for larger $c$ a block with $j$ cut vertices, $3\le j<c$, can carry branches that contain further cut vertices, and then no suitable bound is known (\S\ref{sec:8.4}).
\item \emph{The interactions are multiplicative.} By the gluing formula (Lemma~\ref{s:2.3}), the connected sets through a cut vertex are counted by products of counts on its sides. Hence whether a local replacement lowers $N$ depends on weights coming from the rest of the graph; for instance, the bundle lemma (Lemma~\ref{s:3.1}(c)) needs a weight $R\ge3$, and it fails for $R=2$, where three pendant edges at a vertex give $3+2\cdot8=19$ against $6+2\cdot7=20$ for a $4$-cycle through it.
\end{itemize}

For these reasons, we treat $c\le4$ and $c\ge n-4$ by a direct analysis.

\emph{Partial results for every $c$.} Although the general case remains open, we do obtain results that hold for every number $c$ of cut vertices. Theorem~\ref{s:3.6} describes the blocks of an arbitrary minimiser: every block is $K_2$ or minimally 2-connected; every leaf block is $K_2$ or a cycle of length at least $4$; every block that contains exactly two cut vertices is $K_2$ or a cycle in which these two vertices are antipodal; every block of order at least $3$ contains a non-cut vertex; and the leaf blocks at a cut vertex form a single edge, a single cycle or at least two pendant edges. Proposition~\ref{s:3.7} excludes, for every $c\ge3$, a block that contains all the cut vertices. In addition, we reduce Conjecture~\ref{s:1.1} to a one-parameter optimisation over the chains (\S\ref{sec:8.1}), we verify it by exhaustive computation for $n\le12$ (\S\ref{sec:8.2}), and we prove partial results on blocks with more cut vertices (\S\ref{sec:8.3}).

\subsection{Outline of the proofs}\label{sec:1.6}

\begin{figure}[ht]
\centering
\begin{tikzpicture}[x=1cm,y=1cm, b/.style={draw,rounded corners=2pt,font=\footnotesize,inner sep=3pt,text width=3.5cm,align=flush center}, >={Stealth[length=4pt]}]
\node[b] (glue) at (0,0) {gluing formula\\ Lemma~\ref{s:2.3}};
\node[b] (ear) at (4.6,0) {ear lemmas\\ Lemmas~\ref{s:2.6}, \ref{s:2.7}};
\node[b] (bc) at (9.2,0) {block--cut structure, shapes\\ Lemmas~\ref{s:3.2}, \ref{s:5.1}, \ref{s:6.1}};
\node[b] (chain) at (0,-1.8) {chain formula, best chain\\ Prop.~\ref{s:2.12}, Lemma~\ref{s:2.13}};
\node[b] (block) at (4.6,-1.8) {block bounds\\ Lemmas~\ref{s:2.8}, \ref{s:2.10}, Cor.~\ref{s:2.9}};
\node[b] (move) at (0,-3.6) {moving lemmas\\ Lemmas~\ref{s:3.4}, \ref{s:3.5}, \ref{s:6.2}, \ref{s:6.3}};
\node[b] (repl) at (4.6,-3.6) {bundle lemma, two-cut blocks\\ Lemmas~\ref{s:3.1}, \ref{s:3.3}};
\node[b] (big) at (9.2,-3.6) {blocks with three or more cut vertices\\ Prop.~\ref{s:3.7}, Lemma~\ref{s:6.4}};
\node[b] (main) at (2.3,-6.3) {$c\le4$:\\ Theorems~\ref{s:4.1}, \ref{s:4.2}, \ref{s:5.2}, \ref{s:6.5}};
\node[b] (min) at (6.9,-6.3) {every $c$: Theorem~\ref{s:3.6}\\ (structure of minimisers)};
\node[b] (seven) at (11.5,-6.3) {$c\ge n-4$: Lemmas~\ref{s:7.3}--\ref{s:7.9},\\ Theorems~\ref{s:7.2}, \ref{s:7.10}--\ref{s:7.12}};
\node[b,text width=4.4cm] (thm) at (6.9,-8.1) {Theorem~\ref{s:1.2} and Corollary~\ref{s:1.3}};
\draw[->] (glue)--(chain);
\draw[->] (ear)--(block);
\draw[->] (glue.south east)--(repl.north west);
\draw[->] (block)--(repl);
\draw[->] (block.south east)--(big.north west);
\draw[->] (bc)--(big);
\draw[->] (chain)--(move);
\draw[->] (move.south)--(main.north west);
\draw[->] (repl.south)--(main.north);
\draw[->] (repl.south)--(min.north);
\draw[->] (big.south)--(main.north east);
\draw[->] (main.south)--(thm.north west);
\draw[->] (seven.south)--(thm.north east);
\end{tikzpicture}
\caption{How the results depend on one another. An arrow means that the result at its head uses the result at its tail; the gluing formula and the block--cut structure (Lemma~\ref{s:3.2}) are used in all the later results.}
\label{fig:roadmap}
\end{figure}
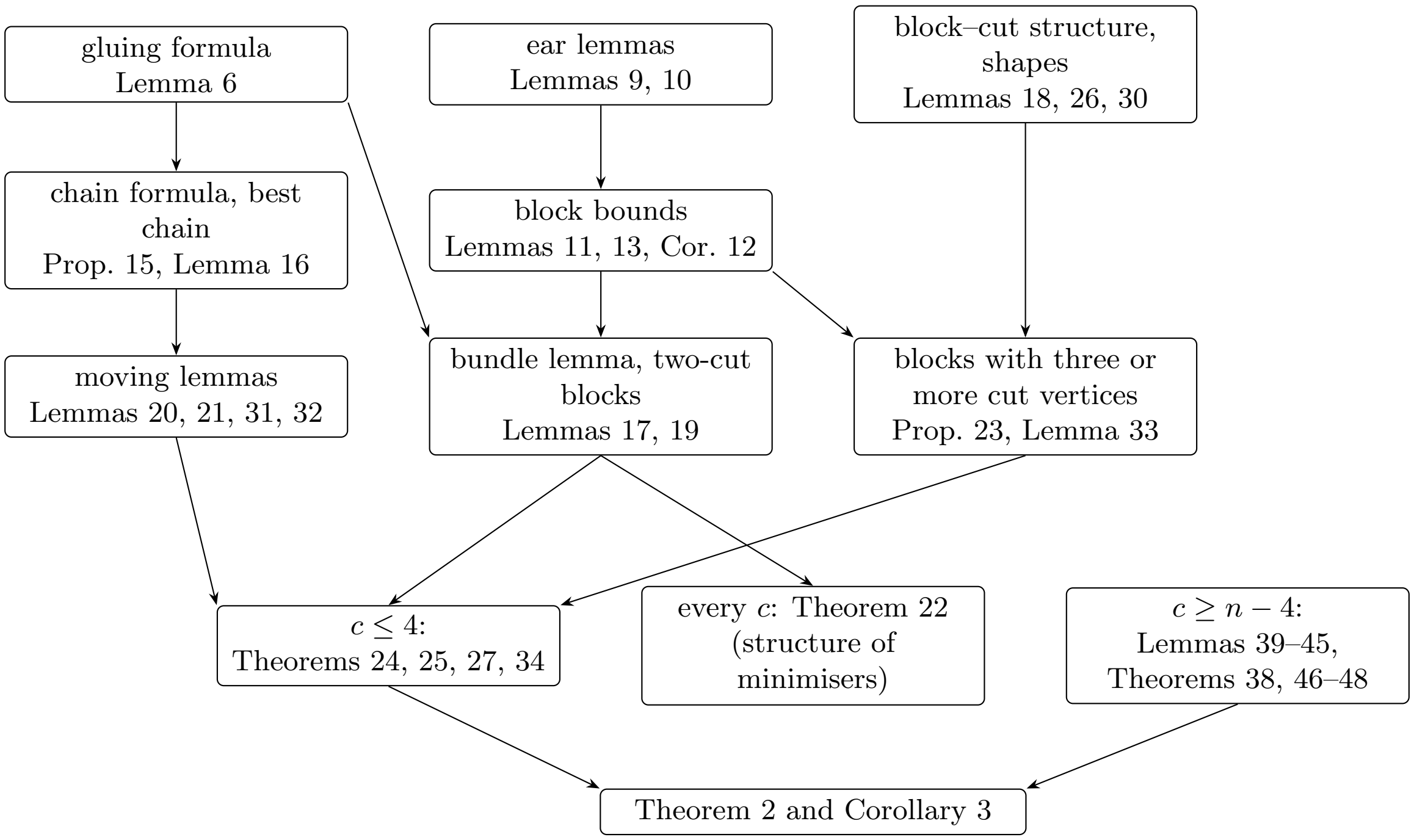

The proofs of Theorem~\ref{s:1.2} for $c\le4$ follow one plan, in five steps. Figure~\ref{fig:roadmap} shows how the intermediate results depend on one another.

\emph{Step 1: a formula for $N$ under gluing.} Every connected graph with a cut vertex is obtained by gluing smaller rooted graphs to a common part, the \emph{core}, at its cut vertices. The gluing formula (Lemma~\ref{s:2.3}) expresses $N$ of the glued graph through two numbers of each attached rooted graph $H$, namely the number $h(H)$ of connected sets through its root and the number $s(H)$ of connected sets avoiding its root, and through the numbers $N(K)_Z$ of connected sets of the core $K$ that contain a given set $Z$ of vertices. In particular $N(G)$ depends on each attached graph $H$ only through $s(H)+R\,h(H)$, where the weight $R\ge1$ counts the connected sets through the root ``on the other side'' (property (G2)).

\emph{Step 2: sharp bounds for one block.} For a 2-connected graph $B$ of order $k$ we bound from below the number of connected sets through one prescribed vertex (Lemma~\ref{s:2.8}) and through two prescribed vertices (Lemma~\ref{s:2.10}), in addition to the total number (Corollary~\ref{s:2.9}). All three bounds are attained by the cycle $C_k$, with the two prescribed vertices opposite to each other. The proofs build the block from a cycle by adding ears (Lemmas~\ref{s:2.6} and \ref{s:2.7}).

\emph{Step 3: local replacements.} Steps 1 and 2 together give operations that change a graph locally, keep its order and its set of cut vertices, and do not increase $N$:

\begin{itemize}
\item the bundle lemma (Lemma~\ref{s:3.1}) replaces all the leaf blocks at a cut vertex by one gadget (a pendant edge, a fork or a cycle), as soon as the weight $R$ of Step 1 exceeds $3$;
\item Lemma~\ref{s:3.3} replaces a block that contains exactly two cut vertices by an edge, or by a cycle in which the two cut vertices are antipodal;
\item the branch lemma (Lemma~\ref{s:3.4}), the middle bundle lemma (Lemma~\ref{s:3.5}), the bead lemma (Lemma~\ref{s:6.2}) and the re-hanging lemma (Lemma~\ref{s:6.3}) move vertices from the middle of the graph into the gadget at one of its two ends.
\end{itemize}

Each operation strictly lowers $N$ unless it changes nothing. This is what gives the uniqueness of the minimisers.

\emph{Step 4: the shape of the block--cut tree.} For a fixed small $c$, the blocks that contain two or more cut vertices can be arranged in only a few ways (Lemma~\ref{s:3.2}): one way for $c=2$, two for $c=3$ (Lemma~\ref{s:5.1}) and four for $c=4$ (Lemma~\ref{s:6.1}). For each shape, either the replacements of Step 3 transform the graph into a chain, or the graph is shown directly to have more connected sets than a chain (Proposition~\ref{s:3.7} and Lemma~\ref{s:6.4}; these are the shapes in which one block contains three or more cut vertices).

\emph{Step 5: the best chain.} The number of connected sets of a chain is given by an explicit formula (Proposition~\ref{s:2.12}), and Lemma~\ref{s:2.13} finds the best chain for $c\le4$. With Step 4 this proves Theorems~\ref{s:4.1}, \ref{s:4.2}, \ref{s:5.2} and \ref{s:6.5}.

The case $c\ge n-4$ (Section~\ref{sec:7}) is treated differently and does not need Steps 2 and 3. A graph with at most four non-cut vertices has very few blocks of order at least $3$ (Lemma~\ref{s:7.3}). We delete edges that lie on cycles, one at a time, in such a way that the cut vertices are kept (Lemmas~\ref{s:7.4} and \ref{s:7.6}); each deletion lowers $N$ by at least one, and by exactly one only if the two ends of the edge are twins (Lemma~\ref{s:7.5}). This reduces the problem to trees with four leaves (the theorem of Li and Wang \cite{LW12} and Lemma~\ref{s:7.8}) and to two explicit families of graphs with a 4-cycle (Lemma~\ref{s:7.7}), and it also gives the next values of $N$ (Lemma~\ref{s:7.9} and Theorems~\ref{s:7.11}, \ref{s:7.12}). Finally, Theorem~\ref{s:3.6} on arbitrary minimisers follows by applying the replacements of Step 3 to a minimiser, together with two simple arguments in which edges are deleted.

\subsection{Relation to earlier work, and organisation}\label{sec:1.7}

Our methods continue those of the earlier papers on this topic by the second author. As in \cite{DO26b}, the main tool is a family of graph transformations that preserve the order and the number of cut vertices and do not increase $N$. It was necessary, however, to generalise and extend most of the main proof steps that were established there in special cases:

\begin{itemize}
\item The gluing formula (Lemma~\ref{s:2.3}) contains as special cases the decompositions used in \cite[proofs of Lemmas~2.3 and 2.6]{DO21} (two roots; a complete core), in \cite[Lemma~3.5]{DO26a} (a core $C_3$ or $C_4$) and in \cite[Lemma~4]{DO26b}, \cite[Lemma~3.6]{DO26a} (a one-vertex core).
\item The block lemmas (Lemmas~\ref{s:2.8} and \ref{s:2.10}) refine \cite[Thm.~2.10]{DO21}, which states that the cycle has the fewest connected sets among the 2-connected graphs of a given order, to the connected sets through one or two prescribed vertices. This refinement is needed as soon as a block carries other parts of the graph at its cut vertices.
\item The chain formula (Proposition~\ref{s:2.12}) unifies the tadpole formula \cite[Lemma~7]{DO22b}, the count for double tadpoles \cite[Prop.~3.5]{DO21}, the count for two cycles sharing a vertex \cite[Lemma~3.6]{DO21} and the formula for $\mathbb T^1(n,p)$ in \cite[proof of Thm.~3.4]{DO21}.
\item The bundle lemma (Lemma~\ref{s:3.1}) extends \cite[Lemma~3.6]{DO21}, which compares two cycles sharing a vertex with one cycle of the same order, to arbitrary leaf blocks and to weights coming from the rest of the graph.
\item The lemmas that move a part of the graph (Lemmas~\ref{s:3.4}, \ref{s:3.5}, \ref{s:6.2} and \ref{s:6.3}) extend the branch-moving lemmas \cite[Lemma~2.4]{DO22a}, \cite[Lemma~3.9]{DO26a} and \cite[Lemma~12]{DO26b}; Lemma~\ref{s:6.3} is \cite[Lemma~3.9]{DO26a} with the pendant edge replaced by an arbitrary rooted graph.
\item Section~\ref{sec:7} extends \cite[Thms.~3.4, 3.11]{DO21}, which treat the graphs with a given number of pendant vertices, and the theorem of Li and Wang \cite{LW12} on trees, to all graphs with $n-4$ cut vertices.
\end{itemize}

The paper is organised as follows. Section~\ref{sec:2} collects the tools: the gluing formula (Lemma~\ref{s:2.3}), the counts for paths and cycles, the chain formula, and two block lemmas, which bound the number of connected sets of a 2-connected graph of order $k$ through one vertex by $1+\binom k2$ (Lemma~\ref{s:2.8}) and through two vertices by $\lfloor(k-1)^2/4\rfloor+1$ (Lemma~\ref{s:2.10}); the notation is summarised in \S\ref{sec:2.7}. Section~\ref{sec:3} turns the tools into local replacements that keep the order and the cut vertices and do not increase $N$ (Lemmas~\ref{s:3.1}--\ref{s:3.5}), derives properties of minimisers (Theorem~\ref{s:3.6}), and excludes a block containing all the cut vertices (Proposition~\ref{s:3.7}). Sections~\ref{sec:4}--\ref{sec:6} treat $c=1,2$, then $c=3$, then $c=4$; there the replacements are applied to every graph, not only to minimisers, and each strictly lowers $N$ unless it changes nothing. Section~\ref{sec:7} treats $c\ge n-4$, and Section~\ref{sec:8} the general case. All identities and inequalities were also checked by computer (\S\ref{sec:8.5}); selected parts of the scripts are reproduced in the Appendix, and the complete scripts are available from the authors. A reader who wants the main line of the argument first may read \S\ref{sec:2.1} and \S\ref{sec:2.3}, take the statements of Lemmas~\ref{s:2.8} and \ref{s:2.10} and of Proposition~\ref{s:2.12} for granted, and continue with Section~\ref{sec:3}.

\section{Preliminaries}\label{sec:2}

\subsection{Notation and basic terms}\label{sec:2.1}

Let $G$ be a graph. We write $V(G)$ and $E(G)$ for its vertex set and its edge set, and $|G|=|V(G)|$ for its \emph{order}. For $S\subseteq V(G)$, $G[S]$ is the subgraph induced by $S$ and $G-S=G[V(G)\setminus S]$; we write $G-v$ for $G-\{v\}$, and $G-e$, $G+xy$ for the graph obtained by deleting the edge $e$, respectively by adding an edge between the non-adjacent vertices $x,y$. As usual, $P_n$, $C_n$, $K_n$ and $K_{1,n}$ denote the path, the cycle and the complete graph of order $n$ and the star with $n$ leaves, and $K_4-e$ is $K_4$ with one edge removed. A vertex $v$ of a connected graph $G$ is a \emph{cut vertex} if $G-v$ is disconnected. A graph is \emph{2-connected} if it is connected, has at least three vertices and has no cut vertex; it is \emph{minimally 2-connected} if, in addition, deleting any one of its edges destroys this property. A \emph{pendant vertex} or \emph{leaf} is a vertex of degree 1. Two vertices of a cycle $C_k$ are \emph{antipodal} if their distance in the cycle is $\lfloor k/2\rfloor$, the largest possible. A connected graph is \emph{unicyclic} if it has as many edges as vertices, and \emph{bicyclic} if it has one edge more.

For $Z\subseteq V(G)$ let $N(G)_Z$ be the number of connected sets of $G$ containing $Z$; so $N(G)_\emptyset=N(G)$, and we write $N(G)_v$, $N(G)_{uv}$ for $Z=\{v\},\{u,v\}$, as in \cite{DO21}. $\mathcal C(G)$ is the family of connected sets of $G$. $\mathcal H(n,c)$ is the set of connected graphs of order $n$ with exactly $c$ cut vertices \cite[\S2]{DO21}. A \emph{rooted graph} $(H,r)$ is a connected graph $H$ with a root $r\in V(H)$, and we put
\[
h(H)=N(H)_r,\qquad s(H)=N(H-r),
\]
the numbers of connected sets through the root and avoiding it. Throughout,
\[
X_a=\binom a2,\qquad \delta_a=[a=3],\qquad T(m)=\binom{m+1}2=X_{m+1},
\]
\[
Q(k)=\Big\lfloor\frac{(k-1)^2}4\Big\rfloor+1,\qquad q_k=Q(k),\qquad p_k=\Big\lfloor\frac{k^2}4\Big\rfloor .
\]
$T(m)=N(P_m)$ is the number of connected sets of a path with $m$ vertices \cite[Lemma~1.1]{DO21}. We use $X_{x+y}=X_x+X_y+xy$ and $Q(m+1)-Q(m)=\lfloor m/2\rfloor$ without comment.

\subsection{Blocks and ear decompositions}\label{sec:2.2}

\begin{fact}[{blocks; e.g. \cite[\S3.1]{Die17}, \cite[p.~769]{DO21}}]\label{s:2.1}
Let $G$ be connected with at least one cut vertex, and recall that a \emph{block} of $G$ is a maximal connected subgraph of $G$ that has no cut vertex of its own. Every block $B$ of $G$ is an induced subgraph that is $K_2$ or 2-connected; every edge of $G$ lies in exactly one block; two blocks share at most one vertex, and a shared vertex is a cut vertex of $G$; a vertex $x$ of $G$ is a cut vertex if and only if it lies in at least two blocks; and the \emph{block--cut tree} of $G$ (with one node for each block $B$ and one node for each cut vertex $x$, the node of $B$ being adjacent to the node of $x$ if $x\in V(B)$) is a tree whose leaves are blocks. A \emph{leaf block} is a block $B$ that contains exactly one cut vertex, and $\sum_B(|B|-1)=|V(G)|-1$, the sum being over all blocks $B$ of $G$.

\end{fact}
\begin{fact}[{Whitney \cite{Whi32}; see \cite[Thms.~4.2.2, 4.2.8]{Wes01}}]\label{s:2.2}
In a 2-connected graph any two vertices lie on a common cycle. If $B$ is 2-connected and $C\subseteq B$ is a cycle, there is an \emph{ear decomposition} $C=B_0\subset B_1\subset\dots\subset B_r=B$, where $B_i=B_{i-1}\cup P_i$ and $P_i$ is a path whose two ends are distinct vertices of $B_{i-1}$ and whose inner vertices (possibly none) are new; every $B_i$ is 2-connected.

The $B_i$ are subgraphs of $B$, not necessarily induced; connected sets of $B_i$ refer to $B_i$.

\end{fact}
\subsection{Gluing}\label{sec:2.3}

\begin{figure}[ht]
\centering
\begin{tikzpicture}[scale=0.9, r/.style={circle,draw,fill=white,inner sep=1.7pt}]
\draw (0,0) ellipse (1.6 and 0.9);
\node at (0,0) {$K$};
\draw[fill=gray!15] (-1.6,0) to[out=120,in=0] (-2.7,1.0) to[out=180,in=180] (-2.9,0.25) to[out=0,in=175] (-1.6,0);
\node at (-2.55,0.62) {$H_1$};
\draw[fill=gray!15] (-1.6,0) to[out=-120,in=0] (-2.7,-1.0) to[out=180,in=180] (-2.9,-0.25) to[out=0,in=-175] (-1.6,0);
\node at (-2.55,-0.62) {$H_2$};
\draw[fill=gray!15] (1.6,0) to[out=45,in=180] (2.9,0.6) to[out=0,in=0] (2.9,-0.6) to[out=180,in=-45] (1.6,0);
\node at (2.75,0) {$H_3$};
\node[r] at (-1.6,0) {};
\node[r] at (1.6,0) {};
\node at (-0.85,0) {\footnotesize $x_1{=}x_2$};
\node at (1.25,0) {\footnotesize $x_3$};
\end{tikzpicture}
\caption{Gluing the rooted graphs $H_1,H_2,H_3$ to the core $K$. The roots of $H_1$ and $H_2$ are identified with the same vertex $x_1=x_2$ of $K$, and the root of $H_3$ with $x_3$; no other vertices are identified and no edges are added.}
\label{fig:gluing}
\end{figure}
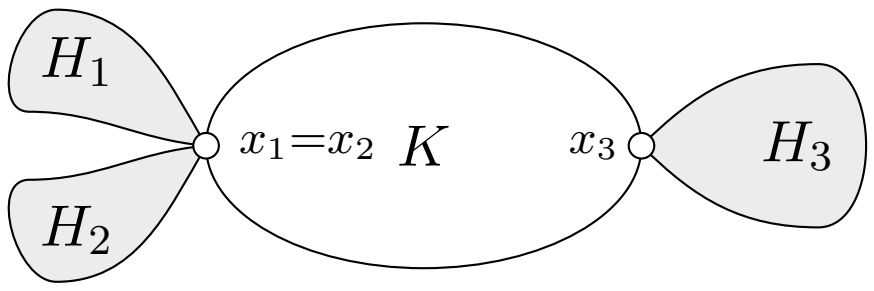

Let $K$ be a connected graph and $(H_1,r_1),\dots,(H_q,r_q)$ rooted graphs. \emph{Gluing} them to $K$ at vertices $x_1,\dots,x_q\in V(K)$ (repetitions allowed) means: take the disjoint union and identify each $r_i$ with $x_i$, with no other identifications and no new edges (Figure~\ref{fig:gluing}). We call $K$ the \emph{core} of the gluing and the $H_i$ its \emph{branches}. Every connected graph with a cut vertex arises in this way, in general in several ways: one may take for the core a single cut vertex, a block, or a union of blocks. (In \S\ref{sec:3.2} the word core is reserved for one particular choice.) For $x\in V(K)$ put $h_x=\prod_{i:\,x_i=x}h(H_i)$ (an empty product is $1$) and $y_x=h_x-1\ge0$.

\begin{lemma}[{gluing}]\label{s:2.3}
For the glued graph $G$:

(a) $N(G)=\sum_{i=1}^q s(H_i)+\sum_{X\in\mathcal C(K)}\prod_{x\in X}h_x$;

(b) for $z\in V(K)$, $N(G)_z=\sum_{X\in\mathcal C(K),\,X\ni z}\prod_{x\in X}h_x$;

(c) $\sum_{X\in\mathcal C(K)}\prod_{x\in X}h_x=\sum_{Z\subseteq V(K)}N(K)_Z\prod_{x\in Z}y_x$.

\end{lemma}
This decomposition is standard. For particular cores it appears in \cite[proofs of Lemmas~2.3 and 2.6]{DO21} (two roots; a complete core), \cite[Lemma~3.5]{DO26a} (a core $C_3$ or $C_4$) and \cite[Lemma~4]{DO26b}, \cite[Lemma~3.6]{DO26a} (a one-vertex core); the analogue of (b) and (c) for connected subgraphs that need not be induced is \cite[Prop.~2.4]{PR25}. We give the short argument for the general form.

\begin{proof}
Let $W_i=V(H_i)\setminus\{r_i\}$. Every edge of $G$ lies in $K$ or in one $H_i$. Hence $x_i$ is the only vertex outside $W_i$ that has a neighbour in $W_i$; in particular there is no edge between $W_i$ and $W_j$ for $i\ne j$, and the edges of $G$ with both ends in $V(K)$ are the edges of $K$.

Let $S\in\mathcal C(G)$ and $X=S\cap V(K)$. If $X=\emptyset$, then $S$ lies in a single set $W_i$, because there are no edges between different sets $W_i$; so $S$ is a connected set of $H_i-r_i$.

Now let $X\ne\emptyset$. We claim that $X\in\mathcal C(K)$. If $X$ consists of one vertex, this is clear. If $X$ has at least two vertices, let $a,b\in X$ be distinct and let $P$ be a path from $a$ to $b$ in $G[S]$. Suppose that $P$ contains a vertex $w\in W_i$ for some $i$. Following $P$ from $w$ towards $a$, and also from $w$ towards $b$, we must leave $W_i$, since $a,b\notin W_i$; and each time the first vertex outside $W_i$ is $x_i$, the only vertex outside $W_i$ with a neighbour in $W_i$. So $x_i$ would occur twice on $P$, which is impossible for a path. Hence all the vertices of $P$ lie in $V(K)$, so $P$ is a path in $K[X]$; as $a,b$ were arbitrary, $X$ is connected in $K$.

Next, let $x_i\in X$. Every vertex $w\in S\cap W_i$ is joined to $x_i$ by a path in $G[S]$, and by the same observation the part of this path from $w$ up to the first vertex outside $W_i$ ends at $x_i$ and lies in $V(H_i)$ (we identify $r_i$ with $x_i$). So $S\cap V(H_i)$ is a connected set of $H_i$ containing $r_i$. Finally, if $x_i\notin X$, then $S\cap W_i=\emptyset$: a path in $G[S]$ from a vertex of $W_i$ to a vertex of $X$ would pass through $x_i$, which is not in $S$.

Conversely, choose $X\in\mathcal C(K)$ and, for every $i$ with $x_i\in X$, a connected set $S_i$ of $H_i$ containing $r_i$. The union of $X$ and these sets $S_i$ is a connected set of $G$, and by the above every connected set of $G$ that meets $V(K)$ is obtained exactly once in this way. For a given $X$ there are $\prod_{x\in X}h_x$ choices. Together with the connected sets that avoid $V(K)$, which number $\sum_is(H_i)$, this gives (a); taking only the sets $X$ that contain $z$ gives (b). For (c), write $h_x=1+y_x$, expand $\prod_{x\in X}(1+y_x)=\sum_{Z\subseteq X}\prod_{x\in Z}y_x$ and exchange the two sums: a set $Z\subseteq V(K)$ occurs once for every $X\in\mathcal C(K)$ with $Z\subseteq X$, that is, $N(K)_Z$ times. 
\end{proof}

We use three consequences.

(G1) \emph{One-vertex core} (\cite[Lemma~4]{DO26b}, \cite[Lemma~3.6]{DO26a}). If $K=\{v\}$, then $N(G)=\sum_is(H_i)+\prod_ih(H_i)$ and $N(G)_v=\prod_ih(H_i)$.

(G2) \emph{Dependence on one root.} Fix $x\in V(K)$ and let $F_x$ be the rooted graph formed by the $H_i$ with $x_i=x$, glued together at their roots (so $h(F_x)=h_x$ and $s(F_x)=\sum_{x_i=x}s(H_i)$ by (G1)). Then
\[
N(G)=s(F_x)+R_x\,h(F_x)+A_x,\qquad R_x=\sum_{X\in\mathcal C(K),\,X\ni x}\ \prod_{z\in X\setminus\{x\}}h_z ,
\]
where $R_x$ and $A_x$ do not depend on $F_x$. By (b), $R_x=N(G^-_x)_x$, where $G^-_x$ is $G$ with $F_x$ removed except for $x$: $R_x$ is the number of connected sets through $x$ ``on the other side''.

(G3) $N(G)$ is increasing in every $h_x$ and in every $s(H_i)$.

By Fact~\ref{s:2.1}, the decompositions of a graph into blocks used below are gluings.

\subsection{Paths and cycles}\label{sec:2.4}

\begin{lemma}[{\cite[Thm.~4 and the sentence after it]{DO22b}; for trees, Sz\'ekely and Wang \cite{SW05}}]\label{s:2.4}
A connected graph $H$ of order $m\ge1$ has $N(H)\ge T(m)$, with equality if and only if $H$ is a path.

\end{lemma}
\begin{lemma}[{cycle counts}]\label{s:2.5}
Let $k\ge3$ and $S\subseteq V(C_k)$ with $|S|=\ell\ge1$, and let $g_1,\dots,g_\ell\ge0$ be the numbers of vertices in the $\ell$ gaps of $C_k$ between cyclically consecutive vertices of $S$ (for $\ell=1$ there is one gap, $g_1=k-1$). Then
\[
N(C_k)_S=1+\sum_{i=1}^\ell T(g_i).
\]
In particular $N(C_k)_v=1+X_k$, $N(C_k-v)=X_k$ and $N(C_k)=k^2-k+1$, and for $u,v$ at distance $d$ ($1\le d\le k/2$), $N(C_k)_{uv}=1+\binom d2+\binom{k-d}2$. This is minimised exactly at $d=\lfloor k/2\rfloor$ ($u,v$ \emph{antipodal}), where it equals $Q(k)$.

\end{lemma}
\begin{proof}
The connected proper subsets of $V(C_k)$ are the arcs \cite[proof of Lemma~6]{DO22b}, so the connected sets containing $S$ are $V(C_k)$ and the complements of the nonempty intervals of a single gap; a gap with $g$ vertices has $T(g)$ such intervals. The values for one vertex and for the whole cycle are \cite[Lemma~1.2]{DO21} and \cite[Lemma~6]{DO22b}. For $S=\{u,v\}$ the gaps have $d-1$ and $k-d-1$ vertices. With $f(d)=\binom d2+\binom{k-d}2$ we have $f(d)-f(d+1)=k-2d-1>0$ for $1\le d\le\lfloor k/2\rfloor-1$, so the minimum over $1\le d\le\lfloor k/2\rfloor$ is attained only at $\lfloor k/2\rfloor$; there $f=j(j-1)$ if $k=2j$ and $f=j^2$ if $k=2j+1$, which is $\lfloor(k-1)^2/4\rfloor$ in both cases. 
\end{proof}

(The analogue of the two-vertex statement for $F$ is \cite[Lemma~3.2]{PR25}.)

\emph{The graphs $A_k(u,v)$.} Blocks that contain exactly two cut vertices of a graph play a special role in this paper, because the rest of the graph is attached to such a block at two vertices only. Their extremal form is the following. For $k\ge2$ let $A_k(u,v)$ be the edge $uv$ if $k=2$, and the cycle $C_k$ with two marked vertices $u,v$ that are antipodal if $k\ge3$. So $A_k(u,v)$ is simply an edge or a cycle; the notation records the two marked vertices, at which other parts of a graph will be attached. In Lemma~\ref{s:3.3} we show that a block of order $k$ whose only cut vertices are $u$ and $v$ can always be replaced by $A_k(u,v)$ without increasing $N$. We shall need the following values:
\begin{equation}\label{eq:2.1}
N(A_k)_{uv}=q_k,\qquad N(A_k)_v-N(A_k)_{uv}=p_k,\qquad N(A_k-u-v)=q_k-1,
\end{equation}
and $N(A_k)_u=N(A_k)_v=p_k+q_k=1+X_k$, $N(A_k)=k^2-k+1$. They follow from Lemma~\ref{s:2.5}. Indeed, let $k\ge3$. The first identity in eq.~\eqref{eq:2.1} is the last statement of Lemma~\ref{s:2.5}. Removing $u$ and $v$ from the cycle leaves two paths, with $\lfloor k/2\rfloor-1$ and $\lceil k/2\rceil-1$ vertices; their connected sets are exactly the intervals of the two gaps that are counted in Lemma~\ref{s:2.5}, so $N(A_k-u-v)=N(C_k)_{uv}-1=q_k-1$. The second identity says that $1+X_k-Q(k)=\lfloor k^2/4\rfloor$, which is checked separately for $k$ even and $k$ odd. For $k=2$ we have $q_2=p_2=1$, and the three identities read $1=1$, $2-1=1$ and $0=0$.

\subsection{The block lemmas}\label{sec:2.5}

\begin{lemma}[{trivial counts}]\label{s:2.6}
Let $B'$ be 2-connected of order $k'$ and $Z\subseteq V(B')$.

(i) $N(B')_Z\ge k'-|Z|+1$.

(ii) For distinct $x,y\in V(B')$, at least $k'-|Z|+1$ connected sets of $B'$ contain $Z$ and meet $\{x,y\}$.

\end{lemma}
\begin{proof}
$V(B')$ and the $k'-|Z|$ sets $V(B')\setminus\{q\}$, $q\notin Z$, are connected (as $B'-q$ is connected) and contain $Z$; this is (i). For (ii), if $\{x,y\}\cap Z\ne\emptyset$ use (i). Otherwise take $V(B')$, $V(B')\setminus\{x\}$, $V(B')\setminus\{y\}$ and the sets $V(B')\setminus\{q\}$ with $q\notin Z\cup\{x,y\}$: these are $3+k'-|Z|-2$ sets. 
\end{proof}

\begin{lemma}[{ear step}]\label{s:2.7}
Let $B'$ be a graph, $Z\subseteq V(B')$, and $B=B'\cup P$, where $P=xw_1\cdots w_ty$ ($t\ge1$) is a path with $x\ne y\in V(B')$ and new inner vertices $W=\{w_1,\dots,w_t\}$. Put $\beta_x=N(B')_{Z\cup\{x\}}$, $\beta_y=N(B')_{Z\cup\{y\}}$, $\beta_{xy}=N(B')_{Z\cup\{x,y\}}$, and let $\gamma_{xy}$ be the number of connected sets of $B'$ that contain $Z$ and meet $\{x,y\}$. Then the number of connected sets of $B$ that contain $Z$ and meet $W$ is at least
\begin{equation}\label{eq:2.2}
(t-1)(\beta_x+\beta_y)+\gamma_{xy}+\tbinom{t-1}2\beta_{xy}.
\end{equation}
Moreover, a subset of $V(B')$ is connected in $B$ if and only if it is connected in $B'$.

\end{lemma}
\begin{proof}
The path $P$ adds no edge between two vertices of $V(B')$, because $t\ge1$. So for every $S\subseteq V(B')$ the induced subgraphs $B[S]$ and $B'[S]$ are the same graph, which is the last sentence of the lemma.

For the bound we list connected sets of $B$ of the form $T'\cup U$, where $T'$ is a connected set of $B'$ that contains $Z$ and $U$ is a nonempty subset of $W$. Every such set contains $Z$ and meets $W$. It also determines its two parts, since $T'=(T'\cup U)\cap V(B')$ and $U=(T'\cup U)\cap W$; so two sets of this form are equal only if they have the same $T'$ and the same $U$. Recall that on the path $P$ the vertex $w_1$ is adjacent to $x$, the vertex $w_t$ is adjacent to $y$, and $w_i$ is adjacent to $w_{i+1}$ for $1\le i<t$. We use four kinds of sets $U$.

(i) \emph{An initial segment:} $U=\{w_1,\dots,w_i\}$ with $1\le i\le t-1$, together with any $T'$ that contains $x$. The segment induces a path, and the edge $xw_1$ joins it to $T'$, so $T'\cup U$ is connected. There are $t-1$ choices of $i$ and $\beta_x$ choices of $T'$.

(ii) \emph{A final segment:} $U=\{w_j,\dots,w_t\}$ with $2\le j\le t$, together with any $T'$ that contains $y$. Here the edge $w_ty$ joins the segment to $T'$. This gives $(t-1)\beta_y$ sets.

(iii) \emph{Both ends of the ear, with a gap between them:} $U=\{w_1,\dots,w_i\}\cup\{w_j,\dots,w_t\}$ with $i\ge1$ and $i+2\le j\le t$, together with any $T'$ that contains both $x$ and $y$. The first segment is joined to $T'$ at $x$ and the second at $y$; so $T'\cup U$ is connected, although $U$ alone is not. The omitted vertices $w_{i+1},\dots,w_{j-1}$ form a nonempty interval of the path $w_2\cdots w_{t-1}$, and a path with $t-2$ vertices has $T(t-2)=\binom{t-1}2$ nonempty intervals (none if $t\le2$). So there are $\binom{t-1}2\beta_{xy}$ sets of this kind.

(iv) \emph{The whole ear:} $U=W$, together with any $T'$ that contains $x$ or $y$. Then $W$, which induces a path, is joined to $T'$ by the edge $xw_1$ or by the edge $w_ty$. This gives $\gamma_{xy}$ sets.

Sets $U$ of different kinds are different: those in (i) contain $w_1$ but not $w_t$, those in (ii) contain $w_t$ but not $w_1$, those in (iii) contain $w_1$ and $w_t$ but not all of $W$, and in (iv) $U=W$. Within one kind, different parameters $i$, $j$ give different sets $U$. Hence all the sets listed are pairwise distinct, and their number is the sum in eq.~\eqref{eq:2.2}. 
\end{proof}

\begin{lemma}[{one root}]\label{s:2.8}
Let $B$ be 2-connected of order $k\ge3$ and $v\in V(B)$. Then

(a) $N(B)_v\ge1+X_k$;

(b) $N(B-v)\ge X_k$;

(c) if $B$ is not a cycle, then (a) or (b) is strict.

For $B=C_k$ both are equalities.

\end{lemma}
(Part (b) is Lemma~\ref{s:2.4} applied to $B-v$. The analogue of (a) for $F$, with equality only for the cycle, is \cite[Prop.~3.1]{PR25}; for $N$ this stronger form fails, since in $K_4-e$ a vertex of degree 2 lies in $7=1+X_4$ connected sets. This is why (c) is stated as it is.)

\begin{proof}
(a) By Fact~\ref{s:2.2} take a cycle $C$ through $v$ and an ear decomposition $C=B_0\subset\dots\subset B_r=B$. We show $N(B_i)_v\ge1+X_{|B_i|}$ by induction on $i$; the case $i=0$ is Lemma~\ref{s:2.5}. If $P_i$ is a single edge, then $|B_i|=|B_{i-1}|$ and the count can only grow. Otherwise let $k'=|B_{i-1}|\ge3$ and let $t\ge1$ be the number of inner vertices of $P_i$. The connected sets of $B_i$ through $v$ are those of $B_{i-1}$ (Lemma~\ref{s:2.7}, last sentence) and those meeting $W$. Apply Lemma~\ref{s:2.7} with $Z=\{v\}$, and Lemma~\ref{s:2.6} to $B_{i-1}$: $\beta_x,\beta_y\ge k'-1$, $\gamma_{xy}\ge k'$, $\beta_{xy}\ge1$. So there are at least
\[
2(t-1)(k'-1)+k'+\tbinom{t-1}2=tk'+\tbinom t2+(t-1)(k'-3)\ \ge\ X_{k'+t}-X_{k'}
\]
new sets, and $N(B_i)_v\ge 1+X_{k'}+(X_{k'+t}-X_{k'})$.

(b) $B-v$ is connected of order $k-1$; apply Lemma~\ref{s:2.4}.

(c) If (b) is an equality, then $B-v$ is a path $x_1\cdots x_{k-1}$ (Lemma~\ref{s:2.4}). Its ends have degree 1 in $B-v$ and degree at least 2 in $B$, so $v$ is adjacent to $x_1$ and $x_{k-1}$, and $B$ is the cycle $C=vx_1\cdots x_{k-1}v$ plus some edges $vx_i$, $1<i<k-1$. If there is such an edge, then $\{v,x_i\}$ is connected in $B$ but not in $C$, while every connected set of $C$ is connected in $B$; so $N(B)_v\ge N(C)_v+1=2+X_k$. The values for the cycle are Lemma~\ref{s:2.5}. 
\end{proof}

\begin{corollary}[{\cite[Thm.~2.10]{DO21}; uniqueness as stated in \cite[Thm.~9]{DO26b}}]\label{s:2.9}
Every 2-connected graph $B$ of order $k$ has $N(B)\ge k^2-k+1$, with equality if and only if $B\cong C_k$.

\end{corollary}
(Lemma~\ref{s:2.8} gives a second proof, since $N(B)=N(B)_v+N(B-v)$.)

\begin{lemma}[{two roots}]\label{s:2.10}
Let $B$ be 2-connected of order $k\ge3$ and $u\ne v\in V(B)$. Then $N(B)_{uv}\ge Q(k)$. For $B=C_k$, equality holds if and only if $u,v$ are antipodal.

\end{lemma}
\begin{proof}
By Fact~\ref{s:2.2} take a cycle $C$ through $u$ and $v$ and an ear decomposition starting at $C$. We show $N(B_i)_{uv}\ge Q(|B_i|)$ by induction on $i$. By Lemma~\ref{s:2.5}, $N(C)_{uv}\ge Q(|C|)$. An ear that is a single edge keeps the order and can only add sets. For an ear with $t\ge1$ inner vertices added to $B_{i-1}$ of order $k'$, the old sets survive (Lemma~\ref{s:2.7}, last sentence); apply Lemma~\ref{s:2.7} with $Z=\{u,v\}$; Lemma~\ref{s:2.6} gives $\beta_x,\beta_y\ge k'-2$, $\gamma_{xy}\ge k'-1$, $\beta_{xy}\ge1$, so with $t'=t-1\ge0$ there are at least $L=2t'(k'-2)+(k'-1)+\binom{t'}2$ new sets. We need $L\ge Q(k'+t)-Q(k')=\sum_{i=0}^{t'}\lfloor (k'+i)/2\rfloor$. The right side is at most $\frac{(t'+1)k'}2+\frac{t'(t'+1)}4$, and
\[
4L-2(t'+1)k'-t'(t'+1)=t'^2+t'(6k'-19)+2k'-4\ \ge\ t'^2-t'+2>0\qquad(k'\ge3).
\]
The statement about cycles is Lemma~\ref{s:2.5}. 
\end{proof}

\begin{remark}[{equality cases}]\label{s:2.11}
Equality in Lemma~\ref{s:2.10} does not force a cycle: in $K_4-e$ the two non-adjacent vertices $u,v$ have $N_{uv}=3=Q(4)$. (For $F$, the corresponding bound is strict for every non-cycle \cite[Prop.~3.3]{PR25}.) Wherever cycles must be identified (Lemma~\ref{s:3.3}), we use Corollary~\ref{s:2.9}. For three or more roots, Lemma~\ref{s:2.6}(i) gives $N(B)_Z\ge k-|Z|+1$; in particular $N(B)_{uvz}\ge k-2$. We only use $N(B)_Z\ge1$ for $|Z|\ge3$; \S\ref{sec:8.3} discusses the natural sharper bound.
\end{remark}

\subsection{Gadgets and chains}\label{sec:2.6}

The gadgets $E_a$ of \S\ref{sec:1.2} are rooted graphs with $a-1$ non-root vertices, none of which is a cut vertex, and
\begin{equation}\label{eq:2.3}
h(E_a)=1+X_a,\qquad s(E_a)=X_a-\delta_a\qquad(a\ge1).
\end{equation}
(For $a\ge4$, $N(C_a)_v=1+X_a$ is \cite[Lemma~1.2]{DO21} (also \cite[Lemma~2.5]{DO22a}), and $C_a-v$ is the path $P_{a-1}$ with $X_a$ connected sets \cite[Lemma~1.1]{DO21}. For $a\le3$ by inspection: $(h,s)=(1,0),(2,1),(4,2)$.) For comparison, a triangle through the root has $(h,s)=(4,3)$ and a $4$-cycle through the root $(7,6)$.

Two remarks on terminology. First, in the chains of \S\ref{sec:1.2} only the gadgets $E_a$ with $a\ge2$ occur; from now on we also allow $a=1$, where the gadget is the root alone and gluing it changes nothing. Second, the next proposition is stated for arbitrary rooted graphs $F_a$, $F_b$ at the two ends of the path, not only for the gadgets $E_a$, $E_b$. We use the word \emph{end piece} for such a rooted graph. This more general form is needed later (for example in Lemma~\ref{s:7.7}), and the chain $\mathrm{Ch}(a,c,b)$ is the special case $F_a=E_a$, $F_b=E_b$.

\begin{proposition}[{chain formula}]\label{s:2.12}
Let $c\ge1$, and glue rooted graphs (end pieces) $(F_a,r_a)$ at $x_1$ and $(F_b,r_b)$ at $x_c$ of the path $x_1\cdots x_c$ (both at $x_1$ if $c=1$), with $h_a=h(F_a)$, $s_a=s(F_a)$ and similarly for $b$. Then
\begin{equation}\label{eq:2.4}
N=s_a+s_b+\tbinom{c-1}2+(c-1)(h_a+h_b)+h_ah_b.
\end{equation}
In particular, for $a,b\ge2$, $N(\mathrm{Ch}(a,c,b))$ is given by eq.~\eqref{eq:1.1}, and $\mathrm{Ch}(a,c,b)$ has exactly the cut vertices $x_1,\dots,x_c$.

\end{proposition}
\begin{proof}
Apply Lemma~\ref{s:2.3}(a) with the path as core. Its connected sets are its intervals: $\binom{c-1}2$ of them avoid $x_1$ and $x_c$, $c-1$ contain $x_1$ but not $x_c$, $c-1$ the reverse, and one, the whole path, contains both (for $c=1$ only the term $h_ah_b$ remains). With eq.~\eqref{eq:2.3}, $s_a+s_b=X_a+X_b-\delta_a-\delta_b$ and $(c-1)(2+X_a+X_b)+(1+X_a)(1+X_b)=2c-1+c(X_a+X_b)+X_aX_b$; adding the two gives eq.~\eqref{eq:1.1}. The non-root vertices of the gadgets are not cut vertices, and each $x_i$ separates the graph, since $a,b\ge2$. 
\end{proof}

The special cases of eq.~\eqref{eq:1.1} are known: $a=2$, $b\ge4$ is the tadpole formula \cite[Lemma~7]{DO22b}; $a,b\ge4$ is the count in the proof of \cite[Prop.~3.5]{DO21} ($c\ge2$) and in \cite[Lemma~3.6]{DO21} ($c=1$); $a,b\in\{2,3\}$ is the formula for $N(\mathbb T^1(n,p))$ in the proof of \cite[Thm.~3.4]{DO21}. For $a=2$ we write
\begin{equation}\label{eq:2.5}
\tau_c(n)=\tbinom{c-1}2+3c+(c+2)X_{n-c},\qquad N(\mathrm{Ch}(2,c,n-c))=\tau_c(n)-\delta_{n-c}.
\end{equation}
In particular $N(\mathrm{Ch}(2,c,n-c))\le\tau_c(n)$.

\begin{lemma}[{comparison of chains}]\label{s:2.13}
Let $c\ge1$, $\sigma=n-c+2$, and $g(a)=N(\mathrm{Ch}(a,c,\sigma-a))$ for $2\le a\le\sigma-2$.

(a) If $\sigma\ge7$ (that is, $n-c\ge5$), then for $2\le a\le\lfloor\sigma/2\rfloor-1$,
\begin{equation}\label{eq:2.6}
g(a+1)-g(a)=(\sigma-2a-1)\Big(\frac{a(\sigma-a-1)}2-(c+1)\Big)+\varepsilon_a,
\end{equation}
where $\varepsilon_2=-1$, $\varepsilon_3=1$ and $\varepsilon_a=0$ for $a\ge4$.

(b) If $1\le c\le4$ and $n\ge\max(2c+3,c+5)$, then $g$ is strictly increasing on $2\le a\le\lfloor\sigma/2\rfloor$. Hence $M(n,c)=N(\mathrm{Ch}(2,c,n-c))=\tau_c(n)$, attained only by the tadpole.

(c) For $1\le c\le4$ and $c+2\le n<\max(2c+3,c+5)$, $M(n,c)$ is attained by exactly one chain, namely $\mathrm{Ch}(2,c,2)$ ($n=c+2$), $\mathrm{Ch}(2,c,3)$ ($n=c+3$), $\mathrm{Ch}(3,c,3)$ ($n=c+4$), $\mathrm{Ch}(3,c,4)$ ($n=c+5$) and $\mathrm{Ch}(3,c,5)$ ($n=c+6$); the values are listed in the proof.

\end{lemma}
\begin{proof}
(a) Let $b=\sigma-a$ and $\varphi(a,b)=\binom{c-1}2+2c-1+(c+1)(X_a+X_b)+X_aX_b$. Using $X_{a+1}=X_a+a$ and $X_{b-1}=X_b-(b-1)$,
\[
\begin{aligned}\varphi(a+1,b-1)-\varphi(a,b)&=(c+1)(a-b+1)+\tfrac12a(b-1)(b-a-1)\\&=(b-a-1)\Big(\frac{a(b-1)}2-(c+1)\Big).\end{aligned}
\]
The correction is $\varepsilon_a=\delta_a+\delta_b-\delta_{a+1}-\delta_{b-1}$. As $a\le\lfloor\sigma/2\rfloor-1$, we have $b-1\ge a+1$, and $b-1\ge4$ when $a=2$ (since $\sigma\ge7$); so $\varepsilon_2=-\delta_3=-1$, $\varepsilon_3=\delta_3=1$, and $\varepsilon_a=0$ for $a\ge4$.

(b) Here $\sigma\ge7$. At $a=2$, eq.~\eqref{eq:2.6} gives $g(3)-g(2)=(n-c-3)(n-2c-2)-1$, which is at least $c\cdot1-1\ge1$ if $c\ge2$ and $n\ge2c+3$, and at least $(n-4)^2-1\ge3$ if $c=1$ and $n\ge6$. For $3\le a\le\lfloor\sigma/2\rfloor-1$ we have $\sigma-2a-1\ge1$, $\sigma-a-1\ge a+1\ge4$, so $a(\sigma-a-1)/2\ge6>c+1$, and $\varepsilon_a\ge0$; so every step is positive. The value at $a=2$ is given by eq.~\eqref{eq:2.5}, with $\delta_{n-c}=0$ as $n-c\ge5$.

(c) By eq.~\eqref{eq:1.1}: for $c=1$: $n=3$: $6$; $n=4$: $11$; $n=5$: $(2,4),(3,3)$ give $21,20$. For $c=2$: $n=4$: $10$; $n=5$: $17$; $n=6$: $(2,4),(3,3)$ give $30,28$. For $c=3$: $n=5$: $15$; $n=6$: $24$; $n=7$: $(2,4),(3,3)$ give $40,37$; $n=8$: $(2,5),(3,4)$ give $60,59$. For $c=4$: $n=6$: $21$; $n=7$: $32$; $n=8$: $(2,4),(3,3)$ give $51,47$; $n=9$: $(2,5),(3,4)$ give $75,72$; $n=10$: $(2,6),(3,5),(4,4)$ give $105,104,106$. 
\end{proof}

For $c\ge5$ the steps with $a\ge3$ need not be positive, and the optimal chain changes with $c$ (\S\ref{sec:8.1}).

\subsection{Summary of notation}\label{sec:2.7}

For the convenience of the reader, the main notation of the paper is collected here.

{\small
\renewcommand{\arraystretch}{1.15}
\def\theHtable{notation}
\begin{longtable}{@{}p{0.27\textwidth}p{0.68\textwidth}@{}}
\hline
$N(G)$, $\mathcal C(G)$ & number and family of the connected sets of $G$ (\S\ref{sec:1.1}, \S\ref{sec:2.1})\\
$N(G)_Z$, $N(G)_v$, $N(G)_{uv}$ & number of connected sets of $G$ that contain $Z$, resp.\ $v$, resp.\ $u$ and $v$\\
$F(G)$ & number of connected subgraphs of $G$, induced or not (\S\ref{sec:1.4})\\
$\mathcal H(n,c)$ & connected graphs of order $n$ with exactly $c$ cut vertices\\
$(H,r)$, $h(H)$, $s(H)$ & rooted graph with root $r$; $h(H)=N(H)_r$ and $s(H)=N(H-r)$\\
$X_a$, $\delta_a$, $T(m)$ & $X_a=\binom a2$; $\delta_a=1$ if $a=3$ and $0$ otherwise; $T(m)=\binom{m+1}2=N(P_m)$\\
$Q(k)=q_k$, $p_k$ & $Q(k)=\lfloor(k-1)^2/4\rfloor+1$ and $p_k=\lfloor k^2/4\rfloor$\\
$E_a$ & gadget with $a$ vertices: a pendant edge ($a=2$), a fork ($a=3$), a cycle $C_a$ ($a\ge4$) (\S\ref{sec:1.2})\\
$\mathrm{Ch}(a,c,b)$, $M(n,c)$ & chain: the path $x_1\cdots x_c$ with $E_a$ at $x_1$ and $E_b$ at $x_c$; least value of $N$ among the chains with $n$ vertices and $c$ cut vertices (\S\ref{sec:1.2})\\
$\tau_c(n)$ & $\binom{c-1}2+3c+(c+2)\binom{n-c}2$, the value of the tadpole $\mathrm{Ch}(2,c,n-c)$ for $n-c\ne3$, see \eqref{eq:2.5}\\
$K$, $h_x$, $y_x$, $R_x$ & core of a gluing; $h_x$ is the product of $h(H_i)$ over the branches at $x$, and $y_x=h_x-1$; $R_x$ is the weight in (G2) (\S\ref{sec:2.3})\\
$A_k(u,v)$ & the edge $uv$ ($k=2$) or the cycle $C_k$ with $u,v$ antipodal ($k\ge3$) (\S\ref{sec:2.4})\\
$Y(a,k)$, $Z(a,k)$ & branches formed by $E_a$ and $A_k$ (\S\ref{sec:3.3}, \S\ref{sec:6.1})\\
$\lambda(F)$, $\Psi_R(\lambda)$ & partition of a flower $F$ and the associated lower bound (\S\ref{sec:3.1})\\
$F_r$, $m_r$, $j_B$ & flower at the cut vertex $r$ and its size; number of cut vertices in the block $B$ (\S\ref{sec:3.2})\\
$\mathbb T^1(n,p)$ & Li--Wang tree with $n$ vertices and $p$ leaves (\S\ref{sec:1.2})\\
$M_n$, $\mathbb T^1_n$, $\mathbb T^2_n$, $\Delta_n$, $D_n(3;3)$, $\mathrm{PC}(\alpha,\beta)$ & the value $(n^2+5n-10)/2$ and the graphs with $n-4$ cut vertices defined in \S\ref{sec:7.2}\\
$\mu_\ell(m)$ & least value of $\sum_{i=1}^{\ell}T(g_i)$ over $g_1+\dots+g_\ell=m$ (\S\ref{sec:8.3})\\
\hline
\end{longtable}
\addtocounter{table}{-1}
}

\section{Reductions and the structure of minimisers}\label{sec:3}

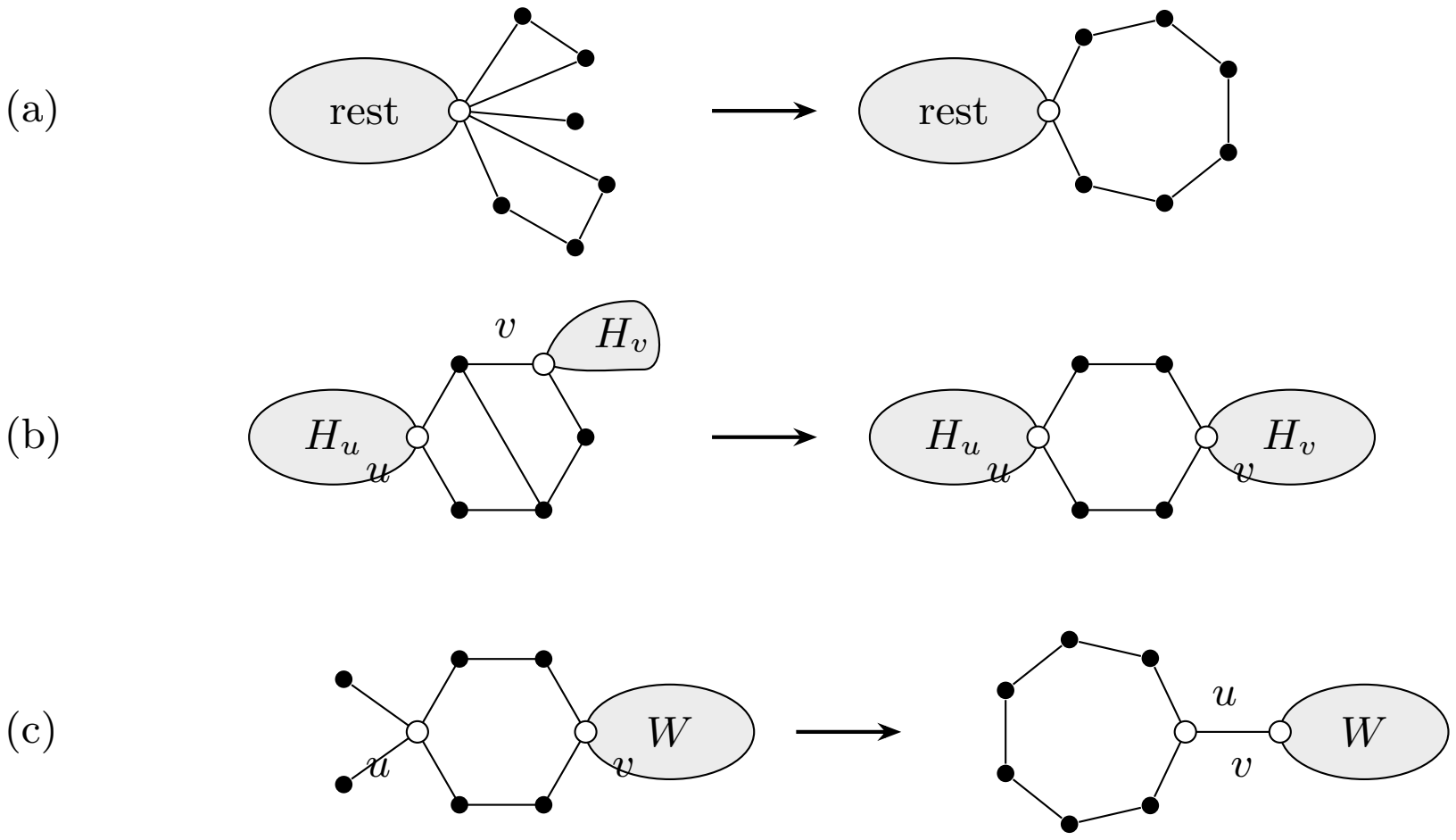
\begin{figure}[ht]
\centering
\begin{tikzpicture}[scale=0.78, v/.style={circle,fill,inner sep=1.3pt}, r/.style={circle,draw,fill=white,inner sep=1.6pt}, blob/.style={draw,fill=gray!15}, >={Stealth[length=5pt]}]
\node[anchor=west] at (-3.6,0) {\footnotesize (a)};
\draw[blob] (0,0) ellipse (0.9 and 0.5); \node at (0,0) {\footnotesize rest};
\node[v] (t1) at (1.5,0.9) {}; \node[v] (t2) at (2.1,0.5) {};
\node[v] (p1) at (2.0,-0.1) {};
\node[v] (c1) at (1.3,-0.9) {}; \node[v] (c2) at (2.0,-1.3) {}; \node[v] (c3) at (2.3,-0.7) {};
\draw (0.9,0)--(t1)--(t2)--(0.9,0) (0.9,0)--(p1) (0.9,0)--(c1)--(c2)--(c3)--(0.9,0);
\node[r] at (0.9,0) {};
\draw[->,thick] (3.3,0)--(4.3,0);
\draw[blob] (5.6,0) ellipse (0.9 and 0.5); \node at (5.6,0) {\footnotesize rest};
\foreach \a/\n in {129/a,77/b,26/c,-26/d,-77/e,-129/f} \node[v] (\n) at ([shift={(7.4,0)}]\a:0.9) {};
\draw (6.5,0)--(a)--(b)--(c)--(d)--(e)--(f)--(6.5,0);
\node[r] at (6.5,0) {};
\begin{scope}[yshift=-3.1cm]
\node[anchor=west] at (-3.6,0) {\footnotesize (b)};
\draw[blob] (-0.3,0) ellipse (0.8 and 0.45); \node at (-0.3,0) {\footnotesize $H_u$};
\foreach \a/\n in {180/h0,120/h1,60/h2,0/h3,-60/h4,-120/h5} \coordinate (\n) at ([shift={(1.3,0)}]\a:0.8);
\draw[blob] (h2) to[out=75,in=180] ++(0.85,0.6) to[out=0,in=0] ++(0.1,-0.65) to[out=180,in=-15] (h2);
\node at ([shift={(0.75,0.28)}]h2) {\footnotesize $H_v$};
\draw (h0)--(h1)--(h2)--(h3)--(h4)--(h5)--(h0) (h1)--(h4);
\foreach \n in {h1,h3,h4,h5} \node[v] at (\n) {};
\node[r,label=below left:{\footnotesize $u$}] at (h0) {}; \node[r,label=above left:{\footnotesize $v$}] at (h2) {};
\draw[->,thick] (3.3,0)--(4.3,0);
\begin{scope}[xshift=5.9cm]
\draw[blob] (-0.3,0) ellipse (0.8 and 0.45); \node at (-0.3,0) {\footnotesize $H_u$};
\foreach \a/\n in {180/k0,120/k1,60/k2,0/k3,-60/k4,-120/k5} \coordinate (\n) at ([shift={(1.3,0)}]\a:0.8);
\draw[blob] (2.9,0) ellipse (0.8 and 0.45); \node at (2.9,0) {\footnotesize $H_v$};
\draw (k0)--(k1)--(k2)--(k3)--(k4)--(k5)--(k0);
\foreach \n in {k1,k2,k4,k5} \node[v] at (\n) {};
\node[r,label=below left:{\footnotesize $u$}] at (k0) {}; \node[r,label=below right:{\footnotesize $v$}] at (k3) {};
\end{scope}
\end{scope}
\begin{scope}[yshift=-5.9cm]
\node[anchor=west] at (-3.6,0) {\footnotesize (c)};
\node[v] (l1) at (-0.2,0.5) {}; \node[v] (l2) at (-0.2,-0.5) {};
\foreach \a/\n in {180/g0,120/g1,60/g2,0/g3,-60/g4,-120/g5} \coordinate (\n) at ([shift={(1.3,0)}]\a:0.8);
\draw[blob] (2.9,0) ellipse (0.8 and 0.45); \node at (2.9,0) {\footnotesize $W$};
\draw (l1)--(g0)--(l2) (g0)--(g1)--(g2)--(g3)--(g4)--(g5)--(g0);
\foreach \n in {g1,g2,g4,g5} \node[v] at (\n) {};
\node[r,label=below left:{\footnotesize $u$}] at (g0) {}; \node[r,label=below right:{\footnotesize $v$}] at (g3) {};
\draw[->,thick] (4.1,0)--(5.1,0);
\begin{scope}[xshift=7.3cm]
\foreach \a/\n in {51/m1,103/m2,154/m3,-154/m4,-103/m5,-51/m6} \node[v] (\n) at ([shift={(-0.4,0)}]\a:0.9) {};
\draw (0.5,0)--(m1)--(m2)--(m3)--(m4)--(m5)--(m6)--(0.5,0) (0.5,0)--(1.4,0);
\draw[blob] (2.2,0) ellipse (0.8 and 0.45); \node at (2.2,0) {\footnotesize $W$};
\node[r,label=above right:{\footnotesize $u$}] at (0.5,0) {}; \node[r,label=below left:{\footnotesize $v$}] at (1.4,0) {};
\end{scope}
\end{scope}
\end{tikzpicture}
\caption{The basic replacements; each keeps the order and the cut vertices (white) and does not increase $N$. (a) The bundle lemma (Lemma~\ref{s:3.1}) replaces the leaf blocks at a cut vertex, here a triangle, a pendant edge and a $4$-cycle, by one gadget with the same number of vertices, here $E_7$. (b) Lemma~\ref{s:3.3} replaces a block whose only cut vertices are $u$ and $v$ by a cycle of the same order in which $u$ and $v$ are antipodal. (c) The branch lemma (Lemma~\ref{s:3.4}) moves the inner vertices of such a cycle into the gadget at its far end: $Y(3,6)$ becomes $Y(7,2)$.}
\label{fig:replace}
\end{figure}

In this section we turn the counting tools of Section~\ref{sec:2} into \emph{replacements}: operations that change a graph locally, keep its order and its cut vertices, and do not increase $N$. Figure~\ref{fig:replace} shows the three basic ones. In every case the gluing formula reduces the comparison of the two graphs to a comparison of the numbers $h$ and $s$ of the part that is changed, weighted by a number $R$ that depends only on the rest of the graph.

\subsection{Flowers and the bundle lemma}\label{sec:3.1}

A \emph{flower} with root $r$ is a rooted graph $F$ all of whose blocks contain $r$; its \emph{size} is $m=|V(F)|-1$. If its blocks have orders $k_1,\dots,k_\ell$, then $\lambda(F)=\{k_1-1,\dots,k_\ell-1\}$ is a partition of $m$ (a multiset of positive integers with sum $m$), and by (G1)
\[
h(F)=\prod_iN(B_i)_r,\qquad s(F)=\sum_iN(B_i-r).
\]
The gadget $E_{m+1}$ is a flower of size $m$, with $\lambda(E_{m+1})=\{1\}$, $\{1,1\}$ or $\{m\}$ for $m=1$, $m=2$ or $m\ge3$. For a partition $\lambda=\{\lambda_1,\dots,\lambda_\ell\}$ and $R>0$ put
\[
\Psi_R(\lambda)=\sum_iT(\lambda_i)+R\prod_i\big(1+T(\lambda_i)\big).
\]

\begin{lemma}[{bundle lemma}]\label{s:3.1}
Let $F$ be a flower of size $m\ge1$ and $R>0$.

(a) $s(F)+R\,h(F)\ge\Psi_R(\lambda(F))$, with equality if and only if every block of $F$ is $K_2$ or a cycle.

(b) If $R>2$, then $s(F)+R\,h(F)\ge\min\{\Psi_R(\{m\}),\Psi_R(1^m)\}$, and equality holds only if $F$ is a single edge, a cycle $C_{m+1}$ through $r$, or $m$ pendant edges at $r$.

(c) If $R>3$, or $R=3$ and $m\ne3$, then
\[
s(F)+R\,h(F)\ \ge\ s(E_{m+1})+R\,h(E_{m+1})=X_{m+1}-\delta_{m+1}+R\,(1+X_{m+1}),
\]
with equality if and only if $F\cong E_{m+1}$. If $R=3$ and $m=3$, equality holds exactly for $F=C_4$ and for three pendant edges (both give $27$).

\end{lemma}
(Related: \cite[Lemma~3.6]{DO21} shows that two cycles sharing a vertex have more connected sets than one cycle of the same order, which is the merging step below without the factor $R$. The analogue for $F$ of the conclusion that a cyclic leaf block does not share its cut vertex with another leaf block is \cite[Lemma~4.8]{PR25}.)

\begin{proof}
(a) By Fact~\ref{s:2.1} the blocks are $K_2$ or 2-connected, so by Lemma~\ref{s:2.8}, $N(B_i)_r\ge1+T(\lambda_i)$ and $N(B_i-r)\ge T(\lambda_i)$, with equality in both if and only if $B_i$ is $K_2$ or a cycle (for $k_i=2,3$ there is nothing else). A strict inequality in one factor or summand is not cancelled, since all factors are at least $2$ and $R>0$.

(b) Let $x,y$ be two parts of $\lambda$ and $\Pi\ge1$ the product of $1+T(\cdot)$ over the other parts. Since $T(x+y)=T(x)+T(y)+xy$ and $1+T(x+y)-(1+T(x))(1+T(y))=xy\big(1-\frac{(x+1)(y+1)}4\big)$, \emph{merging} $x,y$ into one part $x+y$ changes $\Psi_R$ by
\[
xy\Big[1-R\,\Pi\Big(\tfrac{(x+1)(y+1)}4-1\Big)\Big].
\]
If $\{x,y\}\ne\{1,1\}$, then $\frac{(x+1)(y+1)}4-1\ge\frac12$, so for $R>2$ merging strictly lowers $\Psi_R$. A partition other than $\{m\}$ and $1^m$ has at least two parts, one of them at least $2$; merging repeatedly until one part is left strictly lowers $\Psi_R$ and ends at $\{m\}$. So $\Psi_R(\lambda)>\Psi_R(\{m\})$ for every such $\lambda$, and (b) follows from (a).

(c) For $m=1$ there is only one flower. For $m=2$: $\Psi_R(1,1)=2+4R<3+4R=\Psi_R(2)$, for every $R>0$. For $m\ge3$:
\[
\begin{aligned}\Psi_R(1^m)-\Psi_R(m)&=R\big(2^m-1-T(m)\big)-\big(T(m)-m\big)\\&\ge\ R\tbinom m3-\tbinom m2=\tbinom m2\Big(\frac{R(m-2)}3-1\Big),\end{aligned}
\]
as $2^m-1-T(m)=\sum_{j\ge3}\binom mj$; this is positive if $R>3$, or if $R=3$ and $m\ge4$, and for $R=3$, $m=3$ the difference is exactly $3\cdot1-3=0$. By (b) the minimum is therefore attained only by the flowers with $\lambda=\lambda(E_{m+1})$ whose blocks are edges or cycles, that is, by $E_{m+1}$ (and, for $R=3$, $m=3$, also by three pendant edges). The value is $\Psi_R(\lambda(E_{m+1}))=s(E_{m+1})+R\,h(E_{m+1})$ by eq.~\eqref{eq:2.3}. 
\end{proof}

The threshold in (c) is sharp: at $R=3$, $m=3$ three pendant edges tie with $C_4$.

\subsection{The block--cut structure}\label{sec:3.2}

Let $G$ be connected with $c\ge2$ cut vertices. A block is \emph{inner} if it contains at least two cut vertices, and $j_B$ denotes the number of cut vertices in a block $B$. For a cut vertex $r$, a \emph{leaf block at $r$} is a leaf block whose cut vertex is $r$, and the \emph{flower at $r$}, $F_r$, is the union of the leaf blocks at $r$ ($F_r=\{r\}$ if there is none); its size is $m_r$. The \emph{core} $K$ is the union of the inner blocks.

\begin{lemma}\label{s:3.2}
Let $c\ge2$ and $G\in\mathcal H(n,c)$.

(a) $\sum_{B\text{ inner}}(j_B-1)=c-1$.

(b) Every cut vertex that lies in exactly one inner block has a nonempty flower, and there are at least two such cut vertices.

(c) $K$ is a connected induced subgraph of $G$; the flowers are pairwise disjoint and meet $K$ only in their roots; and $G$ is obtained by gluing each flower $F_r$ to $K$ at $r$. In particular $n=|K|+\sum_rm_r$.

(d) Let $R_r$ be the coefficient of (G2) at $r$ for this gluing. If there are at least two inner blocks, then $R_r\ge4$ for every cut vertex $r$. If there is only one inner block, then $R_r\ge1+2^{c-1}$ for every cut vertex $r$. These bounds hold whatever the flowers are, as long as the flowers in (b) are nonempty.

\end{lemma}
\begin{proof}
Let $\mathcal T$ be the block--cut tree and $\mathcal T'$ the tree obtained by deleting its leaves. The leaves of $\mathcal T$ are the leaf blocks (Fact~\ref{s:2.1}), so $\mathcal T'$ consists of the $c$ cut vertices and the $\beta$ inner blocks, and an inner block keeps all its $j_B$ neighbours. These are all the edges of $\mathcal T'$, so $c+\beta-1=\sum_{B\text{ inner}}j_B$, which is (a).

(b) A cut vertex lies in at least two blocks; if only one of them is inner, another is a leaf block at it. By (a) there is an inner block, so $\mathcal T'$ has at least three nodes and at least two leaves; inner blocks have degree $j_B\ge2$ in $\mathcal T'$, so its leaves are cut vertices, each lying in exactly one inner block.

(c) A vertex of $K$ that lies in a leaf block $L$ lies in two blocks, so it is a cut vertex, hence the cut vertex of $L$. So every leaf block meets $K$ only in its cut vertex, and an edge with both ends in $K$ cannot lie in a leaf block; it lies in an inner block, so $K$ is induced. $K$ is connected because $\mathcal T'$ is. Leaf blocks at different cut vertices are disjoint, since two blocks meet only in a cut vertex. As every edge lies in exactly one block, $G$ is the gluing described.

(d) By (G2), $R_r=\sum_X\prod_{z\in X\setminus\{r\}}h_z$ over the connected sets $X$ of $K$ through $r$, where $h_z=h(F_z)\ge1$, and $h_z\ge2$ if $F_z$ is nonempty ($F_z$ contains $\{z\}$ and $\{z,z'\}$ for a neighbour $z'$ of $z$ in $F_z$). Every cut vertex has a neighbour in $\mathcal T'$, that is, it lies in an inner block. Suppose there are at least two inner blocks, and let $B_r$ be an inner block containing $r$. The sets $\{r\}$, $V(B_r)$ and $V(K)$ are distinct connected sets of $K$ through $r$ ($V(B_r)\ne V(K)$, since another inner block has at least two vertices and meets $B_r$ in at most one). By (b), $V(K)$ contains a cut vertex $z\ne r$ with a nonempty flower. So $R_r\ge1+1+2=4$. If $B$ is the only inner block, then $K=B$ contains all $c$ cut vertices, each with a nonempty flower by (b), and the sets $\{r\}$ and $V(B)$ give $R_r\ge1+\prod_{z\ne r}h_z\ge1+2^{c-1}$. 
\end{proof}

\subsection{Blocks with two cut vertices, and branches}\label{sec:3.3}

\begin{lemma}[{two-cut blocks}]\label{s:3.3}
Let $G$ be a connected graph and $B$ a block of $G$ of order $k\ge3$ that contains exactly two cut vertices $u,v$ of $G$. Let $G'$ be obtained by replacing $B$ by $A_k(u,v)$. Then $G'$ has the same order and the same cut vertices as $G$, and $N(G')\le N(G)$, with equality if and only if $B$ is a cycle in which $u,v$ are antipodal.

\end{lemma}
\begin{proof}
Delete the node $B$ from the block--cut tree. Since $u,v$ are the only cut vertices in $B$, what remains consists of a subtree containing $u$ and a subtree containing $v$; let $H_u$ ($H_v$) be the union of the blocks in the first (second) subtree, rooted at $u$ ($v$). The vertices of $B$ other than $u,v$ lie in no other block, $H_u\cap H_v=\emptyset$, and $G$ is the gluing of the core $B$ with $H_u$ at $u$ and $H_v$ at $v$. As $u,v$ are cut vertices, $H_u$ and $H_v$ have at least two vertices, so $y_u=h(H_u)-1\ge1$ and $y_v\ge1$. By Lemma~\ref{s:2.3}(a),(c),
\[
N(G)=s(H_u)+s(H_v)+N(B)+y_uN(B)_u+y_vN(B)_v+y_uy_vN(B)_{uv},
\]
and the same holds for $G'$ with $A_k(u,v)$ in place of $B$. (For pendant paths at $u$ and $v$ this is the formula in the proof of \cite[Lemma~2.3]{DO21}.) By Corollary~\ref{s:2.9}, Lemma~\ref{s:2.8}(a) and Lemma~\ref{s:2.10}, each of the four counts of $B$ is at least its value for $A_k(u,v)$, namely $k^2-k+1$, $1+X_k$, $1+X_k$, $Q(k)$ by eq.~\eqref{eq:2.1}. So $N(G')\le N(G)$. Equality needs $N(B)=k^2-k+1$, so $B$ is a cycle (Corollary~\ref{s:2.9}), and then $N(B)_{uv}=Q(k)$, so $u,v$ are antipodal (Lemma~\ref{s:2.5}). The vertices of $A_k(u,v)$ other than $u,v$ are not cut vertices of $G'$, and $u,v$ still separate $H_u$, $H_v$ from the rest; vertices outside $B$ keep their status, since $H_u$ and $H_v$ are unchanged. 
\end{proof}

(The antipodal cycle does not minimise every count one might write down; for instance $N(B-v)_u=N(B)_u-N(B)_{uv}$ is largest for antipodal $u,v$. The lemma works because the expansion of Lemma~\ref{s:2.3}(c) only involves the counts $N(B)_Z$, all of which the antipodal cycle minimises at once.)

\emph{Branches.} For $a\ge1$ and $k\ge2$ let $Y(a,k)$ be the rooted graph, with root $v$, obtained by gluing $E_a$ at $u$ to $A_k(u,v)$. It has $a+k-2$ non-root vertices, and
\begin{equation}\label{eq:3.1}
h(Y(a,k))=p_k+q_k(1+X_a),\qquad s(Y(a,k))=X_a-\delta_a+(1+X_a)\,p_k+q_k-1.
\end{equation}
In particular $h(Y(a,2))=2+X_a$ and $s(Y(a,2))=2X_a+1-\delta_a$. (Apply Lemma~\ref{s:2.3}(b) to the core $A_k$ with $E_a$ at $u$: $N(Y)_v=N(A_k)_v+X_aN(A_k)_{uv}$. Apply Lemma~\ref{s:2.3}(a) to the core $A_k-v$, a path through $u$, with $E_a$ at $u$: $s=s(E_a)+N(A_k-u-v)+(1+X_a)N(A_k-v)_u$, where $N(A_k-v)_u=N(A_k)_u-N(A_k)_{uv}=p_k$. Then use eq.~\eqref{eq:2.1}.)

\begin{lemma}[{branch lemma}]\label{s:3.4}
Let $a\ge2$, $k\ge3$, $t=k-2$ and $R\ge3$. Then
\[
s(Y(a,k))+R\,h(Y(a,k))\ >\ s(Y(a+t,2))+R\,h(Y(a+t,2)).
\]
Consequently, if $G$ is the gluing at $v$ of $Y(a,k)$ and a rooted graph $W$ with $h(W)\ge3$, then replacing $Y(a,k)$ by $Y(a+k-2,2)$ keeps the order and the cut vertices and strictly decreases $N$. That is, the $k-2$ vertices of $A_k(u,v)$ other than $u,v$ are better placed in the end gadget.

\end{lemma}
\begin{proof}
Use $X_k=X_t+1+2t$, $X_{a+t}=X_a+X_t+at$, $p_k+q_k=1+X_k$ and eq.~\eqref{eq:3.1} with $p_2=q_2=1$:
\[
\begin{aligned}h(Y(a,k))-h(Y(a+t,2))&=(q_k-1)X_a-(a-2)t,\\
s(Y(a,k))-s(Y(a+t,2))&=X_a(p_k-1)-X_t-2t(a-1)-\delta_a+\delta_{a+t} .\end{aligned}
\]
Since $q_k-1=\lfloor(t+1)^2/4\rfloor\ge t$ (as $(t+1)^2/4-t=(t-1)^2/4$), the first difference is at least $t(X_a-a+2)=t(a^2-3a+4)/2\ge t>0$. So with $R\ge3$ the left side minus the right side is at least
\[
(s-s')+3(h-h')=X_a(p_k+3q_k-4)-X_t-t(5a-8)-\delta_a+\delta_{a+t},
\]
where $s,h$ and $s',h'$ denote the values for $Y(a,k)$ and $Y(a+t,2)$. Now $p_k+3q_k-4=(p_k+q_k-2)+2(q_k-1)\ge X_t+2t+2t$, so this is at least
\[
(X_a-1)X_t+t(4X_a-5a+8)-\delta_a=(X_a-1)X_t+t(2a^2-7a+8)-\delta_a\ \ge\ 2t-1\ \ge\ 1,
\]
since $2a^2-7a+8\ge2$ for $a\ge2$. For the consequence, (G1) gives $N(G)=s(Y)+s(W)+h(Y)h(W)$; take $R=h(W)$. In both graphs $u$ and $v$ are cut vertices, the other vertices of $Y$ are not, and a vertex of $W-v$ is a cut vertex if and only if it is one of $W$. 
\end{proof}

\begin{lemma}[{middle bundle}]\label{s:3.5}
Let $(W,z)$ be a rooted graph, $a\ge2$ and $d\ge2$. Let $G$ be the edge $yz$ with $E_a$ glued at $y$ and $E_d$ and $W$ glued at $z$, and let $G'$ be the edge $yz$ with $E_{a+d-1}$ glued at $y$ and $W$ glued at $z$. Put $r=d-1$ and $E=X_r(1+X_a)+r(2+X_a-a)\ge1$. Then
\[
N(G)-N(G')=(h(W)-3)\,E+\Lambda(a,r),
\]
\[
\Lambda(a,r)=X_r(2+3X_a)+\tfrac12r(3a-7)(a-2)-\delta_a+\delta_{a+r}-\delta_{r+1}\ \ge\ 0,
\]
with $\Lambda(a,r)=0$ only for $(a,r)=(3,1)$. In particular $N(G)>N(G')$ whenever $h(W)\ge4$, and also when $h(W)=3$ and $(a,d)\ne(3,2)$. If $W$ has at least two vertices, $G$ and $G'$ have the same cut vertices.

\end{lemma}
(This is of the same kind as the branch-moving lemmas \cite[Lemma~2.4]{DO22a}, \cite[Lemma~3.9]{DO26a} and \cite[Lemma~12]{DO26b}, but not a special case of them: the moved vertices change the shape of the gadget they join.)

\begin{proof}
By (G1) at $z$ and eq.~\eqref{eq:3.1},
\[
\begin{aligned}N(G)&=s(Y(a,2))+s(E_d)+s(W)+h(Y(a,2))\,h(E_d)\,h(W),\\
N(G')&=s(Y(a+r,2))+s(W)+h(Y(a+r,2))\,h(W).\end{aligned}
\]
With $X_d=X_r+r$ and $X_{a+r}=X_a+X_r+ar$,
\[
h(Y(a,2))h(E_d)-h(Y(a+r,2))=(2+X_a)(1+X_r+r)-(2+X_a+X_r+ar)=E,
\]
\[
s(Y(a,2))+s(E_d)-s(Y(a+r,2))=-X_r-2ar+r-\delta_a+\delta_{a+r}-\delta_{r+1}.
\]
So $N(G)-N(G')=h(W)E-X_r-2ar+r-\delta_a+\delta_{a+r}-\delta_{r+1}$, and writing $h(W)=3+(h(W)-3)$ gives the identity, since $3E-X_r-2ar+r=X_r(2+3X_a)+r(3X_a-5a+7)$ and $3X_a-5a+7=\frac12(3a-7)(a-2)$. For $\Lambda\ge0$: if $a=2$, then $\Lambda=5X_r+\delta_{r+2}-\delta_{r+1}$, which is $1$, $4$ for $r=1,2$ and at least $15$ for $r\ge3$; if $a=3$, then $\Lambda=11X_r+r-1-\delta_{r+1}$, which is $0$ for $r=1$ and positive for $r\ge2$; if $a\ge4$, then $\frac12(3a-7)(a-2)\ge5$ and $\Lambda\ge5r-1>0$. Finally $E\ge1$, as $r\ge1$ and $2+X_a-a=\frac12(a^2-3a+4)\ge1$. In both graphs $y$ and (if $|W|\ge2$) $z$ are cut vertices, the non-root vertices of the gadgets are not, and the vertices of $W-z$ keep their status. 
\end{proof}

\subsection{The structure of minimisers}\label{sec:3.4}

\begin{theorem}\label{s:3.6}
Let $c\ge1$ and let $G$ minimise $N$ on $\mathcal H(n,c)$.

\begin{enumerate}
\item Every block of $G$ is $K_2$ or minimally 2-connected. Hence $|E(G)|\le2n-4$.
\item Every leaf block is $K_2$ or a cycle of length at least $4$.
\item Every block containing exactly two cut vertices is $K_2$ or a cycle in which those two vertices are antipodal.
\item Every block of order at least $3$ contains a non-cut vertex.
\item If $c\ge2$, the leaf blocks at any cut vertex form a single edge, a single cycle, or at least two pendant edges.
\end{enumerate}

\end{theorem}
(The first sentence of 1 is remarked in \cite[p.~781]{DO21}. The analogues of 2 and 5 for $F$ are \cite[Lemmas~4.4, 4.5]{PR25} and \cite[Lemma~4.8]{PR25}.)

\begin{proof}
1. Let $B$ be a 2-connected block and $e=xy\in E(B)$ an edge such that $B-e$ is still 2-connected. Then $B-e$ is a block of $G-e$ and the other blocks are unchanged, so $G-e$ has the same cut vertices as $G$ (the converse of \cite[Lemma~2.1]{DO21}); and every connected set of $G-e$ is connected in $G$, while $\{x,y\}$ is not connected in $G-e$, so $N(G-e)<N(G)$ (compare \cite[p.~790]{DO21}). Hence every 2-connected block of $G$ is minimally 2-connected. A minimally 2-connected graph of order $k\ge4$ has at most $2k-4$ edges (Dirac \cite{Dir67}, Plummer \cite{Plu68}), and $K_2$, $K_3$ have $2k-3$ edges; so $|E(B)|\le2|B|-3$ for every block. By Fact~\ref{s:2.1}, $\sum_B(|B|-1)=n-1$, and there are at least two blocks as $c\ge1$; so $|E(G)|\le2(n-1)-2=2n-4$.

2. Let $B$ be a leaf block at $u$ of order $k\ge3$, and $H$ the rest of $G$, rooted at $u$. By Lemma~\ref{s:2.3}(a) with core $B$, $N(G)=s(H)+N(B-u)+h(H)\,N(B)_u$. If $B$ is not a cycle, replacing $B$ by $C_k$ through $u$ keeps the cut vertices and, by Lemma~\ref{s:2.8}(c), strictly lowers $N$. If $B$ is a triangle, replacing it by a fork (two pendant edges at $u$) keeps the cut vertices and $N(B)_u=4$, and lowers $N(B-u)$ from $3$ to $2$. Both contradict minimality.

3. This is Lemma~\ref{s:3.3}.

4. Suppose every vertex of a block $B$ of order at least $3$ is a cut vertex, and replace $B$ by a spanning tree of $B$, giving $G'$. Every vertex $x\in B$ is still a cut vertex, because $G'-x$ is a spanning subgraph of $G-x$. A vertex $y\notin B$ that is not a cut vertex of $G$ is not one of $G'$, since a path in $G-y$ through edges of $B$ can be rerouted through the tree, which spans $V(B)$. So $c(G')=c(G)$, and $N(G')<N(G)$ because an edge of $B$ outside the tree (there is one, $B$ containing a cycle) has its two ends connected in $G$ but not in $G'$.

5. Let $u$ be a cut vertex with flower $F_u$ of size $m\ge1$. By Lemma~\ref{s:3.2}(d), $R_u\ge3$. By (G2), $N(G)=s(F_u)+R_uh(F_u)+A_u$. Replacing $F_u$ by any flower of size $m$ whose blocks are edges or cycles keeps the order and the cut vertices ($u$ lies in an inner block, so it remains a cut vertex). Both $\{m\}$ and $1^m$ are realised by such flowers, so by minimality and Lemma~\ref{s:3.1}(b) (with $R_u>2$), $F_u$ is an edge, a cycle or a set of $m\ge2$ pendant edges. 
\end{proof}

Parts 1--4 are not used in the proofs of Sections~\ref{sec:4}--\ref{sec:6}, which apply the replacements of §\S\S\ref{sec:3.1}--\ref{sec:3.3} to every graph in $\mathcal H(n,c)$ and not only to minimisers. Part 1 justifies the restricted computer searches of \S\ref{sec:8.5}, and parts 2--4 are used for $c=n-3$ (Theorem~\ref{s:7.2}).

\subsection{A block containing all the cut vertices}\label{sec:3.5}

\begin{proposition}\label{s:3.7}
Let $c\ge3$ and let $G\in\mathcal H(n,c)$ have a block $B$ that contains all $c$ cut vertices. Then
\[
N(G)>\tau_c(n)\ge N(\mathrm{Ch}(2,c,n-c))\ge M(n,c).
\]
So for every $c\ge3$ no minimiser has such a block.

\end{proposition}
\begin{proof}
Another inner block would contain two cut vertices, both in $B$, and two blocks share at most one vertex; so $B$ is the only inner block. By Lemma~\ref{s:3.2}, every cut vertex $r$ carries a nonempty flower $F_r$, and $R_r\ge1+2^{c-1}\ge5$. By Lemma~\ref{s:3.1}(c), applied at each $r$ in turn, we may replace every $F_r$ by a gadget $E_{a_r}$, $a_r\ge2$, without increasing $N$ (the bound $R_r\ge5$ stays valid, gadgets having $h\ge2$). Let $k=|B|\ge c$, $y_r=X_{a_r}\ge1$, and let $e_\ell$ be the elementary symmetric polynomials of the $y_r$. By Lemma~\ref{s:2.3}(a),(c), Corollary~\ref{s:2.9}, Lemma~\ref{s:2.8}(a), Lemma~\ref{s:2.10} and $N(B)_Z\ge1$ for $|Z|\ge3$,
\[
N(G)\ \ge\ L_c:=\sum_r(X_{a_r}-\delta_{a_r})+(k^2-k+1)+(1+X_k)e_1+Q(k)e_2+\sum_{\ell=3}^ce_\ell ,
\]
where $n=k+\sum_r(a_r-1)$. We show $L_c>\tau_c(n)$ by induction on $\sum_ra_r$.

\emph{Base} (all $a_r=2$, $n=k+c$). Then $y_r=1$, $e_\ell=\binom c\ell$, $k^2-k+1=2X_k+1$, and
\[
L_c-\tau_c(n)=\tbinom c2(Q(k)-1)+2^c-\tbinom{c-1}2-2c\ \ge\ 2^c-c-1>0,
\]
using $Q(k)\ge2$ and $\binom c2-\binom{c-1}2=c-1$.

\emph{Step.} Raise one $a_r=a$ to $a+1$; primes refer to the other $c-1$ roots. Then $n$ and $n-c$ grow by one and $\tau_c$ grows by $(c+2)(n-c)$, where $n-c=(k-c)+(a-1)+\sum'(a_z-1)$. The term $X_{a_r}-\delta_{a_r}$ grows by $a-\delta_{a+1}+\delta_a\ge a-1$, and $y_r$ grows by $a$; $L_c$ is affine in $y_r$ with slope at least $(1+X_k)+Q(k)e'_1+e'_2$. With $a\ge2$ and $Q(k)\ge2$,
\[
\Delta L_c-\Delta\tau_c\ \ge\ \big[a(X_k-c)+c+1-(c+2)(k-c)\big]+\big[4e'_1+2e'_2-(c+2)\textstyle\sum'(a_z-1)\big].
\]
The first bracket is at least $k^2-(c+3)k+c^2+c+1$ (use $a\ge2$ and $X_k\ge X_c\ge c$), which is positive, its discriminant being $-(3c-5)(c+1)<0$. For the second, $y_zy_{z'}\ge\frac12(y_z+y_{z'})$ gives $e'_2\ge\frac{c-2}2e'_1$, so the bracket is at least $(c+2)\sum'(X_{a_z}-a_z+1)\ge0$.

Finally $\tau_c(n)\ge N(\mathrm{Ch}(2,c,n-c))\ge M(n,c)$ by eq.~\eqref{eq:2.5}. 
\end{proof}

For $c=3$ the first bracket is at least $k^2-6k+13=(k-3)^2+4$. The proof needs only $N(B)_Z\ge1$ for $|Z|\ge3$, because the slack is large; see \S\ref{sec:8.3} for the sharper bound one would expect.

\section{One and two cut vertices}\label{sec:4}

The two smallest cases already show the method. For one cut vertex the graph is a flower, and only the bundle lemma is needed. For two cut vertices there is exactly one block that contains both, and the replacements of Section~\ref{sec:3} turn the graph into a chain.

\begin{theorem}[{$c=1$}]\label{s:4.1}
Let $n\ge3$. The minimum of $N$ over $\mathcal H(n,1)$ is $M(n,1)$, attained only by $P_3$ ($n=3$), $K_{1,3}=\mathrm{Ch}(2,1,3)$ ($n=4$), $K_{1,4}=\mathrm{Ch}(3,1,3)$ ($n=5$), and for $n\ge6$ by $\mathrm{Ch}(2,1,n-1)$, the cycle $C_{n-1}$ with a pendant vertex, with
\[
\min_{\mathcal H(n,1)}N=3\tbinom{n-1}2+3\qquad(n\ge6).
\]
\end{theorem}

(The value is \cite[Lemma~7]{DO22b} with $q=1$. The analogue for $F$ is \cite[Thm.~4.7]{PR25}.)

\begin{proof}
Let $x$ be the cut vertex of $G\in\mathcal H(n,1)$. Every block contains a cut vertex, hence $x$, so $G$ is a flower with root $x$, of size $m=n-1$ and with at least two blocks. By (G1), $N(G)=N(G-x)+N(G)_x=s(G)+h(G)$, so by Lemma~\ref{s:3.1}(a) with $R=1$,
\[
N(G)\ \ge\ \Phi(\lambda):=\Psi_1(\lambda)=\sum_iT(\lambda_i)+\prod_i\big(1+T(\lambda_i)\big),\qquad\lambda=\lambda(G),
\]
with equality if and only if every block is $K_2$ or a cycle. Every partition of $m$ with at least two parts is realised in $\mathcal H(n,1)$ with equality, by edges and cycles. So we must minimise $\Phi$ over the partitions of $m$ with at least two parts, and the minimisers of $N$ are the realisations by edges and cycles of the minimising partitions.

\emph{At least three parts.} Merging two parts $x,y$ changes $\Phi$ by $xy[1-\Pi((x+1)(y+1)/4-1)]$ (proof of Lemma~\ref{s:3.1}(b)), where now $\Pi\ge2$ since some other part remains. This is negative whenever $(x+1)(y+1)\ge8$, and the result still has at least two parts. So a minimising partition with at least three parts has $(x+1)(y+1)\le6$ for any two parts: all parts are $1$, except at most one part $2$. And $\Phi(2,1^{m-2})=(m+1)+2^m>m+2^m=\Phi(1^m)$.

\emph{Two parts.} For $2\le a\le b$ with $a+b=m$, a direct computation gives
\[
\Phi(a,b)-\Phi(a-1,b+1)=(b-a+1)\Big(\frac{a(b+1)}2-2\Big)>0,
\]
so among two-part partitions $\Phi(1,m-1)=3+3T(m-1)=3\binom{n-1}2+3$ is the unique minimum.

\emph{Comparison.} $\Phi(1^m)-\Phi(1,m-1)=2^m+m-3-\frac32m(m-1)$, which is $0$ for $m=2$ (the same partition), $-1$ for $m=3,4$, and positive for $m\ge5$ (it is $4$ at $m=5$ and grows by $2^m+1-3m>0$ from $m$ to $m+1$). So the unique minimising partition is $\{1,1\}$ for $n=3$, $1^3$ and $1^4$ for $n=4,5$ (the stars), and $\{1,n-2\}$ for $n\ge6$, realised by an edge and a cycle $C_{n-1}$. The values $6$, $11$, $20$ and $3\binom{n-1}2+3$ equal $M(n,1)$ by Lemma~\ref{s:2.13}. 
\end{proof}

\begin{theorem}[{$c=2$}]\label{s:4.2}
Let $n\ge4$. Every $G\in\mathcal H(n,2)$ has $N(G)\ge M(n,2)$, with equality if and only if $G$ is a chain with value $M(n,2)$. The unique minimiser is $P_4$ ($n=4$), $\mathbb T^1(5,3)=\mathrm{Ch}(2,2,3)$ ($n=5$), $\mathbb T^1(6,4)=\mathrm{Ch}(3,2,3)$ ($n=6$), and for $n\ge7$ the tadpole $\mathrm{Ch}(2,2,n-2)$ ($C_{n-2}$ with a pendant path of two vertices), with
\[
\min_{\mathcal H(n,2)}N=4\tbinom{n-2}2+6\qquad(n\ge7).
\]
\end{theorem}

(The analogue for $F$ is \cite[Thms.~4.9, 4.10]{PR25}.)

\begin{proof}
Let $u,v$ be the cut vertices. By Lemma~\ref{s:3.2}, there is exactly one inner block $B$; it contains $u$ and $v$, and $G$ is $B$ with nonempty flowers $F_u$, $F_v$ of sizes $a,b\ge1$ glued at $u$ and $v$, so $n=k+a+b$ with $k=|B|$. We show that $N(G)\ge N(G'')$ for some chain $G''\in\mathcal H(n,2)$, with equality only if $G=G''$, or else $N(G)>M(n,2)$. With Lemma~\ref{s:2.13} this proves the theorem; the value for $n\ge7$ is $\tau_2(n)=6+4X_{n-2}$.

\emph{Case 1: $k\ge3$.} By (G2) and Lemma~\ref{s:2.3}(c), $R_u=N(B)_u+(h(F_v)-1)N(B)_{uv}\ge(1+X_k)+1\ge5$, and likewise $R_v\ge5$, whatever the nonempty flowers are. By Lemma~\ref{s:3.1}(c) at $u$ and then at $v$, we may replace $F_u,F_v$ by $E_\alpha,E_\beta$ with $\alpha=a+1$, $\beta=b+1$, strictly lowering $N$ unless nothing changes; by Lemma~\ref{s:3.3} we may replace $B$ by $A_k(u,v)$, with the same proviso. The graph is now $Y(\alpha,k)$ glued at $v$ with $E_\beta$. If $\beta\ge3$, then $h(E_\beta)\ge4$, and Lemma~\ref{s:3.4} replaces $Y(\alpha,k)$ by $Y(\alpha+k-2,2)$, giving the chain $\mathrm{Ch}(\alpha+k-2,2,\beta)$ with strictly smaller $N$. If $\beta=2$ and $\alpha\ge3$, the same with $u$ and $v$ exchanged gives $\mathrm{Ch}(\alpha,2,\beta+k-2)$. If $\alpha=\beta=2$, the graph is $A_k(u,v)$ with a pendant vertex at $u$ and at $v$, $n=k+2$, and by Lemma~\ref{s:2.3}(a),(c) and eq.~\eqref{eq:2.1} its value is $2+(k^2-k+1)+2(1+X_k)+Q(k)=2k^2-2k+5+Q(k)$, while $N(\mathrm{Ch}(2,2,k))=6+4X_k-\delta_k=2k^2-2k+6-\delta_k$ by eq.~\eqref{eq:1.1}; the difference is $Q(k)-1+\delta_k\ge1$.

\emph{Case 2: $k=2$}, $B$ is the edge $uv$. By Lemma~\ref{s:2.3}(a), $N(G)=s(F_u)+s(F_v)+h(F_u)+h(F_v)+h(F_u)h(F_v)$, so $R_u=1+h(F_v)$ and $R_v=1+h(F_u)$. A flower of size at least $2$ has $h\ge4$: its root $r$ has two neighbours $x,y$ in it, and $\{r\}$, $\{r,x\}$, $\{r,y\}$ and the whole vertex set are distinct connected sets through $r$.

If $a,b\ge2$, then $R_u,R_v\ge5$, and Lemma~\ref{s:3.1}(c) gives $N(G)\ge N(\mathrm{Ch}(a+1,2,b+1))$, with equality only if $G$ is this chain.

If $b=1$ (the case $a=1$ is symmetric), then $F_v$ is a pendant edge, that is $E_2$, and $R_u=3$. If $a\ne3$, Lemma~\ref{s:3.1}(c) gives $N(G)\ge N(\mathrm{Ch}(a+1,2,2))$, with equality only if $F_u\cong E_{a+1}$. If $a=3$ (so $n=6$), Lemma~\ref{s:3.1}(c) gives $s(F_u)+3h(F_u)\ge27$ and $N(G)=s(F_u)+3h(F_u)+3\ge30>28=M(6,2)$; equality $30$ holds for $\mathrm{Ch}(4,2,2)$ and for the tree with three leaves at $u$ and one at $v$. 
\end{proof}

So the theorems of this section also give the unicyclic minimisers for $c=1$, $n\ge6$ and $c=2$, $n\ge7$ (Corollary~\ref{s:1.3}(a)).

\section{Three cut vertices}\label{sec:5}

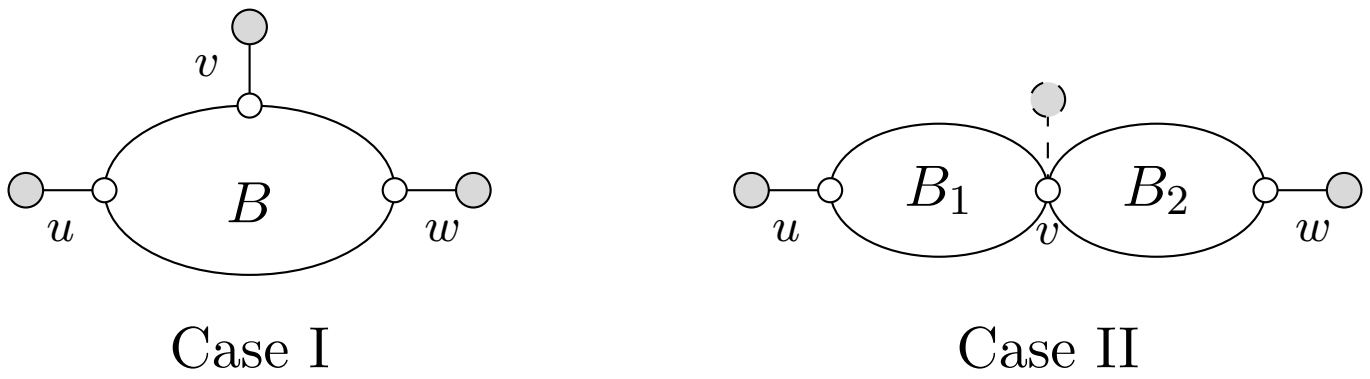
\begin{figure}[ht]
\centering
\begin{tikzpicture}[scale=0.8, r/.style={circle,draw,fill=white,inner sep=1.6pt}, pet/.style={circle,draw,fill=gray!30,inner sep=2.3pt}]
\draw (0,0) ellipse (1.2 and 0.7); \node at (0,-0.1) {$B$};
\draw (-1.2,0)--(-1.85,0) node[pet] {}; \draw (1.2,0)--(1.85,0) node[pet] {}; \draw (0,0.7)--(0,1.35) node[pet] {};
\node[r,label=below left:{\footnotesize $u$}] at (-1.2,0) {}; \node[r,label=below right:{\footnotesize $w$}] at (1.2,0) {}; \node[r,label=above left:{\footnotesize $v$}] at (0,0.7) {};
\node at (0,-1.3) {Case I};
\begin{scope}[xshift=6.6cm]
\draw (-0.9,0) ellipse (0.9 and 0.55); \node at (-0.9,0) {$B_1$};
\draw (0.9,0) ellipse (0.9 and 0.55); \node at (0.9,0) {$B_2$};
\draw (-1.8,0)--(-2.45,0) node[pet] {}; \draw (1.8,0)--(2.45,0) node[pet] {}; \draw[dashed] (0,0)--(0,0.75) node[pet,dashed] {};
\node[r,label=below left:{\footnotesize $u$}] at (-1.8,0) {}; \node[r,label=below right:{\footnotesize $w$}] at (1.8,0) {}; \node[r,label=below:{\footnotesize $v$}] at (0,0) {};
\node at (0,-1.3) {Case II};
\end{scope}
\end{tikzpicture}
\caption{The two shapes for $c=3$ (Lemma~\ref{s:5.1}). The ellipses are the inner blocks, the white vertices are the cut vertices, and a grey disc stands for the flower at a cut vertex, that is, for all the leaf blocks there; a dashed flower may be empty.}
\label{fig:shapes3}
\end{figure}

For three cut vertices the blocks that contain two or more cut vertices can be arranged in two ways (Figure~\ref{fig:shapes3}). We show that in the first the graph has more connected sets than the best chain, and that in the second the replacements of Section~\ref{sec:3} lead to a chain.

\begin{lemma}[{shapes}]\label{s:5.1}
Let $G\in\mathcal H(n,3)$ have cut vertices $u,v,w$. After renaming, exactly one of the following holds.

\begin{itemize}
\item \textbf{Case I.} There is one inner block $B$; it contains $u,v,w$; and $m_u,m_v,m_w\ge1$.
\item \textbf{Case II.} There are two inner blocks $B_1\ni u,v$ and $B_2\ni v,w$, with $B_1\cap B_2=\{v\}$, $w\notin B_1$, $u\notin B_2$; and $m_u,m_w\ge1$, $m_v\ge0$.
\end{itemize}

In both cases $G$ is the gluing of the flowers to the core $K$ ($K=B$, resp. $K=B_1\cup B_2$), and $R_r\ge4$ for $r=u,v,w$, whatever the flowers are, as long as those listed as nonempty are nonempty.

\end{lemma}
\begin{proof}
By Lemma~\ref{s:3.2}(a), $\sum_{B\text{ inner}}(j_B-1)=2$, so there is either one inner block with three cut vertices (Case I) or two inner blocks with two cut vertices each. In the second case the two blocks share a cut vertex $v$, since the tree $\mathcal T'$ of the proof of Lemma~\ref{s:3.2} is connected, and they share nothing else. The flowers, the gluing and the bounds on $R_r$ are Lemma~\ref{s:3.2}(b)--(d) (in Case I, $R_r\ge1+2^2=5$). 
\end{proof}

\emph{Reduction to gadgets.} In either case apply Lemma~\ref{s:3.1}(c) at every cut vertex with a nonempty flower, each time with $R=R_r\ge4>3$ via (G2). Replacing $F_r$ by $E_{m_r+1}$ does not increase $N$, strictly decreases it unless $F_r\cong E_{m_r+1}$, and keeps $n$, the core and the shape; the bounds of Lemma~\ref{s:5.1} stay valid after each replacement, since gadgets have $h\ge2$. So:

\begin{equation}\label{eq:5.1}
\parbox{0.86\textwidth}{$N(G)\ge N(G_1)$, where $G_1$ has the same core and the gadget $E_{m_r+1}$ at every cut vertex $r$ ($E_1$ meaning nothing), with equality if and only if $G=G_1$.}
\end{equation}

\emph{Case I.} By Proposition~\ref{s:3.7} with $c=3$, $N(G)>M(n,3)$.

\emph{Case II.} By eq.~\eqref{eq:5.1}, $G$ is: the gadget $E_a$ at $u$ ($a\ge2$), the block $B_1\ni u,v$ of order $k_1\ge2$, the gadget $E_d$ at $v$ ($d\ge1$), the block $B_2\ni v,w$ of order $k_2\ge2$, and the gadget $E_b$ at $w$ ($b\ge2$); $n=a+b+d+k_1+k_2-4$. It is the chain $\mathrm{Ch}(a,3,b)$ if and only if $k_1=k_2=2$ and $d=1$. Each $B_i$ contains exactly two cut vertices, so by Lemma~\ref{s:3.3} we may replace $B_i$ by $A_{k_i}$, strictly lowering $N$ unless $B_i$ already is $A_{k_i}$. Then $G$ is the vertex $v$ with three branches glued to it, $Y(a,k_1)$, $Y(b,k_2)$ and $E_d$, and by (G1),
\begin{equation}\label{eq:5.2}
N(G)=s(Y(a,k_1))+s(Y(b,k_2))+(X_d-\delta_d)+(1+X_d)\,h(Y(a,k_1))\,h(Y(b,k_2)).
\end{equation}
The rest of $G$ at $v$, seen from $Y(a,k_1)$, has $h=(1+X_d)h(Y(b,k_2))\ge p_{k_2}+2q_{k_2}\ge3$. So if $k_1\ge3$, Lemma~\ref{s:3.4} replaces $Y(a,k_1)$ by $Y(a+k_1-2,2)$, strictly lowering $N$ and keeping $n$ and the cut vertices. Then do the same on the $w$ side, where now $h=(1+X_d)\,h(Y(a',2))\ge3$. This gives the graph $G^*(a,d,b)$: the path $uvw$ with $E_a$ at $u$, $E_d$ at $v$ and $E_b$ at $w$ (for new $a,b\ge2$), $n=a+b+d$, and $N$ has strictly dropped unless $k_1=k_2=2$ already.

If $d\ge2$, apply Lemma~\ref{s:3.5} with $y=u$, $z=v$ and $W=Y(b,2)$ (the edge $vw$ with $E_b$ at $w$), for which $h(W)=2+X_b\ge3$:
\[
N(G^*(a,d,b))-N(\mathrm{Ch}(a+d-1,3,b))=(X_b-1)E+\Lambda(a,d-1)\ \ge\ 0,
\]
with equality only if $b=2$ and $(a,d)=(3,2)$. In that case $n=7$ and $N(G^*(3,2,2))=N(\mathrm{Ch}(4,3,2))=40>37=M(7,3)$; moving the bundle at $v$ to the other end, $w$, would give $\mathrm{Ch}(3,3,3)$ with $37$. In all other cases $N(G^*)>N(\mathrm{Ch}(a+d-1,3,b))\ge M(n,3)$.

So \emph{in Case II, $N(G)\ge M(n,3)$, with equality only if $G$ is a chain} (every reduction was trivial: the flowers were gadgets, $B_1,B_2$ were edges and $d=1$) \emph{whose value is $M(n,3)$.}

\begin{theorem}[{$c=3$}]\label{s:5.2}
Let $n\ge5$. Every $G\in\mathcal H(n,3)$ satisfies $N(G)\ge M(n,3)$, with equality if and only if $G$ is a chain $\mathrm{Ch}(a,3,b)$ with $N(\mathrm{Ch}(a,3,b))=M(n,3)$. The minimiser is unique: it is $P_5$, $\mathrm{Ch}(2,3,3)$, $\mathrm{Ch}(3,3,3)$ and $\mathrm{Ch}(3,3,4)$ (a fork and a $C_4$ joined by a path of three vertices) for $n=5,6,7,8$, with $N=15,24,37,59$; and for $n\ge9$ it is the tadpole $\mathrm{Ch}(2,3,n-3)$, the cycle $C_{n-3}$ with a pendant path of three vertices, with
\[
\min_{\mathcal H(n,3)}N=5\tbinom{n-3}2+10\qquad(n\ge9).
\]
\end{theorem}

\begin{proof}
Let $G\in\mathcal H(n,3)$. By Lemma~\ref{s:5.1}, $G$ is in Case I or Case II. In Case I, $N(G)>M(n,3)$. In Case II, $N(G)\ge M(n,3)$, with equality only if $G$ is a chain whose value is $M(n,3)$. Conversely such chains lie in $\mathcal H(n,3)$. Lemma~\ref{s:2.13} gives the table and the uniqueness. 
\end{proof}

\begin{remark}[{small cases and near misses}]\label{s:5.3}
No step needs $n$ to be large: the lemmas hold for all parameters, Case I needs $n\ge6$, and Lemma~\ref{s:2.13}(c) settles $5\le n\le8$ by listing. The only equality met inside the reductions is Lemma~\ref{s:3.5} at $(a,d,b)=(3,2,2)$, between two graphs that are both above the minimum; among chains with $c=3$ there are no ties at all. The nearest competitors are close: at $n=8$ the chain $\mathrm{Ch}(2,3,5)$ has $60=M(8,3)+1$, at $n=9$ the chain $\mathrm{Ch}(3,3,5)$ has $87=M(9,3)+2$, and at $n=6$ the graph $G^*(2,2,2)$ has $25=M(6,3)+1$. Theorem~\ref{s:5.2} agrees with the exhaustive computations of \S\ref{sec:8} ($n\le12$: $15,24,37,59,85,115,150,190$) and with the partial searches for $13\le n\le16$ ($235,285,340,400$).
\end{remark}

\begin{remark}[{comparison with $F$}]\label{s:5.4}
For three cut vertices, Pandey and Ravi find for $F$ the same extremal graph $L_{n,n-3}=\mathrm{Ch}(2,3,n-3)$ for $n\ge10$ (\cite[Table~1]{PR25} for $n\le12$, \cite[Thm.~4.10]{PR25} for $n\ge13$), and trees for $n\le9$; at $n=9$ it is the tree with three leaves at each end of a path of three vertices, which is not a chain. For $N$ the tadpole already wins at $n=9$.
\end{remark}

\section{Four cut vertices}\label{sec:6}

For four cut vertices there are four shapes (Figure~\ref{fig:shapes4} below). The path shape P is reduced to a chain by the replacements of Section~\ref{sec:3} and one new lemma for a cycle in the middle of the path (\S\ref{sec:6.1}). The star shape S is transformed into the path shape by re-hanging one arm (\S\ref{sec:6.2}). The two shapes with a block that contains three or four cut vertices are excluded by direct estimates (\S\ref{sec:6.3}).

\begin{lemma}[{shapes}]\label{s:6.1}
Let $G\in\mathcal H(n,4)$. After renaming the cut vertices, exactly one of the following holds.

\begin{itemize}
\item \textbf{I.} There is one inner block; it contains all four cut vertices.
\item \textbf{T.} There are two inner blocks, $B\ni u,v,w$ and $B'\ni u,x$, with $B\cap B'=\{u\}$.
\item \textbf{P.} There are three inner blocks, $B_1\ni u,v$, $B_2\ni v,w$, $B_3\ni w,x$ (a path).
\item \textbf{S.} There are three inner blocks, $B_1\ni v,u$, $B_2\ni v,w$, $B_3\ni v,x$ (a star with centre $v$).
\end{itemize}

Every other block is a leaf block. A cut vertex that lies in only one inner block has a nonempty flower: all four in I; $v,w,x$ in T; $u,x$ in P; $u,w,x$ in S. $G$ is obtained by gluing each flower $F_r$ to the core at $r$, and in shapes T, P, S, $R_r\ge4$ for every cut vertex $r$, whatever the flowers are, as long as the nonempty ones listed stay nonempty.

\end{lemma}
\begin{proof}
By Lemma~\ref{s:3.2}(a), the multiset of the numbers $j_B-1$ over the inner blocks is $\{3\}$, $\{2,1\}$ or $\{1,1,1\}$. The first case is I. In the second, let $B$ contain three cut vertices and let $x$ be the fourth. Every cut vertex is a node of the tree $\mathcal T'$ of Lemma~\ref{s:3.2} and has a neighbour there, which is an inner block; so $x$ lies in the other inner block $B'$, whose second cut vertex lies in $B$ (there is no fifth one); call it $u$. As two blocks share at most one vertex, $B\cap B'=\{u\}$: shape T. In the third case every inner block is a node of degree 2 of $\mathcal T'$; replacing it by an edge between its two cut vertices gives a tree on the four cut vertices (there are no double edges, as two blocks share at most one vertex). A tree on four vertices is a path (P) or a star (S). The remaining statements are Lemma~\ref{s:3.2}(b)--(d). 
\end{proof}

\begin{figure}[ht]
\centering
\begin{tikzpicture}[scale=0.8, r/.style={circle,draw,fill=white,inner sep=1.6pt}, pet/.style={circle,draw,fill=gray!30,inner sep=2.3pt}]
\draw (0,0) ellipse (1.2 and 0.7);
\draw (-1.2,0)--(-1.85,0) node[pet] {}; \draw (1.2,0)--(1.85,0) node[pet] {}; \draw (0,0.7)--(0,1.35) node[pet] {}; \draw (0,-0.7)--(0,-1.35) node[pet] {};
\foreach \x/\y in {-1.2/0,1.2/0,0/0.7,0/-0.7} \node[r] at (\x,\y) {};
\node at (0,-2.0) {shape I};
\begin{scope}[xshift=5.6cm]
\draw (0,0) ellipse (1.1 and 0.7); \node at (0,0) {$B$};
\draw (2.0,0) ellipse (0.9 and 0.5); \node at (2.0,0) {$B'$};
\draw (-0.85,0.44)--(-1.4,0.8) node[pet] {}; \draw (-0.85,-0.44)--(-1.4,-0.8) node[pet] {}; \draw (2.9,0)--(3.55,0) node[pet] {};
\draw[dashed] (1.1,0)--(1.1,0.85) node[pet,dashed] {};
\node[r,label=left:{\footnotesize $v$}] at (-0.85,0.44) {}; \node[r,label=left:{\footnotesize $w$}] at (-0.85,-0.44) {};
\node[r,label=below:{\footnotesize $u$}] at (1.1,0) {}; \node[r,label=below:{\footnotesize $x$}] at (2.9,0) {};
\node at (1.0,-2.0) {shape T};
\end{scope}
\begin{scope}[yshift=-4.4cm]
\foreach \c in {-1.8,0,1.8} \draw (\c,0) ellipse (0.9 and 0.5);
\node at (-1.8,0) {$B_1$}; \node at (0,0) {$B_2$}; \node at (1.8,0) {$B_3$};
\draw (-2.7,0)--(-3.35,0) node[pet] {}; \draw (2.7,0)--(3.35,0) node[pet] {};
\draw[dashed] (-0.9,0)--(-0.9,0.8) node[pet,dashed] {}; \draw[dashed] (0.9,0)--(0.9,0.8) node[pet,dashed] {};
\node[r,label=below:{\footnotesize $u$}] at (-2.7,0) {}; \node[r,label=below:{\footnotesize $v$}] at (-0.9,0) {};
\node[r,label=below:{\footnotesize $w$}] at (0.9,0) {}; \node[r,label=below:{\footnotesize $x$}] at (2.7,0) {};
\node at (0,-1.3) {shape P};
\end{scope}
\begin{scope}[xshift=7.6cm,yshift=-4.6cm]
\foreach \a in {90,210,330} {\draw[rotate=\a] (0.8,0) ellipse (0.8 and 0.4); \draw (\a:1.6)--(\a:2.2) node[pet] {}; \node[r] at (\a:1.6) {};}
\draw[dashed] (0,0)--(270:0.8) node[pet,dashed] {};
\node[r,label=left:{\footnotesize $v$}] at (0,0) {};
\node at (0,-1.6) {shape S};
\end{scope}
\end{tikzpicture}
\caption{The four shapes for $c=4$ (Lemma~\ref{s:6.1}), drawn as in Figure~\ref{fig:shapes3}. Shape P is the shape of the chains; the other three shapes are shown to be worse than a chain.}
\label{fig:shapes4}
\end{figure}
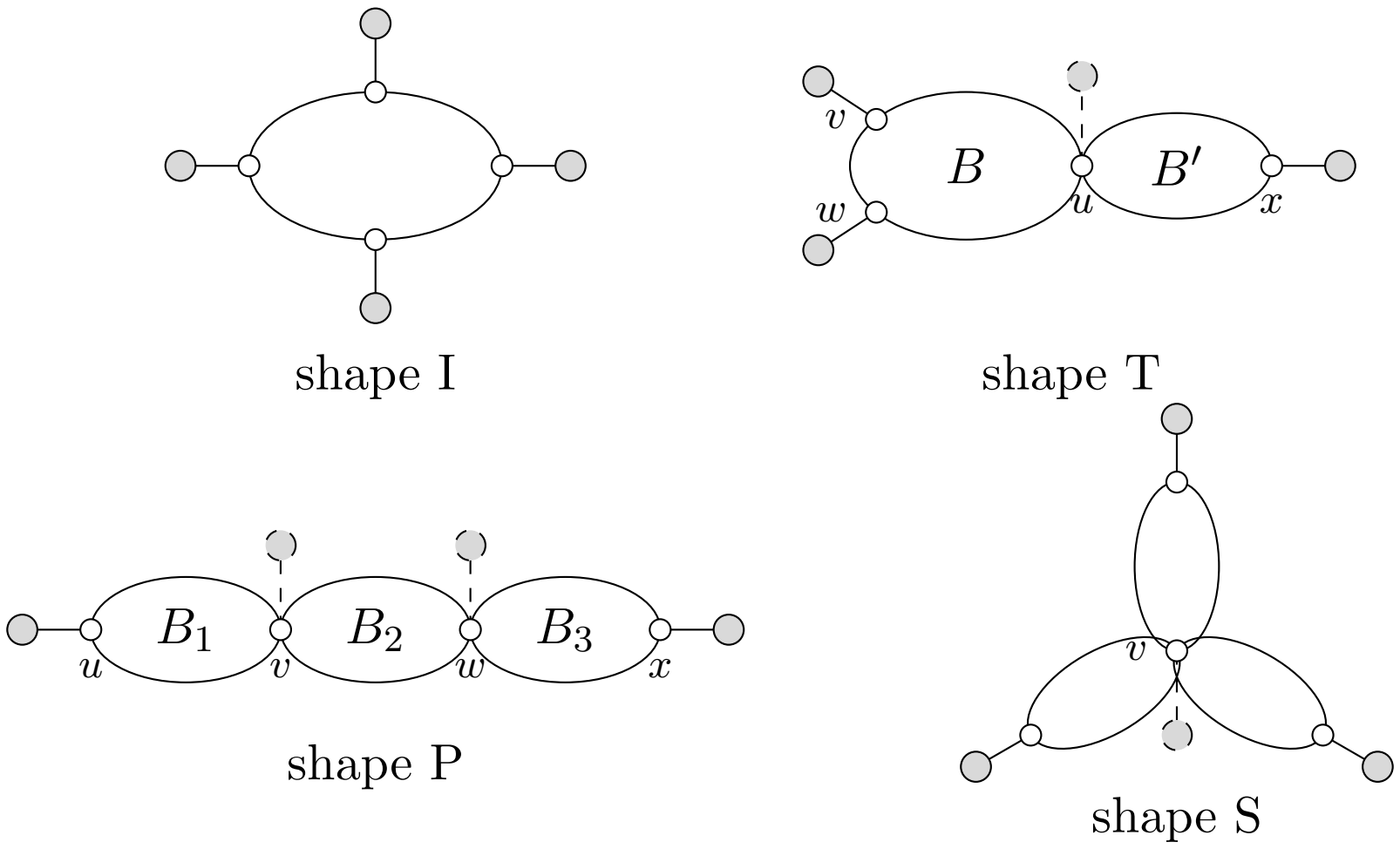

For example, $\mathcal H(8,4)$ consists of $3$, $13$, $40$ and $4$ graphs of shapes I, T, P and S, and $\mathcal H(9,4)$ of $30$, $165$, $306$ and $26$.

\emph{Reduction to gadgets.} In shapes T, P, S apply Lemma~\ref{s:3.1}(c) at every cut vertex with a nonempty flower, each time with $R=R_r\ge4$; as in \S\ref{sec:5}:

\begin{equation}\label{eq:6.1}
\parbox{0.86\textwidth}{$N(G)\ge N(G_1)$, where $G_1$ has the same core and the gadget $E_{m_r+1}$ at every cut vertex $r$, with equality if and only if $G=G_1$.}
\end{equation}

(In shape I, Proposition~\ref{s:3.7} does this itself.)

\subsection{The path shape and the bead lemma}\label{sec:6.1}

By eq.~\eqref{eq:6.1} and Lemma~\ref{s:3.3}, a graph of shape P may be taken to be: $E_a$ at $u$, $A_{k_1}(u,v)$, $E_d$ at $v$, $A_{k_2}(v,w)$, $E_e$ at $w$, $A_{k_3}(w,x)$, $E_b$ at $x$, with $a,b\ge2$, $d,e\ge1$, $k_i\ge2$ and $n=a+b+d+e+k_1+k_2+k_3-6$. It is a chain if and only if $k_1=k_2=k_3=2$ and $d=e=1$.

\emph{End blocks.} The branch at $v$ formed by $E_a$ and $A_{k_1}$ is $Y(a,k_1)$, and the rest $W_v$ of the graph at $v$ has $h(W_v)\ge3$ (the sets $\{v\}$, $V(B_2)$, $V(B_2)\cup V(B_3)$). By Lemma~\ref{s:3.4}, if $k_1\ge3$ we may replace it by $Y(a+k_1-2,2)$, lowering $N$ strictly. The same at the other end. Now $B_1=uv$ and $B_3=wx$ are edges.

\emph{Middle bundles.} If $d\ge2$, apply Lemma~\ref{s:3.5} with $y=u$, $z=v$ and $W$ the part of the graph at $v$ beyond $v$ (the block $B_2$, $E_e$, the edge $wx$ and $E_b$). It has $h(W)\ge4$: the sets $\{v\}$, $V(B_2)$, $V(B_2)\cup\{x\}$ and $V(B_2)\cup\{x,x'\}$, with $x'$ a neighbour of $x$ in $E_b$. So moving the $d-1$ non-root vertices of $E_d$ into the gadget at $u$ lowers $N$ strictly. The same at $w$ (with $y=x$). Now the graph is $E_a$ at $u$, the edge $uv$, $A_k(v,w)$ with $k=k_2$, the edge $wx$ and $E_b$ at $x$, for new $a,b\ge2$.

\emph{The middle bead.} If $k\ge3$, it remains to move the $k-2$ inner vertices of the cycle $A_k(v,w)$. For $a\ge1$ and $k\ge2$ let $Z(a,k)$ be the rooted graph, with root $w$, formed by the edge $uv$, $E_a$ glued at $u$, and $A_k(v,w)$ glued at $v$; that is, $Y(a,2)$ glued at its root $v$ to $A_k(v,w)$. By Lemma~\ref{s:2.3}(b) on the core $A_k$, Lemma~\ref{s:2.3}(a) on the core $A_k-w$, eq.~\eqref{eq:3.1} and eq.~\eqref{eq:2.1},
\begin{equation}\label{eq:6.2}
\begin{aligned}h(Z(a,k))&=p_k+q_k(2+X_a),\\ s(Z(a,k))&=(2X_a+1-\delta_a)+(q_k-1)+p_k(2+X_a).\end{aligned}
\end{equation}
(For the second formula: $N(A_k-w)_v=N(A_k)_v-N(A_k)_{vw}=p_k$ and $N(A_k-v-w)=q_k-1$.) For $k=2$ this is $h=3+X_a$, $s=3X_a+3-\delta_a$.

\begin{lemma}[{bead lemma}]\label{s:6.2}
Let $a\ge2$, $k\ge3$, $t=k-2$ and $R\ge3$. Then
\[
s(Z(a,k))+R\,h(Z(a,k))\ >\ s(Z(a+t,2))+R\,h(Z(a+t,2)).
\]
That is, the $k-2$ inner vertices of a cycle bead between two path edges are better placed in the end gadget whenever the other side contributes $R\ge3$.

\end{lemma}
\begin{proof}
Write $p=p_k$, $q=q_k$, and $h,s$ for the values of $Z(a,k)$, $h',s'$ for those of $Z(a+t,2)$. We use $X_{a+t}=X_a+X_t+at$, $p+q-2=X_k-1=X_t+2t$, and $q-1=\lfloor(t+1)^2/4\rfloor\ge t$ (as in the proof of Lemma~\ref{s:3.4}). From eq.~\eqref{eq:6.2},
\[
\begin{aligned}h-h'&=(q-1)(1+X_a)-(a-2)t\ \ge\ t\,(X_a-a+3)\ >\ 0,\\
s-s'&=(p-1)X_a+2p+q-3-3X_t-3at-\delta_a+\delta_{a+t}.\end{aligned}
\]
As $h-h'>0$ and $R\ge3$, the difference of the two sides is at least
\[
(s-s')+3(h-h')=X_a(p+3q-4)+(2p+4q-6)-3X_t-6at+6t-\delta_a+\delta_{a+t}.
\]
Now $p+3q-4=(p+q-2)+2(q-1)\ge X_t+4t$ and $2p+4q-6=2(p+q-2)+2(q-1)\ge2X_t+6t$, so this is at least
\[
X_t(X_a-1)+t\,(4X_a-6a+12)-\delta_a=X_t(X_a-1)+2t\big((a-2)^2+2\big)-\delta_a\ \ge\ 4t-1\ \ge\ 3 .\ \qedhere
\]
\end{proof}

\emph{Application.} In the graph left above, $w$ joins $Z(a,k)$ and the branch $Y(b,2)$ (the edge $wx$ with $E_b$), so by (G1), $N=s(Z(a,k))+s(Y(b,2))+h(Z(a,k))\,h(Y(b,2))$, with $h(Y(b,2))=2+X_b\ge3$. By Lemma~\ref{s:6.2}, if $k\ge3$, replacing $Z(a,k)$ by $Z(a+k-2,2)$ lowers $N$ strictly; the result is the chain $\mathrm{Ch}(a+k-2,4,b)$. So \emph{in shape P, $N(G)\ge N(\mathrm{Ch}(a^*,4,b^*))\ge M(n,4)$ for some $a^*+b^*=n-2$, and every step is strict unless it changes nothing; hence $N(G)=M(n,4)$ only if $G$ is a chain with value $M(n,4)$.}

\subsection{The star shape and re-hanging}\label{sec:6.2}

\begin{lemma}[{re-hanging}]\label{s:6.3}
Let $H$ be connected, $x\ne y\in V(H)$, and $(K,r)$ a rooted graph. Let $G_x$ and $G_y$ be obtained from $H$ by gluing $K$ at $x$, resp. at $y$. Then
\[
N(G_x)-N(G_y)=(h(K)-1)\,\big(N(H)_x-N(H)_y\big).
\]
This is \cite[Lemma~3.9]{DO26a} with the pendant edge replaced by an arbitrary rooted graph (compare \cite[Lemma~12]{DO26b}, \cite[Lemma~2.4]{DO22a}).

\end{lemma}
\begin{proof}
By Lemma~\ref{s:2.3}(a),(c) with core $H$ and the single branch $K$ at $x$, $N(G_x)=s(K)+N(H)+(h(K)-1)N(H)_x$; the same holds at $y$. 
\end{proof}

By eq.~\eqref{eq:6.1} and Lemma~\ref{s:3.3}, a graph of shape S may be taken to be: $E_d$ at $v$ ($d\ge1$) and three arms, the $i$-th being $A_{k_i}(v,r_i)$ with $E_{a_i}$ at $r_i$ ($a_i\ge2$), where $\{r_1,r_2,r_3\}=\{u,w,x\}$ and $n=d+\sum_i(a_i+k_i)-6$.

\emph{Arms.} The $i$-th arm with its gadget is the branch $Y(a_i,k_i)$ at $v$, and the rest of the graph at $v$ has $h\ge h(Y(a_j,k_j))\,h(Y(a_l,k_l))\ge9$, since $h(Y(a,k))\ge p_k+2q_k\ge3$. By Lemma~\ref{s:3.4} every arm becomes an edge.

\emph{Bundle at the centre.} If $d\ge2$, apply Lemma~\ref{s:3.5} with $z=v$, $y$ the end of one arm, and $W$ the other two arms ($h(W)=(2+X_{a_j})(2+X_{a_l})\ge9$). Now the graph is the \emph{spider} $\mathrm{Sp}(a,b,e)$: $v$ joined to $u,w,x$, with $E_a$ at $u$, $E_b$ at $w$ and $E_e$ at $x$, where we label the arms so that $a\le e$; here $n=a+b+e+1$.

\emph{Re-hanging.} Let $K$ be the arm at $w$ (the vertices $v$, $w$ and $E_b$, rooted at $v$; $h(K)=2+X_b$), and $H$ the rest: the path $uvx$ with $E_a$ at $u$ and $E_e$ at $x$. By (G1), $N(H)_v=(2+X_a)(2+X_e)$ and $N(H)_u=(1+X_a)(3+X_e)$, whose difference is $1+X_e-X_a\ge1$. By Lemma~\ref{s:6.3}, moving $K$ from $v$ to $u$ gives the graph $G_u$ = the path $wuvx$ with $E_b$ at $w$, $E_a$ at $u$ and $E_e$ at $x$, and
\[
N(\mathrm{Sp}(a,b,e))-N(G_u)=(1+X_b)(1+X_e-X_a)\ \ge\ 2 .
\]
$G_u$ has the four cut vertices $w,u,v,x$. Finally, Lemma~\ref{s:3.5} with $z=u$, $y=w$ and $W$ the path $uvx$ with $E_e$ at $x$ ($h(W)=3+X_e\ge4$) gives $N(G_u)>N(\mathrm{Ch}(a+b-1,4,e))$.

So \emph{in shape S, $N(G)>N(\mathrm{Ch}(a+b-1,4,e))\ge M(n,4)$.}

\subsection{A block with three or four cut vertices}\label{sec:6.3}

A graph of shape T is reduced in four steps, each of which lowers $N$ strictly unless it changes nothing. By eq.~\eqref{eq:6.1} the flowers are gadgets: $E_d$ at $u$ ($d\ge1$) and $E_a$, $E_b$, $E_e$ at $v,w,x$ ($a,b,e\ge2$). Lemma~\ref{s:3.3} makes $B'$ into $A_{k'}(u,x)$. The branch at $u$ formed by $E_e$ and $A_{k'}(x,u)$ is $Y(e,k')$, and the rest of the graph at $u$ has $h\ge3$ (the sets $\{u\}$, $V(B)$, $V(B)\cup\{v'\}$, with $v'$ a neighbour of $v$ in its gadget); so Lemma~\ref{s:3.4} makes $B'$ the edge $ux$. If $d\ge2$, Lemma~\ref{s:3.5} with $z=u$, $y=x$ and $W$ the block $B$ with the gadgets at $v$ and $w$ ($h(W)\ge4$: the sets $\{u\}$, $V(B)$, $V(B)\cup\{v'\}$, $V(B)\cup\{w'\}$) moves the bundle at $u$ into the gadget at $x$. What is left is the graph of Lemma~\ref{s:6.4}.

\begin{lemma}[{three cut vertices in one block}]\label{s:6.4}
Let $B$ be 2-connected of order $k\ge3$, let $u,v,w\in V(B)$ be distinct, and let $a,b,e\ge2$. Let $G$ be $B$ with $Y(e,2)$ glued at $u$ (a pendant edge $ux$ with $E_e$ at $x$), $E_a$ glued at $v$ and $E_b$ glued at $w$. Then $n=k+a+b+e-2$ and $N(G)>\tau_4(n)\ge M(n,4)$.

\end{lemma}
\begin{proof}
By Lemma~\ref{s:2.3}(a),(c) on the core $B$,
\[
N(G)=s_u+s_v+s_w+\sum_{Z\subseteq\{u,v,w\}}N(B)_Z\prod_{z\in Z}y_z,
\]
where, by eq.~\eqref{eq:3.1} and eq.~\eqref{eq:2.3}, $s_u=2X_e+1-\delta_e$, $y_u=h(Y(e,2))-1=1+X_e$, $s_v=X_a-\delta_a$, $y_v=X_a$, $s_w=X_b-\delta_b$, $y_w=X_b$. All $y_z\ge1$, so Corollary~\ref{s:2.9}, Lemma~\ref{s:2.8}(a), Lemma~\ref{s:2.10} and $N(B)_{uvw}\ge1$ give $N(G)\ge L_T$, where
\[
\begin{aligned}L_T={}&s_u+s_v+s_w+(k^2-k+1)+(1+X_k)(y_u+y_v+y_w)\\
&+Q(k)(y_uy_v+y_uy_w+y_vy_w)+y_uy_vy_w .\end{aligned}
\]
We show $L_T>\tau_4(n)$ by induction on $a+b+e$, for each $k$; recall $\tau_4(n)=15+6X_{n-4}$ from eq.~\eqref{eq:2.5}.

\emph{Base} $a=b=e=2$: $n=k+4$ and $L_T=12+6X_k+5Q(k)$, so $L_T-\tau_4(n)=5Q(k)-3\ge7$.

\emph{Steps.} Raising $a$, $b$ or $e$ by one raises $n$ by one and $\tau_4$ by $6(n-4)=6(k-3)+6(a-1)+6(b-1)+6(e-1)$. We use $a,b,e\ge2$, $Q(k)\ge2$, $X_k\ge3$, and $4X_m-6(m-1)=2(m-1)(m-3)\ge-2$ for $m\ge2$.

(i) $a\to a+1$: $s_v$ grows by $a-\delta_{a+1}+\delta_a\ge a-1$ and $y_v$ by $a$, and $L_T$ is affine in $y_v$ with slope $(1+X_k)+Q(k)(y_u+y_w)+y_uy_w$. With $aQ(k)y_u\ge2a(1+X_e)\ge2a+4X_e$, $aQ(k)y_w\ge4X_b$ and $ay_uy_w\ge2(1+X_e)X_b\ge4$, this gives
\[
\begin{aligned}\Delta L_T-\Delta\tau_4\ \ge\ &\big[a(X_k-2)+23-6k\big]+\big[4X_e-6(e-1)\big]\\
&+\big[4X_b-6(b-1)\big]+4\ \ge\ (k^2-7k+19)-2-2+4\ \ge\ 7,\end{aligned}
\]
since $a(X_k-2)\ge2(X_k-2)$ and $2(X_k-2)+23-6k=k^2-7k+19\ge7$.

(ii) $b\to b+1$: the same with $v$ and $w$ exchanged; again at least $7$.

(iii) $e\to e+1$: $s_u$ grows by $2e-\delta_{e+1}+\delta_e\ge2e-1$ and $y_u$ by $e$, with slope $(1+X_k)+Q(k)(X_a+X_b)+X_aX_b$. With $eQ(k)(X_a+X_b)\ge4X_a+4X_b$ and $eX_aX_b\ge2$,
\[
\begin{aligned}\Delta L_T-\Delta\tau_4\ \ge\ &\big[e(X_k-3)+23-6k\big]+\big[4X_a-6(a-1)\big]\\
&+\big[4X_b-6(b-1)\big]+2\ \ge\ (k^2-7k+17)-2-2+2\ \ge\ 3,\end{aligned}
\]
since $2(X_k-3)+23-6k=k^2-7k+17\ge5$.

So $L_T-\tau_4(n)\ge7$ always, and $N(G)\ge L_T>\tau_4(n)\ge N(\mathrm{Ch}(2,4,n-4))\ge M(n,4)$ by eq.~\eqref{eq:2.5}, as $n-4\ge3$. 
\end{proof}

So \emph{in shape T, $N(G)>M(n,4)$.}

\emph{Shape I.} By Proposition~\ref{s:3.7} with $c=4$, every $G$ of shape I has $N(G)>\tau_4(n)\ge M(n,4)$.

\subsection{The theorem}\label{sec:6.4}

\begin{theorem}[{$c=4$}]\label{s:6.5}
Let $n\ge6$. Every $G\in\mathcal H(n,4)$ satisfies $N(G)\ge M(n,4)$, with equality if and only if $G$ is a chain $\mathrm{Ch}(a,4,b)$ with $N(\mathrm{Ch}(a,4,b))=M(n,4)$. The minimiser is unique: it is $P_6$, $\mathrm{Ch}(2,4,3)$, $\mathrm{Ch}(3,4,3)$, $\mathrm{Ch}(3,4,4)$ and $\mathrm{Ch}(3,4,5)$ (a fork and a cycle $C_4$, resp. $C_5$, joined by a path of four vertices) for $n=6,\dots,10$, with $N=21,32,47,72,104$; and for $n\ge11$ it is the tadpole $\mathrm{Ch}(2,4,n-4)$, the cycle $C_{n-4}$ with a pendant path of four vertices, with
\[
\min_{\mathcal H(n,4)}N=6\tbinom{n-4}2+15\qquad(n\ge11).
\]
\end{theorem}

\begin{proof}
Let $G\in\mathcal H(n,4)$. By Lemma~\ref{s:6.1}, $G$ has shape I, T, P or S. In shapes I and T, $N(G)>M(n,4)$ (\S\ref{sec:6.3}); in shape S, $N(G)>M(n,4)$ (\S\ref{sec:6.2}); in shape P, $N(G)\ge M(n,4)$, with equality only if every reduction was trivial, that is, $G$ is a chain, and its value is $M(n,4)$ (\S\ref{sec:6.1}). Conversely such chains lie in $\mathcal H(n,4)$. Lemma~\ref{s:2.13} gives the table and the uniqueness. 
\end{proof}

\begin{remark}[{small cases and near misses}]\label{s:6.6}
No step needs $n$ to be large, and Lemma~\ref{s:2.13}(c) settles $6\le n\le10$ by listing. The only equality case inside the reductions is Lemma~\ref{s:3.5} at $h(W)=3$, $(a,d)=(3,2)$, which never occurs here, since every application in this section has $h(W)\ge4$. There are no ties among the chains. The second-smallest values of $N$ over $\mathcal H(n,4)$, found by exhaustive search (\S\ref{sec:8.5}), are one above the minimum for $7\le n\le10$: at $n=7$, $33$ for the tadpole $C_3$ with a pendant path of four vertices (the fork of $\mathrm{Ch}(2,4,3)$ closed into a triangle); at $n=8$, $48$ for $\mathrm{Ch}(3,4,3)$ with one fork closed into a triangle; at $n=9$, $73$ for $\mathrm{Ch}(3,4,4)$ with the fork closed into a triangle, and for $\mathrm{Ch}(3,4,4)$ with the $C_4$ replaced by $K_4-e$ rooted at a vertex of degree 2 (the equality case of Lemma~\ref{s:2.8}(a); here $N(K_4-e-v)=7>X_4$); at $n=10$, $105$ for the tadpole $\mathrm{Ch}(2,4,6)$ and for $\mathrm{Ch}(3,4,5)$ with the fork closed into a triangle. At $n=11,12$ the runner-up is the next chain, $\mathrm{Ch}(3,4,6)$ with $144$ and $\mathrm{Ch}(3,4,7)$ with $192$. For $n\le10$, apart from the tadpole at $n=10$, these are exactly the cases where the bundle lemma is strict by one: a triangle leaf block costs one more set than a fork, and $K_4-e$ one more than $C_4$. Theorem~\ref{s:6.5} agrees with the exhaustive computations ($n\le12$: $21,32,47,72,104,141,183$) and the partial searches for $13\le n\le16$ ($231,285,345,411$).
\end{remark}

\begin{remark}[{comparison with $F$}]\label{s:6.7}
For four cut vertices, Pandey and Ravi find for $F$ the trees $T(1,2,4)$, $T(2,2,4)$, $T(2,3,4)$, $T(3,3,4)$ for $n=7,\dots,10$ and the tadpole $L_{n,n-4}$ for $n\ge11$ (\cite[Table~1]{PR25}, \cite[Thm.~4.10]{PR25}). Here $T(\ell,m,4)$ is the path $v_1\cdots v_4$ with $\ell$ leaves at $v_1$ and $m$ at $v_4$, so $T(1,2,4)=\mathrm{Ch}(2,4,3)$ and $T(2,2,4)=\mathrm{Ch}(3,4,3)$. So the extremal graphs for $N$ and $F$ agree for every $n\ge6$ except $n=9,10$, where $N$ prefers a fork and a cycle: $N(T(2,3,4))=76>72$ and $N(T(3,3,4))=121>104$ (for trees $N=F$).
\end{remark}

\section{Few non-cut vertices: $c\ge n-4$}\label{sec:7}

\subsection{The cases $c=n-2$ and $c=n-3$}\label{sec:7.1}

\begin{proposition}[{$c=n-2$}]\label{s:7.1}
For $n\ge3$, $\mathcal H(n,n-2)=\{P_n\}$, and $N(P_n)=\binom{n+1}2$.

\end{proposition}
\begin{proof}
A leaf of a spanning tree is not a cut vertex, so $c\le n-2$, with equality only for paths \cite[p.~768]{DO21}. The value is \cite[Lemma~1.1]{DO21}. The only chain with $a+b=4$ is $\mathrm{Ch}(2,n-2,2)=P_n$. 
\end{proof}

\begin{theorem}[{$c=n-3$}]\label{s:7.2}
For $n\ge4$, the unique minimiser of $N$ on $\mathcal H(n,n-3)$ is $\mathbb T^1(n,3)=\mathrm{Ch}(2,n-3,3)$, with $N=(n^2+3n-6)/2$.
\end{theorem}

\begin{proof}
The value is eq.~\eqref{eq:1.1} with $c=n-3$, $a=2$, $b=3$. Let $G$ be a minimiser; it has exactly three non-cut vertices, and $c\ge1$. Every leaf block contains a non-cut vertex, and there are at least two leaf blocks. A leaf cycle of length at least $4$ contains at least three non-cut vertices, which would leave none for a second leaf block; so by Theorem~\ref{s:3.6}(2) all leaf blocks are pendant edges, and there are two or three of them.

If there are three, all non-cut vertices are leaves, every other block contains no non-cut vertex and is $K_2$ by Theorem~\ref{s:3.6}(4), and $G$ is a tree with three leaves. By Li and Wang \cite[Thm.~1]{LW12} (as stated in \cite[Thm.~3.3]{DO21}), $G=\mathbb T^1(n,3)$ (for $n=4$ it is the only tree with three leaves, $K_{1,3}$).

If there are two, then, since the number of leaves of the block--cut tree is $2+\sum(\deg-2)$ over its other nodes, every non-leaf node has degree 2. So every non-leaf block contains exactly two cut vertices. The third non-cut vertex lies in a non-leaf block $B$ of order at least $3$; by Theorem~\ref{s:3.6}(3), $B$ is a cycle in which its two cut vertices are antipodal, and its other $|B|-2$ vertices are non-cut, so $|B|=3$. By Theorem~\ref{s:3.6}(4) all other non-leaf blocks are edges. So $G$ is a triangle $uvw$ with pendant paths of $\alpha\ge1$ vertices at $u$ and $\beta\ge1$ vertices at $v$, and $n=\alpha+\beta+3$. By Lemma~\ref{s:2.3}(a) with the triangle as core (all seven nonempty subsets of $\{u,v,w\}$ are connected), $h_u=\alpha+1$ and $h_v=\beta+1$,
\[
N(G)=T(\alpha)+T(\beta)+2(\alpha+2)(\beta+2)-1=\frac{n^2+3n-6}2+\alpha\beta+1,
\]
which contradicts minimality. 
\end{proof}

(The tree case is Li--Wang, also the case $p=3$ of \cite[Thm.~3.4]{DO21}; the case of two pendant vertices is new.)

\subsection{The case $c=n-4$}\label{sec:7.2}

In this subsection $c=n-4$, so $G\in\mathcal H(n,n-4)$ means that $G$ is connected and has exactly four non-cut vertices. Put
\[
M_n=\frac{n^2+5n-10}2=\binom{c-1}2+8c+12\qquad(c=n-4).
\]

\emph{The graphs.} Let $c\ge1$ and let $x_1x_2\cdots x_c$ be a path ($x_1=x_c$ if $c=1$).

\begin{itemize}
\item $\mathbb T^1_n=\mathbb T^1(n,4)=\mathrm{Ch}(3,c,3)$: two leaves at $x_1$ and two leaves at $x_c$ ($K_{1,4}$ if $c=1$).
\item $\Delta_n$: a triangle $x_1w_1w_2$ at $x_1$ and two leaves at $x_c$.
\item $D_n(3;3)$: triangles at $x_1$ and at $x_c$ \cite[\S3.2]{DO21}.
\item $\mathrm{Ch}(2,c,4)$: one leaf at $x_1$ and a 4-cycle through $x_c$ (the tadpole $G_{4,c}$ of \cite[\S3.1]{DO22b}).
\item $\mathbb T^2_n$ ($c\ge3$): one leaf at $x_1$, one leaf at $x_2$, and two leaves at $x_c$.
\item $\mathrm{PC}(\alpha,\beta)$ ($\alpha,\beta\ge1$, $\alpha+\beta=c$): a 4-cycle $uw_1vw_2$ with a pendant path of $\alpha$ vertices at $u$ and one of $\beta$ vertices at $v$ ($u,v$ antipodal).
\end{itemize}

All of them have order $n=c+4$ and exactly the $c$ cut vertices on the path (for $\mathrm{PC}$: $u$, $v$ and the inner vertices of the two pendant paths), so they lie in $\mathcal H(n,n-4)$.

\begin{figure}[ht]
\centering
\begin{tikzpicture}[scale=0.8, v/.style={circle,fill,inner sep=1.3pt}, r/.style={circle,draw,fill=white,inner sep=1.6pt}]
\def\basepath{\node[r] (x1) at (0,0) {}; \node[r] (x2) at (0.8,0) {}; \node (dd) at (1.5,0) {$\cdots$}; \node[r] (xc) at (2.2,0) {}; \draw (x1)--(x2)--(dd)--(xc);}
\begin{scope}
\basepath
\node[v] (a1) at (-0.6,0.5) {}; \node[v] (a2) at (-0.6,-0.5) {}; \node[v] (b1) at (2.8,0.5) {}; \node[v] (b2) at (2.8,-0.5) {};
\draw (a1)--(x1)--(a2) (b1)--(xc)--(b2);
\node at (1.1,-1.15) {$\mathbb T^1_n$:\ \ $M_n$};
\end{scope}
\begin{scope}[xshift=5.6cm]
\basepath
\node[v] (a1) at (-0.6,0.5) {}; \node[v] (a2) at (-0.6,-0.5) {}; \node[v] (b1) at (2.8,0.5) {}; \node[v] (b2) at (2.8,-0.5) {};
\draw (a1)--(x1)--(a2)--(a1) (b1)--(xc)--(b2);
\node at (1.1,-1.15) {$\Delta_n$:\ \ $M_n+1$};
\end{scope}
\begin{scope}[xshift=11.2cm]
\basepath
\node[v] (a1) at (-0.6,0.5) {}; \node[v] (a2) at (-0.6,-0.5) {}; \node[v] (b1) at (2.8,0.5) {}; \node[v] (b2) at (2.8,-0.5) {};
\draw (a1)--(x1)--(a2)--(a1) (b1)--(xc)--(b2)--(b1);
\node at (1.1,-1.15) {$D_n(3;3)$:\ \ $M_n+2$};
\end{scope}
\begin{scope}[yshift=-2.9cm]
\basepath
\node[v] (a1) at (-0.7,0) {}; \node[v] (c1) at (2.8,0.6) {}; \node[v] (c2) at (3.4,0) {}; \node[v] (c3) at (2.8,-0.6) {};
\draw (a1)--(x1) (xc)--(c1)--(c2)--(c3)--(xc);
\node at (1.1,-1.15) {$\mathrm{Ch}(2,c,4)$:\ \ $M_n+c$};
\end{scope}
\begin{scope}[xshift=5.6cm,yshift=-2.9cm]
\basepath
\node[v] (a1) at (-0.7,0) {}; \node[v] (a2) at (0.8,0.7) {}; \node[v] (b1) at (2.8,0.5) {}; \node[v] (b2) at (2.8,-0.5) {};
\draw (a1)--(x1) (a2)--(x2) (b1)--(xc)--(b2);
\node at (1.1,-1.15) {$\mathbb T^2_n$:\ \ $M_n+c$};
\end{scope}
\begin{scope}[xshift=11.0cm,yshift=-2.9cm]
\node[v] (e1) at (-0.4,0) {}; \node (d1) at (0.2,0) {$\cdots$}; \node[r,label=below:{\footnotesize $u$}] (u) at (0.9,0) {};
\node[v] (w1) at (1.5,0.6) {}; \node[v] (w2) at (1.5,-0.6) {}; \node[r,label=below:{\footnotesize $v$}] (vv) at (2.1,0) {};
\node (d2) at (2.8,0) {$\cdots$}; \node[v] (e2) at (3.4,0) {};
\draw (e1)--(d1)--(u)--(w1)--(vv)--(w2)--(u) (vv)--(d2)--(e2);
\node at (1.5,-1.15) {$\mathrm{PC}(\alpha,\beta)$:\ \ $M_n+c+2\alpha\beta$};
\end{scope}
\end{tikzpicture}
\caption{The graphs of \S\ref{sec:7.2}, with their numbers of connected sets (Lemma~\ref{s:7.7}); the white vertices are the cut vertices $x_1,\dots,x_c$ on the path. In $\mathrm{PC}(\alpha,\beta)$ the pendant paths at $u$ and $v$ have $\alpha$ and $\beta$ vertices.}
\label{fig:n4}
\end{figure}
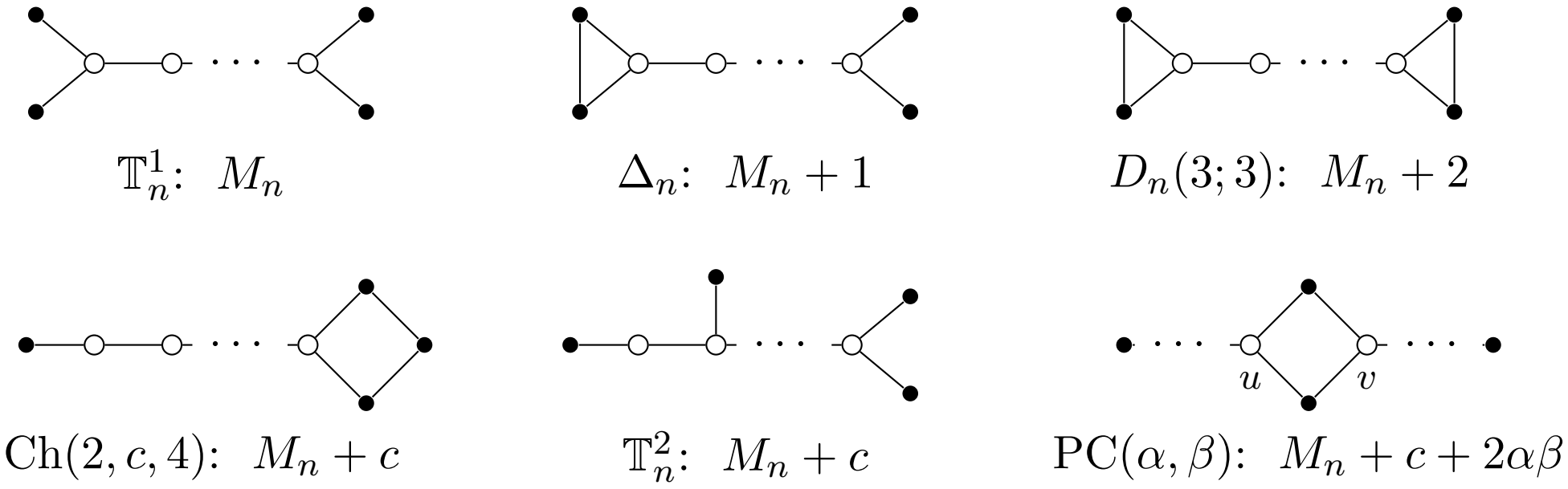

Theorem~\ref{s:7.10} below gives the minimum, Theorem~\ref{s:7.11} the minimum over the graphs with a cycle, and Theorem~\ref{s:7.12} the next values. For $n=5,6$ the complete lists are short (Table~\ref{tab:2}).

\begin{table}[ht]
\centering
\small
\begin{tabular}{c p{0.82\textwidth}}
\hline
$n$ & values of $N$ on $\mathcal H(n,n-4)$, increasing \\
\hline
$5$ & $20$ ($K_{1,4}$), $21$ ($\Delta_5$; $C_4$ with a pendant vertex), $22$ ($D_5(3;3)$, two triangles at a vertex; $K_4-e$ with a pendant vertex at a vertex of degree 2), $23$ ($K_4-e$ with a pendant vertex at a vertex of degree 3), $24$ ($K_4$ with a pendant vertex) \\
$6$ & $28$ ($\mathbb T^1_6$), $29$ ($\Delta_6$), $30$ ($D_6(3;3)$, $\mathrm{Ch}(2,2,4)$, the spider with legs $1,1,1,2$), $31$, $31$, $32$, $32$, $33$ (four graphs), $34$, $35$, $36$, $37$ \\
\hline
\end{tabular}
\caption{All values of $N$ on $\mathcal H(5,1)$ and $\mathcal H(6,2)$.}
\label{tab:2}
\end{table}

(For $n=5$ the seven graphs can be checked by hand: each has one cut vertex $x$, the blocks at $x$ have orders $k_i$ with $\sum(k_i-1)=4$, and the possibilities are four pendant edges, a triangle and two pendant edges, two triangles, or a 2-connected graph of order 4 rooted at $x$ (namely $C_4$, $K_4-e$ at a vertex of degree 2 or 3, or $K_4$) plus a pendant edge.)

Four non-cut vertices leave little room: Lemma~\ref{s:7.3} allows at most two blocks of order at least $3$, each of order at most $4$, and Lemmas~\ref{s:7.4}--\ref{s:7.6} reduce every graph with a cycle to one with fewer edges in the same class, except for two explicit families. No block inequalities are needed.

\begin{lemma}[{block budget}]\label{s:7.3}
Let $G$ be connected with $c\ge1$ cut vertices and $q=n-c$ non-cut vertices.

(a) $\displaystyle\sum_{B:\ |B|\ge3}(|B|-2)\ \le\ q-2$, the sum over the blocks of order at least $3$.

(b) If $q=4$: every block has order at most $4$; if some block has order $4$, every other block is $K_2$; otherwise at most two blocks are triangles and all others are $K_2$.

(c) If $q=4$, the cyclomatic number $|E|-n+1$ is at most $3$, so $|E|\le n+2$.

\end{lemma}
\begin{proof}
(a) For a block $B$ let $j_B$ be the number of cut vertices in $B$ and $\nu(B)=|B|-j_B$. A non-cut vertex lies in exactly one block, so $q=\sum_B\nu(B)$. Let $L$ be the number of leaf blocks. In the block--cut tree every non-leaf node has degree at least $2$, the leaves are the leaf blocks, and a block $B$ has degree $j_B$; since $\sum(\deg-2)=-2$ over the nodes of a tree,
\[
L=2+\sum_{\text{non-leaf nodes}}(\deg-2)\ \ge\ 2+\sum_{B\text{ not leaf},\ |B|\ge3}(j_B-2).
\]
A leaf block has $\nu(B)=|B|-1=1+(|B|-2)$, and a non-leaf block $K_2$ has $\nu=0$. Hence
\[
q\ =\ L+\sum_{B\text{ leaf}}(|B|-2)+\sum_{B\text{ not leaf},\ |B|\ge3}(|B|-j_B)\ \ge\ 2+\sum_{|B|\ge3}(|B|-2).
\]
(b) With $q=4$ the sum in (a) is at most $2$: a block of order $4$ uses all of it, and a triangle uses $1$.

(c) The cyclomatic number is the sum over the blocks of $|E(B)|-|B|+1$, which is $1$ for a triangle and at most $6-4+1=3$ for a block of order $4$. By (b) the total is at most $3$. 
\end{proof}

Say that a vertex $z$ \emph{separates} $x$ from $y$ in $H$ if $z\notin\{x,y\}$ and $x,y$ lie in different components of $H-z$.

\begin{lemma}\label{s:7.4}
(a) Let $H$ be connected and $x,y$ non-adjacent. Then the cut vertices of $H+xy$ are the cut vertices of $H$ except those $z$ that separate $x$ from $y$ in $H$ and for which $H-z$ has exactly two components.

(b) Let $e=xy$ be an edge on a cycle of $G$. If every vertex that separates $x$ from $y$ in $G-e$ is a cut vertex of $G$, then $G-e$ is connected and has the same cut vertices as $G$.

\end{lemma}
\begin{proof}
(a) For $z\in\{x,y\}$, $(H+xy)-z=H-z$. For $z\notin\{x,y\}$, $(H+xy)-z=(H-z)+xy$: if $H-z$ is connected, so is this graph; if $H-z$ has components $C_1,\dots,C_m$ ($m\ge2$), the edge $xy$ merges the components of $x$ and $y$ when they differ, leaving $m-1$ components, and changes nothing otherwise.

(b) $H=G-e$ is connected, as $e$ lies on a cycle. Let $z$ separate $x$ from $y$ in $H$; by hypothesis $z$ is a cut vertex of $G$. In $G-z$ the vertices $x,y$ are adjacent, so $G-z$ has a component $K'$ avoiding $x$ and $y$; $K'$ is also a component of $H-z$. With the components of $x$ and $y$, $H-z$ has at least three components, so $z$ is not excluded in (a), applied to $H$ and $xy$. Hence $G=H+xy$ has the same cut vertices as $H$. 
\end{proof}

\begin{lemma}[{lost sets}]\label{s:7.5}
Let $H$ be a graph and $x,y$ non-adjacent vertices. Then $d:=N(H+xy)-N(H)\ge1$, and $d=1$ if and only if $x$ and $y$ are \emph{twins}, that is, $N_H(x)=N_H(y)$.

\end{lemma}
\begin{proof}
A set is connected in $H+xy$ but not in $H$ only if it contains $x$ and $y$, and $\{x,y\}$ is such a set. If some $z$ is adjacent to $x$ but not to $y$ (or conversely), $\{x,y,z\}$ is a second one. Conversely, let $N_H(x)=N_H(y)$ and let $S\ni x,y$ be connected in $H+xy$ with $|S|\ge3$. Some $z\in S\setminus\{x,y\}$ is adjacent to $x$ or $y$ (otherwise $\{x,y\}$ would be a component of $(H+xy)[S]$), hence to both, and replacing the edge $xy$ by the path $xzy$ shows that $H[S]$ is connected. So $\{x,y\}$ is the only lost set. 
\end{proof}

In a tree, two non-adjacent vertices are twins only if they are leaves with the same neighbour (two common neighbours would give a 4-cycle).

\begin{lemma}[{removable edge}]\label{s:7.6}
Let $n\ge5$ and let $G\in\mathcal H(n,n-4)$ not be a tree. Then either $G$ has an edge $e$ on a cycle with $G-e\in\mathcal H(n,n-4)$, or $G\cong\mathrm{Ch}(2,c,4)$, or $G\cong\mathrm{PC}(\alpha,\beta)$ for some $\alpha,\beta\ge1$ with $\alpha+\beta=c$.

\end{lemma}
We call $\mathrm{Ch}(2,c,4)$ and the graphs $\mathrm{PC}(\alpha,\beta)$ \emph{rigid}.

\begin{proof}
Since $c=n-4\ge1$, Fact~\ref{s:2.1} applies. $G$ has a block $B$ of order at least $3$, and $|B|\le4$ by Lemma~\ref{s:7.3}(b), so $B$ is $K_3$, $C_4$, $K_4-e$ or $K_4$. We use Lemma~\ref{s:7.4}(b).

(i) $B\cong K_4-e$ or $K_4$: deleting the chord of $K_4-e$, or any edge of $K_4$, leaves a 2-connected graph $B-e$. Then the ends $x,y$ of $e$ lie on a cycle of $B-e$, no vertex separates them in $G-e$, and Lemma~\ref{s:7.4}(b) applies.

(ii) $B=\{x,y,w\}$ is a triangle: $B$ contains a cut vertex of $G$, say $w$. Take $e=xy$. In $G-e$ the path $xwy$ shows that only $w$ can separate $x$ from $y$, and $w$ is a cut vertex of $G$.

(iii) $B$ is a 4-cycle $xsty$ (with edges $xs,st,ty,yx$) in which two adjacent vertices $s,t$ are cut vertices of $G$: take $e=xy$. In $G-e$ the path $xsty$ shows that only $s,t$ can separate $x$ from $y$.

(iv) Otherwise every block of order at least $3$ is a 4-cycle whose cut vertices are pairwise non-adjacent in it, so it has one cut vertex or two antipodal ones (it has at least one, and any three vertices of $C_4$ include two adjacent ones). By Lemma~\ref{s:7.3}(b) there is exactly one such block $B_0$ and all other blocks are $K_2$. If $B_0$ has one cut vertex, it is a leaf block with $\nu(B_0)=3$; the other leaf blocks contain the fourth non-cut vertex, so there is exactly one more leaf block (a $K_2$), the block--cut tree is a path, and $G=\mathrm{Ch}(2,c,4)$. If $B_0$ has two antipodal cut vertices $u,v$, then $\nu(B_0)=2$, the leaf blocks are $K_2$'s containing the other two non-cut vertices, so there are exactly two of them, the block--cut tree is a path through $B_0$, and $G=\mathrm{PC}(\alpha,\beta)$. 
\end{proof}

\begin{lemma}[{values}]\label{s:7.7}
For $c\ge1$ ($n=c+4$):
\[
N(\mathbb T^1_n)=M_n,\qquad N(\Delta_n)=M_n+1,\qquad N(D_n(3;3))=M_n+2=\tfrac{(n-1)(n+6)}2,
\]
\[
N(\mathrm{Ch}(2,c,4))=M_n+c,\qquad N(\mathrm{PC}(\alpha,\beta))=M_n+c+2\alpha\beta,
\]
and for $c\ge3$, $N(\mathbb T^2_n)=M_n+c$.

\end{lemma}
\begin{proof}
By eq.~\eqref{eq:2.4} with the values of \S\ref{sec:2.6}. For $\mathbb T^1_n$ (two forks), $N=2+2+\binom{c-1}2+8(c-1)+16=M_n$; replacing a fork by a triangle raises $s$ by $1$ and keeps $h$, which gives $\Delta_n$ and $D_n(3;3)$ (the value of $D_n(3;3)$ is \cite[Prop.~3.5]{DO21}). For $\mathrm{Ch}(2,c,4)$: $N=1+6+\binom{c-1}2+9(c-1)+14=M_n+c$ (also by eq.~\eqref{eq:1.1}). For $\mathbb T^2_n$, apply eq.~\eqref{eq:2.4} to the path $x_2\cdots x_c$, with the rooted graph ``a leaf and a pendant path of two vertices'' at $x_2$ ($h=6$, $s=4$) and a fork at $x_c$: $N=4+2+\binom{c-2}2+10(c-2)+24=\binom{c-2}2+10c+10$, and $\binom{c-1}2=\binom{c-2}2+c-2$ gives $M_n+c$. For $\mathrm{PC}(\alpha,\beta)$, use Lemma~\ref{s:2.3}(a),(c) with core $C_4=uw_1vw_2$ and $y_u=\alpha$, $y_v=\beta$; by Lemma~\ref{s:2.5}, $N(C_4)=13$, $N(C_4)_u=N(C_4)_v=7$ and $N(C_4)_{uv}=3$, so
\[
N=T(\alpha)+T(\beta)+13+7(\alpha+\beta)+3\alpha\beta=\frac{c^2+15c+26}2+2\alpha\beta=M_n+c+2\alpha\beta,
\]
using $T(\alpha)+T(\beta)=\frac{c^2+c}2-\alpha\beta$. 
\end{proof}

\emph{Trees with four leaves.} Such a tree has $\sum_v(\deg v-2)=-2$, so either it has one vertex of degree $4$ and all others of degree at most $2$, a \emph{spider} $X(a_1,a_2,a_3,a_4)$ with legs of $a_i\ge1$ vertices and $n=1+\sum a_i$; or it has exactly two vertices $u,v$ of degree $3$, an \emph{H-tree} $H(a_1,a_2;m;b_1,b_2)$ with legs of $a_1,a_2$ vertices at $u$ and $b_1,b_2$ at $v$, and $m\ge0$ inner vertices on the $u$--$v$ path, $n=2+a_1+a_2+b_1+b_2+m$. Then $\mathbb T^1_n=H(1,1;c-2;1,1)$ ($c\ge2$) and $\mathbb T^2_n=H(2,1;c-3;1,1)$.

\begin{lemma}[{trees with four leaves}]\label{s:7.8}
(a) With $A=(a_1+1)(a_2+1)$ and $B=(b_1+1)(b_2+1)$:
\[
N(X(a_1,\dots,a_4))=\prod_{i=1}^4(a_i+1)+\sum_{i=1}^4T(a_i),
\]
\[
N(H(a_1,a_2;m;b_1,b_2))=AB+(m+1)(A+B)+T(a_1)+T(a_2)+T(b_1)+T(b_2)+T(m).
\]

(b) Replacing two legs $a,b\ge2$ at the same branch vertex by legs $1$ and $a+b-1$ keeps $n$ and the four leaves, and lowers $N$ by $(a-1)(b-1)(Q'-1)$ in a spider ($Q'\ge4$ the product of $a_i+1$ over the other two legs) and by $(a-1)(b-1)(B+m)$ in an H-tree (legs at $u$).

(c) For $H(a,1;m;b,1)$, with $s=a+b-2$ and $c=a+b+m$,
\[
N(H(a,1;m;b,1))-M_n=s(c+1-s)+3(a-1)(b-1).
\]

(d) Let $c\ge3$. Every tree with four leaves other than $\mathbb T^1_n$ and $\mathbb T^2_n$ has $N\ge M_n+c+1$.

\end{lemma}
The minimum part of (d), that every tree with four leaves other than $\mathbb T^1_n$ has $N>M_n$, is Li--Wang \cite[Thm.~1]{LW12} for $p=4$; the lemma gives a short independent proof of that case together with the second value, which we did not find in the literature.

\begin{proof}
(a) A set through the centre of a spider is the centre plus an initial segment (possibly empty) of each leg; every other set is an interval inside one leg. In an H-tree, the sets through $u$ and $v$ number $AB$; those through $u$ only are $A$ times an initial segment of the $u$--$v$ path of $0,\dots,m$ inner vertices, and symmetrically for $v$; those through neither are intervals inside a leg or inside the inner path. (This is the decomposition of \cite[proof of Thm.~3.4]{DO21}.)

(b) $(a+1)(b+1)-2(a+b)=(a-1)(b-1)$ and $T(a)+T(b)-T(1)-T(a+b-1)=-(a-1)(b-1)$; insert these in (a).

(c) Substitute $A=2(a+1)$, $B=2(b+1)$, $m=c-2-s$ in (a) and expand.

(d) Spiders: merging as in (b) strictly lowers $N$ and ends at the spider $X(1,1,1,c)$, and $N(X(1,1,1,c))=8(c+1)+3+T(c)=M_n+2c-2$, which is at least $M_n+c+1$. H-trees: merging at $u$ and at $v$ ends at some $H(a,1;m;b,1)$, strictly below the start unless no merge was made. For $H(a,1;m;b,1)$ use (c), where $0\le s\le c-2$ (as $m\ge0$): $s=0$ is $\mathbb T^1_n$; $s=1$ is $\mathbb T^2_n$ (value $M_n+c$); for $2\le s\le c-2$ (so $c\ge4$) the concave function $s(c+1-s)$ is at least $\min\{2(c-1),3(c-2)\}\ge c+1$. A tree that needed a merge is strictly above its merged form, and that form has a leg of $a+b-1\ge3$ vertices, so $s\ge2$ and $N\ge M_n+c+2$. 
\end{proof}

\begin{lemma}[{non-edges that keep $c$}]\label{s:7.9}
Let $c\ge3$. Write $\ell_1,\ell_1'$ for the leaves at $x_1$ and $\ell,\ell'$ for the leaves at $x_c$, and $c(\cdot)$ for the number of cut vertices.

(a) The non-edges $xy$ of $\mathbb T^1_n$ with $c(\mathbb T^1_n+xy)=c$ are the twin pairs $\{\ell_1,\ell_1'\}$, $\{\ell,\ell'\}$, for which $\mathbb T^1_n+xy\cong\Delta_n$, and the four pairs $\{\ell_1,x_2\}$, $\{\ell_1',x_2\}$, $\{\ell,x_{c-1}\}$, $\{\ell',x_{c-1}\}$, for which $d=N(\mathbb T^1_n+xy)-N(\mathbb T^1_n)=c+2$.

(b) The non-edges $xy$ of $\Delta_n$ with $c(\Delta_n+xy)=c$ are the twin pair $\{\ell,\ell'\}$, for which $\Delta_n+xy\cong D_n(3;3)$, and $\{\ell,x_{c-1}\}$, $\{\ell',x_{c-1}\}$, for which $d=c+2$.

(c) No non-edge $xy$ of $D_n(3;3)$ has $c(D_n(3;3)+xy)=c$.

\end{lemma}
\begin{proof}
All blocks of the three graphs are complete ($K_2$ or $K_3$), so two non-adjacent vertices lie in no common block and are separated by at least one cut vertex (one on the block--cut tree path between them). By Lemma~\ref{s:7.4}(a), $c$ is kept if and only if every vertex separating $x$ from $y$ leaves at least three components.

(a) In the tree $\mathbb T^1_n$ the separating vertices are the inner vertices of the $x$--$y$ path, and only $x_1,x_c$ have degree $3$. As $c\ge3$, a path through both also passes $x_2$ (of degree 2), so the path has exactly one inner vertex, $x_1$ or $x_c$; that is, $x,y$ are two neighbours of $x_1$ or of $x_c$, which gives the list. The first two pairs are twins (Lemma~\ref{s:7.5}; adding $\ell_1\ell_1'$ turns the fork at $x_1$ into a triangle). For $\{\ell_1,x_2\}$: a set containing $\ell_1$ and $x_2$ is connected in $\mathbb T^1_n$ if and only if it contains $x_1$, so the lost sets are $\{\ell_1\}\cup S'$ with $S'$ a connected set through $x_2$ in the component of $\mathbb T^1_n-x_1$ containing $x_2$ (the path $x_2\cdots x_c$ with a fork at $x_c$): $c-2$ initial segments that stop before $x_c$, and $4$ that contain $x_c$. So $d=c+2$.

(b) In $\Delta_n$ the cut vertices are $x_1,\dots,x_c$; $\Delta_n-x_1$ has two components ($\{w_1,w_2\}$ and the rest), $\Delta_n-x_i$ has two for $1<i<c$, and $\Delta_n-x_c$ has three. So $x,y$ must be separated by $x_c$ alone (in particular $x,y\ne x_c$), so the block--cut tree path between them has the single inner cut vertex $x_c$, that is, $x,y$ lie in two different blocks at $x_c$, which are $\{x_c,\ell\}$, $\{x_c,\ell'\}$ and $\{x_{c-1},x_c\}$. The twin pair gives $D_n(3;3)$. For $\{\ell,x_{c-1}\}$ the lost sets are $\{\ell\}\cup S'$ with $S'$ a connected set through $x_{c-1}$ of the path $x_{c-1}\cdots x_1$ with the triangle at $x_1$: $c-2+4$ of them.

(c) Every cut vertex $z$ of $D_n(3;3)$ leaves exactly two components, and every non-adjacent pair is separated by a cut vertex. 
\end{proof}

\begin{theorem}[{$c=n-4$}]\label{s:7.10}
For every $n\ge4$,
\[
\min_{G\in\mathcal H(n,n-4)}N(G)=M_n=\frac{n^2+5n-10}2 .
\]
The minimiser is unique: $C_4$ for $n=4$, and $\mathbb T^1_n=\mathbb T^1(n,4)=\mathrm{Ch}(3,n-4,3)$ for $n\ge5$.
\end{theorem}

\begin{theorem}[{graphs with a cycle}]\label{s:7.11}
Let $n\ge5$ and let $G\in\mathcal H(n,n-4)$ not be a tree. Then $N(G)\ge M_n+1$, with equality if and only if $G\cong\Delta_n$, or $n=5$ and $G\cong\mathrm{Ch}(2,1,4)$ ($C_4$ with a pendant vertex).
\end{theorem}

\begin{theorem}[{the next values}]\label{s:7.12}
Let $n\ge7$, so $c=n-4\ge3$. Then
\[
N(\mathbb T^1_n)=M_n,\qquad N(\Delta_n)=M_n+1,\qquad N(D_n(3;3))=M_n+2,
\]
\[
N(\mathrm{Ch}(2,c,4))=N(\mathbb T^2_n)=M_n+c,
\]
and every other $G\in\mathcal H(n,n-4)$ has $N(G)\ge M_n+c+1$.
\end{theorem}

\begin{proof}[Proof of Theorem~\ref{s:7.10}]
For $n=4$, $c=0$: the 2-connected graphs of order 4 are $C_4$, $K_4-e$ and $K_4$, with $N=13,14,15$; the cycle is the minimiser by \cite[Thm.~2.10]{DO21}, and $M_4=13$. Let $n\ge5$. The trees in $\mathcal H(n,n-4)$ are the trees with four leaves, since in a tree the non-cut vertices are the leaves; for $n=5$ this is only $K_{1,4}=\mathbb T^1_5$, and for $n\ge6$ Li--Wang \cite[Thm.~1]{LW12} (as \cite[Thm.~3.3]{DO21}) gives $N\ge N(\mathbb T^1(n,4))=M_n$ (Lemma~\ref{s:7.7}), with equality only for $\mathbb T^1_n$ (for $n\ge7$ this is also Lemma~\ref{s:7.8}(d)). For a non-tree $G$ we show $N(G)>M_n$ by induction on $|E(G)|$. If $G$ is rigid, Lemma~\ref{s:7.7} gives $N(G)\ge M_n+c>M_n$. Otherwise Lemma~\ref{s:7.6} gives an edge $e$ with $G'=G-e\in\mathcal H(n,n-4)$, and by Lemma~\ref{s:7.5} and the induction hypothesis (or the tree case), $N(G)\ge N(G')+1\ge M_n+1$. 
\end{proof}

\begin{proof}[Proof of Theorem~\ref{s:7.11}]
Let $G$ be a non-tree in $\mathcal H(n,n-4)$. If $G$ is rigid, then by Lemma~\ref{s:7.7}, $N(\mathrm{Ch}(2,c,4))=M_n+c$, which equals $M_n+1$ only for $c=1$ ($n=5$), and $N(\mathrm{PC}(\alpha,\beta))\ge M_n+c+2\ge M_n+4$. Otherwise take $e$ and $G'=G-e$ as in Lemma~\ref{s:7.6}. Then $N(G)=N(G')+d$ with $N(G')\ge M_n$ (Theorem~\ref{s:7.10}) and $d\ge1$ (Lemma~\ref{s:7.5}), so $N(G)\ge M_n+1$, with equality if and only if $G'\cong\mathbb T^1_n$ and the ends of $e$ are twins in $G'$. The twins of $\mathbb T^1_n$ are two leaves with a common neighbour (for $c=1$, any two of the four leaves), and adding such an edge gives $\Delta_n$. Conversely $N(\Delta_n)=M_n+1$ (Lemma~\ref{s:7.7}). 
\end{proof}

\begin{proof}[Proof of Theorem~\ref{s:7.12}]
Let $n\ge7$ ($c\ge3$). Call $\mathbb T^1_n$, $\Delta_n$, $D_n(3;3)$, $\mathrm{Ch}(2,c,4)$ and $\mathbb T^2_n$ the five \emph{named} graphs; their values are Lemma~\ref{s:7.7}. We prove by induction on $|E(G)|$: \emph{every $G\in\mathcal H(n,n-4)$ is named or has $N(G)\ge M_n+c+1$.}

\begin{itemize}
\item Trees: Lemma~\ref{s:7.8}(d).
\item Rigid graphs: $\mathrm{Ch}(2,c,4)$ is named, and $N(\mathrm{PC}(\alpha,\beta))\ge M_n+c+2$.
\item Otherwise take $e=xy$ and $G'=G-e\in\mathcal H(n,n-4)$ from Lemma~\ref{s:7.6}; then $N(G)=N(G')+d$ with $d\ge1$, and $G'$ satisfies the claim. If $N(G')\ge M_n+c$ (that is, $G'$ is $\mathrm{Ch}(2,c,4)$, $\mathbb T^2_n$ or not named), then $N(G)\ge M_n+c+1$. If $G'=\mathbb T^1_n$, then $G=\mathbb T^1_n+xy$ with $c$ kept, so by Lemma~\ref{s:7.9}(a) either $G\cong\Delta_n$ or $N(G)=M_n+c+2$. If $G'=\Delta_n$, then by Lemma~\ref{s:7.9}(b) either $G\cong D_n(3;3)$ or $N(G)=M_n+1+c+2$. And $G'=D_n(3;3)$ is impossible by Lemma~\ref{s:7.9}(c). 
\end{itemize}
\end{proof}

Since $M_n<M_n+1<M_n+2<M_n+c$ for $c\ge3$, Theorem~\ref{s:7.12} says that for $n\ge7$ the four smallest values of $N$ on $\mathcal H(n,n-4)$ are $M_n$, $M_n+1$, $M_n+2$, $M_n+c$, attained by exactly one, one, one and two graphs. By computer (\S\ref{sec:8.5}), the next value is $M_n+c+1$ for $7\le n\le16$ (three graphs for $n=7$, two for $8\le n\le16$). Theorems~\ref{s:7.10} and \ref{s:7.11} hold for all $n\ge5$ as proved; Lemmas~\ref{s:7.8}(d) and \ref{s:7.9} are used only for Theorem~\ref{s:7.12}.

\begin{corollary}\label{s:7.13}
(a) For $n\ge6$, among the unicyclic graphs of order $n$ with exactly $n-4$ cut vertices, $N$ is minimised uniquely by $\Delta_n$, with $N=(n^2+5n-8)/2$; for $n=5$ by $\Delta_5$ and $\mathrm{Ch}(2,1,4)$, with $N=21$. This answers \cite[Problem~4.1]{DO26a} for $c=n-4$.

(b) For $n\ge7$, among the bicyclic graphs of order $n$ with exactly $n-4$ cut vertices, $N$ is minimised uniquely by $D_n(3;3)$, with $N=(n-1)(n+6)/2$.

(c) Conjecture~\ref{s:1.1} holds for $c=n-4$: the two chains are $\mathrm{Ch}(3,c,3)$ and $\mathrm{Ch}(2,c,4)$, and the first wins by $c$.
\end{corollary}

\begin{proof}
(a) and (b) follow from Theorems~\ref{s:7.11} and \ref{s:7.12}, since $\Delta_n$ and $\mathrm{Ch}(2,c,4)$ are unicyclic, $D_n(3;3)$ is bicyclic, and $\mathbb T^1_n$, $\mathbb T^2_n$ are trees. (c) is Theorem~\ref{s:7.10} with Lemma~\ref{s:7.7}. 
\end{proof}

\begin{remark}[{what was known for $c=n-4$}]\label{s:7.14}
The tree case of Theorem~\ref{s:7.10} is Li--Wang \cite[Thm.~1]{LW12} with $p=4$. The class of graphs with $p$ pendant vertices is treated in \cite[Thm.~3.4]{DO21}, and a graph with four non-cut vertices has $p(G)\in\{0,\dots,4\}$ pendant vertices. If $p(G)=4$, \cite[Thm.~3.4]{DO21} gives Theorem~\ref{s:7.10} for $G$; if $p(G)=0$ and $n\ge6$, \cite[Thm.~3.11]{DO21} gives $N(G)\ge N(D_n(3;3))=M_n+2$, so $D_n(3;3)$, the minimiser without pendant vertices, is the third graph of Theorem~\ref{s:7.12}. If $1\le p(G)\le3$, the bounds of \cite[Thm.~3.4]{DO21} ($(n^2+3n-4)/2$ for $p=1$, $N(\mathbb T^1(n,p))$ for $p=2,3$) are below $M_n$; so Theorem~\ref{s:7.10} is new exactly for the graphs with one, two or three pendant vertices, all of which have a cycle. Theorems~\ref{s:7.11}, \ref{s:7.12} and Corollary~\ref{s:7.13} are new.
\end{remark}

\section{General $c$}\label{sec:8}

\subsection{Which chain wins}\label{sec:8.1}

Conjecture~\ref{s:1.1} reduces the Problem to a one-parameter optimisation inside the chains, which Lemma~\ref{s:2.13}(a) makes explicit. With $\sigma=n-c+2$, the increment formula in eq.~\eqref{eq:2.6} shows that the best $a$ is essentially the least $a$ with $a(\sigma-a-1)\ge2(c+1)$, capped at $\lfloor\sigma/2\rfloor$. For fixed $n$, as $c$ grows, the optimal chain passes through the tadpole $\mathrm{Ch}(2,c,n-c)$ (for $c$ up to about $n/2$), then a fork and a cycle $\mathrm{Ch}(3,c,n-c-1)$, then two cycles $C_a,C_b$ with $a$ growing until they balance, then balanced pairs that shrink, and finally $\mathrm{Ch}(3,n-5,4)$, $\mathbb T^1(n,4)$, $\mathbb T^1(n,3)$ and $P_n$. For example, for $n=30$ the optimal chain is the tadpole for $c\le13$, $\mathrm{Ch}(3,c,n-c-1)$ for $14\le c\le16$, and then $\mathrm{Ch}(a,c,b)$ with $(a,b)=(4,11)$, $(5,9)$, $(6,7)$, $(6,6)$, $(5,6)$, $(5,5)$, $(4,5)$, $(4,4)$, $(3,4)$, $(3,3)$, $(2,3)$, $(2,2)$ for $c=17,\dots,28$.

The optimal chain is unique except at exact ties. The first ties are at $(n,c)=(12,6)$, where $\mathrm{Ch}(3,6,5)$ and $\mathrm{Ch}(4,6,4)$ both have $N=141$, and then at $(14,7)$, $(17,9)$, $(20,11)$, $(23,13)$, $(24,14)$, $(26,15)$, $(29,17)$, \dots{} . Also, $M(n,c)$ is not monotone in $c$: for $n=12$ the minima for $c=0,1,\dots,10$ are
\[
133,\ 168,\ 186,\ 190,\ 183,\ 167,\ 141,\ 117,\ 97,\ 87,\ 78 .
\]
(This comparison is at fixed $c$. \cite[Prop.~3.5]{DO21} compares double tadpoles at fixed $n$ with the connecting path, and hence $c$, varying, which is a different question.)

\subsection{The computations}\label{sec:8.2}

Table~\ref{tab:3} gives the exact minimum of $N$ over $\mathcal H(n,c)$ for $n\le12$, with the minimisers; P, F and $C_k$ denote the gadgets $E_2$ (a pendant vertex), $E_3$ (a fork) and $E_k$ (a cycle), and ``P-$C_5$'' stands for $\mathrm{Ch}(2,c,5)$. The column $c=0$ is $N(C_n)$ \cite[Thm.~2.10]{DO21}.

\begin{table}[ht]
\centering
\scriptsize\setlength{\tabcolsep}{2.2pt}
\begin{tabular}{c|ccccccccccc}
\hline
$n$ & $c=0$ & $1$ & $2$ & $3$ & $4$ & $5$ & $6$ & $7$ & $8$ & $9$ & $10$ \\
\hline
4 & 13 & \begin{tabular}[t]{@{}c@{}}11\\P-F\end{tabular} & \begin{tabular}[t]{@{}c@{}}10\\P-P\end{tabular} &  &  &  &  &  &  &  &  \\
5 & 21 & \begin{tabular}[t]{@{}c@{}}20\\F-F\end{tabular} & \begin{tabular}[t]{@{}c@{}}17\\P-F\end{tabular} & \begin{tabular}[t]{@{}c@{}}15\\P-P\end{tabular} &  &  &  &  &  &  &  \\
6 & 31 & \begin{tabular}[t]{@{}c@{}}33\\P-$C_5$\end{tabular} & \begin{tabular}[t]{@{}c@{}}28\\F-F\end{tabular} & \begin{tabular}[t]{@{}c@{}}24\\P-F\end{tabular} & \begin{tabular}[t]{@{}c@{}}21\\P-P\end{tabular} &  &  &  &  &  &  \\
7 & 43 & \begin{tabular}[t]{@{}c@{}}48\\P-$C_6$\end{tabular} & \begin{tabular}[t]{@{}c@{}}46\\P-$C_5$\end{tabular} & \begin{tabular}[t]{@{}c@{}}37\\F-F\end{tabular} & \begin{tabular}[t]{@{}c@{}}32\\P-F\end{tabular} & \begin{tabular}[t]{@{}c@{}}28\\P-P\end{tabular} &  &  &  &  &  \\
8 & 57 & \begin{tabular}[t]{@{}c@{}}66\\P-$C_7$\end{tabular} & \begin{tabular}[t]{@{}c@{}}66\\P-$C_6$\end{tabular} & \begin{tabular}[t]{@{}c@{}}59\\F-$C_4$\end{tabular} & \begin{tabular}[t]{@{}c@{}}47\\F-F\end{tabular} & \begin{tabular}[t]{@{}c@{}}41\\P-F\end{tabular} & \begin{tabular}[t]{@{}c@{}}36\\P-P\end{tabular} &  &  &  &  \\
9 & 73 & \begin{tabular}[t]{@{}c@{}}87\\P-$C_8$\end{tabular} & \begin{tabular}[t]{@{}c@{}}90\\P-$C_7$\end{tabular} & \begin{tabular}[t]{@{}c@{}}85\\P-$C_6$\end{tabular} & \begin{tabular}[t]{@{}c@{}}72\\F-$C_4$\end{tabular} & \begin{tabular}[t]{@{}c@{}}58\\F-F\end{tabular} & \begin{tabular}[t]{@{}c@{}}51\\P-F\end{tabular} & \begin{tabular}[t]{@{}c@{}}45\\P-P\end{tabular} &  &  &  \\
10 & 91 & \begin{tabular}[t]{@{}c@{}}111\\P-$C_9$\end{tabular} & \begin{tabular}[t]{@{}c@{}}118\\P-$C_8$\end{tabular} & \begin{tabular}[t]{@{}c@{}}115\\P-$C_7$\end{tabular} & \begin{tabular}[t]{@{}c@{}}104\\F-$C_5$\end{tabular} & \begin{tabular}[t]{@{}c@{}}86\\F-$C_4$\end{tabular} & \begin{tabular}[t]{@{}c@{}}70\\F-F\end{tabular} & \begin{tabular}[t]{@{}c@{}}62\\P-F\end{tabular} & \begin{tabular}[t]{@{}c@{}}55\\P-P\end{tabular} &  &  \\
11 & 111 & \begin{tabular}[t]{@{}c@{}}138\\P-$C_{10}$\end{tabular} & \begin{tabular}[t]{@{}c@{}}150\\P-$C_9$\end{tabular} & \begin{tabular}[t]{@{}c@{}}150\\P-$C_8$\end{tabular} & \begin{tabular}[t]{@{}c@{}}141\\P-$C_7$\end{tabular} & \begin{tabular}[t]{@{}c@{}}122\\F-$C_5$\end{tabular} & \begin{tabular}[t]{@{}c@{}}101\\F-$C_4$\end{tabular} & \begin{tabular}[t]{@{}c@{}}83\\F-F\end{tabular} & \begin{tabular}[t]{@{}c@{}}74\\P-F\end{tabular} & \begin{tabular}[t]{@{}c@{}}66\\P-P\end{tabular} &  \\
12 & 133 & \begin{tabular}[t]{@{}c@{}}168\\P-$C_{11}$\end{tabular} & \begin{tabular}[t]{@{}c@{}}186\\P-$C_{10}$\end{tabular} & \begin{tabular}[t]{@{}c@{}}190\\P-$C_9$\end{tabular} & \begin{tabular}[t]{@{}c@{}}183\\P-$C_8$\end{tabular} & \begin{tabular}[t]{@{}c@{}}167\\F-$C_6$\end{tabular} & \begin{tabular}[t]{@{}c@{}}141\\F-$C_5$, $C_4$-$C_4$\end{tabular} & \begin{tabular}[t]{@{}c@{}}117\\F-$C_4$\end{tabular} & \begin{tabular}[t]{@{}c@{}}97\\F-F\end{tabular} & \begin{tabular}[t]{@{}c@{}}87\\P-F\end{tabular} & \begin{tabular}[t]{@{}c@{}}78\\P-P\end{tabular} \\
\hline
\end{tabular}
\caption{The minimum of $N$ over $\mathcal H(n,c)$ for $n\le12$, with all minimisers.}
\label{tab:3}
\end{table}

In every case the minimum equals $M(n,c)$, and the minimisers are exactly the predicted chains: unique, except at $(12,6)$, where the search finds exactly the two tied chains. For $n\le10$ the search covered all connected graphs; for $n=11,12$ it covered the connected graphs with at most $2n-4$ edges, which by Theorem~\ref{s:3.6}(1) contain every minimiser with $c\ge1$, so these searches are exhaustive as well (\S\ref{sec:8.5}).

Beyond $n=12$ we have evidence only. For $13\le n\le16$ we searched all connected graphs with at most three independent cycles ($|E|\le n+2$). The minima and the number of minimisers agree with Conjecture~\ref{s:1.1} for every $c$; for $c\le4$ and $c\ge n-4$ this is now implied by Theorem~\ref{s:1.2}. The searches include the first strict two-cycle winner $\mathrm{Ch}(4,7,4)$ at $(13,7)$, the two tied graphs $\mathrm{Ch}(3,7,6)$ and $\mathrm{Ch}(4,7,5)$ at $(14,7)$, and $\mathrm{Ch}(4,8,4)$ at $(14,8)$. The chain values were also compared with wider explicit families: graphs with stars of up to five leaves as end gadgets and one internal cycle bead in any position ($n\le24$), and three-armed spiders whose arms end in arbitrary gadgets ($n\le22$). No competitor ever does as well as the best chain.

\emph{Two-cycle chains.} Up to $n=11$ every minimiser has at most one cycle, and it is tempting to extrapolate that the answer is always a tadpole or a fork and a cycle; this is false. A chain with two cycles first appears at $(12,6)$, tied with $\mathrm{Ch}(3,6,5)$. At $(13,7)$ the double tadpole $\mathrm{Ch}(4,7,4)$, two 4-cycles joined by a path, wins outright: $N=160$, below the $161$ of the best chain with one cycle. This is where $N$ differs most visibly from $F$, for which the tadpole is optimal, for every $k$, among the graphs with $k$ cut vertices that have a cycle and girth at least $k$ \cite[Thm.~4.9]{PR25}.

\subsection{Blocks with more roots}\label{sec:8.3}

For a block with $j\ge3$ cut vertices one needs lower bounds for $N(B)_S$ with $|S|\ge3$. The natural candidate is the value of the cycle with $S$ spread evenly. For integers $\ell\ge1$ and $m\ge0$ let
\[
\mu_\ell(m)=\min\Big\{\sum_{i=1}^\ell T(g_i):\ g_i\ge0,\ \sum_ig_i=m\Big\}=(\ell-\rho)\,T(q)+\rho\,T(q+1),
\]
where $m=q\ell+\rho$ with $0\le\rho<\ell$;
the minimum being attained at the balanced composition since $T$ is convex. By Lemma~\ref{s:2.5}, $\min_{|S|=\ell}N(C_k)_S=1+\mu_\ell(k-\ell)$, and $\mu_1(k-1)=X_k$, $1+\mu_2(k-2)=Q(k)$.

\begin{conjecture}\label{s:8.1}
If $B$ is 2-connected of order $k$ and $S\subseteq V(B)$ with $|S|=\ell\ge1$, then $N(B)_S\ge1+\mu_\ell(k-\ell)$.
\end{conjecture}

\begin{lemma}\label{s:8.2}
Conjecture~\ref{s:8.1} holds (a) if $\ell\ge k/2$; (b) if $S$ lies on a common cycle of $B$ (in particular for $\ell\le2$, which gives Lemmas~\ref{s:2.8}(a) and \ref{s:2.10}); (c) for all $S$ when $k\le9$ (by computer).

\end{lemma}
\begin{proof}
(a) If $k-\ell\le\ell$, the balanced gaps are $0$ or $1$, so $1+\mu_\ell(k-\ell)=k-\ell+1$, which is Lemma~\ref{s:2.6}(i).

(b) Take an ear decomposition starting at a cycle $D\supseteq S$. By Lemma~\ref{s:2.5}, $N(D)_S=1+\sum T(g_i)\ge1+\mu_\ell(|D|-\ell)$. No ear has an inner vertex in $S$, so each step is as in Lemma~\ref{s:2.8}: with $Z=S$, $m=k'-\ell\ge0$ and $t$ inner vertices, Lemma~\ref{s:2.6} gives $\beta_x,\beta_y\ge\max(m,1)$, $\gamma_{xy}\ge m+1$ and $\beta_{xy}\ge1$, and we need the quantity in eq.~\eqref{eq:2.2} to be at least $\mu_\ell(m+t)-\mu_\ell(m)=\sum_{i=0}^{t-1}(\lfloor(m+i)/\ell\rfloor+1)$ (raising $m$ by one raises a smallest part $\lfloor m/\ell\rfloor$ of the balanced composition, which costs $\lfloor m/\ell\rfloor+1$). For $\ell=1$ this is the computation of Lemma~\ref{s:2.8}. For $\ell\ge2$ the right side is at most $(t'+1)(\frac m2+1)+\frac{t'(t'+1)}4$ with $t'=t-1$; if $m\ge1$, the quantity in eq.~\eqref{eq:2.2} exceeds it by at least $\frac32t'm+\frac m2+\frac{t'^2-7t'}4\ge\frac{t'^2-t'+2}4>0$, and if $m=0$ by at least $t'+\frac{t'^2-3t'}4=\frac{t'(t'+1)}4\ge0$.

(c) We checked every $S$ in every 2-connected graph of order at most $9$ ($538$ graphs of order at most $7$, and $7\,123$ and $194\,066$ of orders $8$ and $9$); there is no violation, and the bound is attained for every $\ell$. 
\end{proof}

What is missing for a full proof of Conjecture~\ref{s:8.1} is the ear step when an ear's inner vertices contain points of $S$: then no old set survives, and the count has to be redone along the ear. Three vertices of a 2-connected graph need not lie on a common cycle ($K_{2,3}$), so (b) does not cover everything; for 3-connected blocks and $\ell=3$ it does, since any three vertices of a 3-connected graph lie on a cycle (Dirac \cite{Dir60}). Note also that $K_{2,m}$, with $S$ the $m$ vertices of degree 2, attains the bound ($N_S=3=1+\mu_m(2)$), so equality does not characterise cycles once $\ell\ge3$.

\emph{How far this gets.} With Lemma~\ref{s:2.3}(c), Conjecture~\ref{s:8.1} bounds the contribution of a block with $j$ roots by $(k^2-k+1)+\sum_{\ell=1}^{j}(1+\mu_\ell(k-\ell))\,e_\ell(y)$, where $e_\ell$ are the elementary symmetric polynomials of the weights $y_r$. For $j\le2$ this is attained by one graph, the antipodal cycle, which is what makes Lemma~\ref{s:3.3} work. For $j\ge3$ and $k\ge4$ no graph attains it (equality in $N(B)$ forces a cycle, and three vertices of $C_k$ are never pairwise antipodal), so it can only be used with slack; where the slack is large, as in Proposition~\ref{s:3.7} and Lemma~\ref{s:6.4}, even $N(B)_Z\ge1$ suffices.

\subsection{Open problems}\label{sec:8.4}

\begin{enumerate}
\item \emph{Conjecture~\ref{s:1.1} for $5\le c\le n-5$.} By Theorem~\ref{s:1.2} and the computations of \S\ref{sec:8.2}, the first open cases have $n=13$.
\item \emph{The general reduction.} The proofs for $c=3,4$ suggest a general method: the bundle lemma (valid whenever $R>3$) at every cut vertex, the two-cut block lemma, the branch lemma for a cycle next to an end, the bead lemma for a cycle between two path edges, the middle-bundle lemma at every internal vertex of the path, and re-hanging for branching block--cut trees. What is missing in general is (i) a bound for a block with $j$ cut vertices, $3\le j<c$, some of whose roots carry branches that themselves contain cut vertices (Conjecture~\ref{s:8.1} would supply the block factor, but the comparison graph must be a chain, which leads back to (ii) and (iii)); (ii) the comparison of a general branching block--cut tree with a path, of which the spider of \S\ref{sec:6.2} is the first case; and (iii) internal cycle beads at arbitrary positions: Lemma~\ref{s:6.2} treats a bead whose two sides are an edge followed by an end gadget, while for larger $c$ a bead can sit between longer paths that carry further beads and bundles.
\item \emph{Conjecture~\ref{s:8.1}} for all 2-connected graphs.
\item \emph{Unicyclic graphs} \cite[Problem~4.1]{DO26a} for $5\le c\le n-5$, and for $c=n-3$.
\item \emph{The number $F$.} The minimisers of $F$ with $k\ge5$ cut vertices among all graphs are open \cite[\S5]{PR25}; for $N$, the two-cycle phenomenon of \S\ref{sec:8.2} suggests that the answer for $F$ may also leave the tadpole family.
\end{enumerate}

\subsection{Computer verification}\label{sec:8.5}

The exact minima of Table~\ref{tab:3} were computed with nauty's \texttt{geng} \cite{MP14}, which lists the connected graphs up to isomorphism, and C programs that find the cut vertices and count connected sets by bitmask search: all connected graphs for $n\le10$ ($11\,716\,571$ graphs for $n=10$), and the connected graphs with at most $2n-4$ edges for $n=11,12$ ($147\,788\,327$ graphs for $n=12$), which suffices by Theorem~\ref{s:3.6}(1). For $n\le9$ two counting methods agree on every graph, and the maxima reproduce the formula of \cite[Thm.~2.8]{DO21} for every $(n,c)$; for $n\le7$ the search was repeated without nauty. For $c=4$ and $n\le12$, a second counter with a different algorithm confirmed the minimum, its uniqueness and the second-smallest values of Remark~\ref{s:6.6}. For $c=n-4$, two independent complete lists of $\mathcal H(n,n-4)$ (one generated from scratch for $n\le14$, one from \texttt{geng} for $n\le16$ with $|E|\le n+2$, which suffices by Lemma~\ref{s:7.3}(c)) were matched graph by graph; the classes have $3,7,17,32,60,97,155,230,336,468,643,855,1125$ graphs for $n=4,\dots,16$.

In addition, every formula and inequality of Sections~\ref{sec:2}--\ref{sec:7} was checked numerically: the block lemmas and Lemma~\ref{s:3.3} on all 2-connected graphs of order at most $7$ with all choices of roots, the closed forms against direct counts, the inequalities over large parameter ranges, every reduction step of Sections~\ref{sec:5} and~\ref{sec:6} on all reduced configurations up to $n=22$ or $30$, and the theorems against the exhaustive data. The central routines are reproduced in the Appendix; the complete scripts are available from the authors.

\section*{Appendix. Selected parts of the scripts}

The computations of \S\ref{sec:8.5} use two kinds of programs: C programs that read graphs in graph6 format from nauty's \texttt{geng} and compute, for every graph, its number of cut vertices and its number of connected sets; and Python scripts that check the formulas and inequalities of the paper against direct counts. We reproduce the central routines here. The complete scripts are available from the authors.

\emph{Counting connected sets (C).} A vertex set is stored as a bitmask, and \texttt{adj[v]} is the bitmask of the neighbours of the vertex \texttt{v}. The function \texttt{connected} tests by breadth-first search whether a set induces a connected subgraph, and \texttt{cutcount} returns the number of cut vertices. The functions \texttt{count\_bfs} and \texttt{count\_dp} count the connected sets in two independent ways; the second one uses that a set with at least two vertices is connected if and only if it contains a vertex whose removal leaves a connected set to which this vertex is adjacent. In the exhaustive searches for $n\le9$ the two counts were compared on every graph.

{\scriptsize
\begin{verbatim}
#define MAXN 16
static int n;                        /* number of vertices                 */
static uint32_t adj[MAXN];           /* adj[v] = bitmask of the neighbours */
static unsigned char conn[1<<MAXN];

/* does the vertex set S induce a connected subgraph? (BFS from the lowest vertex of S) */
static inline int connected(uint32_t S){
  if(!S) return 0;
  uint32_t reach = S & (~S+1), fr = reach;
  while(fr){
    uint32_t nb=0;
    while(fr){ int v=__builtin_ctz(fr); fr&=fr-1; nb|=adj[v]; }
    nb &= S & ~reach; reach|=nb; fr=nb;
  }
  return reach==S;
}
/* number of cut vertices */
static int cutcount(void){
  uint32_t all = (n==32)?0xffffffffu:((1u<<n)-1); int c=0;
  for(int v=0;v<n;v++) if(!connected(all & ~(1u<<v))) c++;
  return c;
}
/* N(G), first method: test every nonempty subset (stop once the count exceeds limit) */
static long long count_bfs(long long limit){
  long long cnt=0; uint32_t top=1u<<n;
  for(uint32_t S=1;S<top;S++) if(connected(S)){ cnt++; if(cnt>limit) return cnt; }
  return cnt;
}
/* N(G), second method: S is connected iff |S|=1, or some v in S has S-v connected
   and v adjacent to a vertex of S-v */
static long long count_dp(void){
  long long cnt=0; uint32_t top=1u<<n; conn[0]=0;
  for(uint32_t S=1;S<top;S++){
    unsigned char ok=0;
    if((S&(S-1))==0) ok=1;
    else {
      uint32_t T=S;
      while(T){
        int v=__builtin_ctz(T); T&=T-1; uint32_t R=S&~(1u<<v);
        if(conn[R] && (adj[v]&R)){ ok=1; break; }
      }
    }
    conn[S]=ok; cnt+=ok;
  }
  return cnt;
}
\end{verbatim}
}

For example, \texttt{geng -c 10 | ./cis} gives, for $n=10$ and every $c$, the minimum of $N$ and all the graphs that attain it, and \texttt{geng -c 12 11:20 | ./cis} does the same for the connected graphs of order $12$ with at most $2n-4=20$ edges.

\emph{The chain formula against direct counts (Python).} The function \texttt{N\_chain} evaluates eq.~\eqref{eq:1.1}, \texttt{best\_pairs} computes $M(n,c)$ together with the optimal chains, and \texttt{chain\_graph} builds $\mathrm{Ch}(a,c,b)$ as a list of adjacency bitmasks. The loop at the end checks, for all chains with at most $22$ vertices, that the graph has exactly $c$ cut vertices and that the direct count agrees with eq.~\eqref{eq:1.1}. The functions \texttt{N\_grow}, \texttt{cutcount} and \texttt{from\_edges}, not shown, are Python versions of the routines above.

{\scriptsize
\begin{verbatim}
from math import comb
X = lambda a: comb(a, 2)
dl = lambda a: 1 if a == 3 else 0
def N_chain(a, c, b):
    return comb(c - 1, 2) + 2 * c - 1 + (c + 1) * (X(a) + X(b)) + X(a) * X(b) - dl(a) - dl(b)
def best_pairs(n, c):
    s = n - c + 2; vals = {(a, s - a): N_chain(a, c, s - a) for a in range(2, s // 2 + 1)}
    m = min(vals.values()); return m, [ab for ab, v in vals.items() if v == m]

def path_edges(vs): return [(vs[i], vs[i + 1]) for i in range(len(vs) - 1)]
def chain_graph(a, c, b):
    n = c + a + b - 2; E = path_edges(list(range(c))); nxt = c
    def gadget(root, a, nxt):
        if a == 2: E.append((root, nxt)); return nxt + 1
        if a == 3: E.extend([(root, nxt), (root, nxt + 1)]); return nxt + 2
        cyc = [root] + list(range(nxt, nxt + a - 1)); E.extend(path_edges(cyc) + [(cyc[-1], root)])
        return nxt + a - 1
    nxt = gadget(0, a, nxt); nxt = gadget(c - 1, b, nxt); assert nxt == n
    return from_edges(n, E)

for n in range(3, 23):
    for c in range(1, n - 1):
        for a in range(2, (n - c + 2) // 2 + 1):
            b = n - c + 2 - a; g = chain_graph(a, c, b)
            assert cutcount(g) == c and N_grow(g) == N_chain(a, c, b), (a, c, b)
\end{verbatim}
}

\section*{Acknowledgements}

The second author thanks Stephan Wagner for an early discussion on the proof strategy for finding the minimal graphs with a given number of cut vertices, which led to the proof for $c=0$ and to some of the reduction ideas.

\section*{Statements and Declarations}

\textbf{Use of AI.} The problem, the direction of this investigation and all decisions on the content of the paper are the authors' own; the problem was posed by the second author, and the approach continues the methods of the second author's earlier papers. A long interest of the first author in AI and technology steers the research presented here. AI tools were used throughout this work to assist the authors: with developing and checking proof strategies and mathematical arguments, with designing and running the computer searches, and with drafting the text. The authors have reviewed the results and take full responsibility for the content of the paper. We hope that this way of working contributes to further discoveries in graph theory.

\textbf{Competing interests.} The authors declare that they have no competing interests.

\textbf{Data availability.} Selected parts of the scripts are reproduced in the Appendix. The complete scripts and the exhaustive data are available from the authors on request.

\textbf{Funding.} The authors receive no funding for this work.

\end{document}